\documentclass[11pt,a4paper]{amsart}

\usepackage{amsmath,amssymb,amsthm,mathtools}
\usepackage{tikz-cd}
\usepackage[hmargin=1.55in,vmargin=1.2in]{geometry}
\usepackage{microtype}
\usepackage{enumitem}
\usepackage[dvipsnames]{xcolor}
\usepackage[colorlinks=true,linkcolor=MidnightBlue,citecolor=OliveGreen,urlcolor=MidnightBlue]{hyperref}
\usepackage[capitalise,nameinlink,noabbrev]{cleveref}

\hypersetup{pdftitle={Flow Lines, Hecke Modifications and Cup Products: the Morse--Bott Complex for Rank Two Higgs Bundles},pdfauthor={Sam Engleman}}

\newtheorem{theorem}{Theorem}[section]
\newtheorem{proposition}[theorem]{Proposition}
\newtheorem{lemma}[theorem]{Lemma}
\newtheorem{corollary}[theorem]{Corollary}
\newtheorem{maintheorem}{Theorem}

\crefname{maintheorem}{Theorem}{Theorems}
\theoremstyle{definition}
\newtheorem{definition}[theorem]{Definition}
\newtheorem{example}[theorem]{Example}
\theoremstyle{remark}
\newtheorem{remark}[theorem]{Remark}
\newtheorem{question}[theorem]{Question}

\numberwithin{equation}{section}

\newcommand{\C}{\mathbb{C}}
\newcommand{\R}{\mathbb{R}}
\newcommand{\Q}{\mathbb{Q}}
\newcommand{\Z}{\mathbb{Z}}
\newcommand{\PP}{\mathbb{P}}
\newcommand{\Hfock}{\mathbb{H}}
\newcommand{\EE}{\mathbb{E}}
\newcommand{\cL}{\mathcal{L}}
\newcommand{\cO}{\mathcal{O}}
\newcommand{\cN}{\mathcal{N}}
\newcommand{\cP}{\mathcal{P}}
\newcommand{\cQ}{\mathcal{Q}}
\newcommand{\cS}{\mathcal{S}}
\newcommand{\cD}{\mathcal{D}}
\newcommand{\M}{\mathcal{M}}
\newcommand{\Fbar}{\overline{\widetilde{\mathcal{F}}}}
\newcommand{\Ftil}{\widetilde{\mathcal{F}}}
\DeclareMathOperator{\Sym}{Sym}
\DeclareMathOperator{\Jac}{Jac}
\DeclareMathOperator{\Pic}{Pic}
\DeclareMathOperator{\Sec}{Sec}
\DeclareMathOperator{\pr}{pr}
\DeclareMathOperator{\ev}{ev}
\DeclareMathOperator{\Id}{Id}
\DeclareMathOperator{\End}{End}
\DeclareMathOperator{\Hom}{Hom}
\DeclareMathOperator{\Ext}{Ext}
\DeclareMathOperator{\ad}{ad}
\DeclareMathOperator{\ch}{ch}
\DeclareMathOperator{\Td}{Td}
\DeclareMathOperator{\rk}{rk}
\DeclareMathOperator{\tr}{tr}
\DeclareMathOperator{\Sp}{Sp}
\DeclareMathOperator{\divisor}{div}
\DeclareMathOperator{\Prym}{Prym}
\DeclareMathOperator{\im}{im}
\newcommand{\SL}{\mathrm{SL}}
\newcommand{\GL}{\mathrm{GL}}
\newcommand{\PGL}{\mathrm{PGL}}
\newcommand{\sltwo}{\mathfrak{sl}_2}
\newcommand{\pt}{[\mathrm{pt}]}
\newcommand{\norm}[1]{\lVert #1\rVert}
\newcommand{\inv}{\mathrm{inv}}
\newcommand{\cA}{\mathcal{A}}
\newcommand{\cF}{\mathcal{F}}
\DeclareMathOperator{\Core}{Core}
\DeclareMathOperator{\Gr}{Gr}

\begin{document}

\title[Flow Lines, Hecke Modifications and Cup Products]{Flow Lines, Hecke Modifications and Cup Products: the Morse--Bott Complex for Rank Two Higgs Bundles}
\author{Sam Engleman}
\address{Department of Mathematics, University of York, York YO10 5DD, United Kingdom}
\email{sam.engleman@york.ac.uk}
\date{\today}

\begin{abstract}
The moduli space of $\cL$-twisted $\PGL_2$-Higgs bundles on a compact Riemann surface $\Sigma$ carries the Hitchin function $f=\norm{\Phi}^2_{L^2}$, a perfect Morse--Bott function whose nonminimal critical manifolds are symmetric products of $\Sigma$. The gradient flow of $f$ realises Hecke correspondences between these critical manifolds, and so these correspondences compute part of the multiplicative structure of cohomology. For adjacent critical manifolds we construct the family of Higgs bundles over a compactified gradient trajectory explicitly, as an elementary transformation along a divisor, and prove that the tautological class $\alpha$ restricts to the positive generator on each compactified trajectory. Consequently, the adjacent off-diagonal matrix coefficient of cup product with $\alpha$ in the Austin--Braam Morse--Bott model is push--pull through the correspondence $(D,p)\mapsto D+2p$ on symmetric products, and a dimension count shows that these are all of the off-diagonal coefficients of $\alpha$ on the nonminimal part of the cohomology. Reversing the flow gives the Poincar\'e adjoint. Computing both operators in Macdonald's presentation, we show that they generate an action of $\sltwo$ on the direct sums of the cohomologies of the symmetric powers of $\Sigma$ in which the Cartan element acts on the $m$-th degree symmetric product by $m-g+1$, a quantity determined by the Morse index and $\deg\cL$. We identify the generators with elements of Polishchuk's algebra of correspondences, show that the endpoint correspondences of trajectories between nonadjacent critical manifolds give their divided powers, and lift the construction to $\SL_2$, where the relations extend from the $\Gamma_2$-invariant part to the whole cohomology of the nonminimal critical manifolds not adjacent to the minimum, and to $\GL_2$.
\end{abstract}

\maketitle

\setcounter{tocdepth}{1}
\tableofcontents

\section{Introduction}\label{sec:intro}

Let $\Sigma$ be a compact Riemann surface of genus $g\geq2$ and let $\cL$ be a holomorphic line bundle on $\Sigma$ with either $\cL=K_\Sigma$ or $\deg\cL>2g-2$. Moduli spaces of $\cL$-twisted Higgs bundles carry the $\C^*$-action $(E,\Phi)\mapsto(E,z\Phi)$, whose restriction to $\mathrm{U}(1)$ is Hamiltonian. Its moment map is given, up to sign and normalisation, by the \emph{Hitchin function}
\[
f(E,\Phi)=\norm{\Phi}^2_{L^2}.
\]
Since Hitchin's computation of the Betti numbers of the rank two moduli space \cite{Hitchin1987}, the Morse theory of $f$ has been a principal tool for the additive topology of these moduli spaces, the critical manifolds being moduli spaces of holomorphic triples and chains \cite{Gothen1994,BradlowGarciaPradaGothen2004,AlvarezConsulGarciaPradaSchmitt2006,GarciaPradaHeinlothSchmitt2014}; see also \cite{BradlowGarciaPradaGothen2003} for real forms and \cite{DaskalopoulosWeitsmanWentworthWilkin2011} for the equivariant Morse theory on the space of rank two Higgs bundles. The function $f$ is a perfect Morse--Bott function, so rational cohomology is the direct sum of the cohomologies of the critical manifolds, shifted by their Morse indices.

This paper is concerned with what the gradient flow of $f$ sees beyond the additive structure. A Morse decomposition is not multiplicative, but cup product with a class $\omega$ induces an endomorphism of the cohomology of the moduli space that is triangular with respect to the associated graded pieces of the Morse filtration. In the Morse--Bott model of Austin and Braam \cite{AustinBraam1995}, its off-diagonal matrix coefficients are push--pull operators through spaces of gradient trajectories, twisted by the restriction of $\omega$ to the trajectories.

We compute these coefficients for the tautological class $\alpha$ of the rank two moduli space, between adjacent nonminimal critical manifolds. They turn out to be Hecke correspondences on symmetric products of the curve, and together with their adjoints they generate an action of $\sltwo$.

\subsection*{Setting}
We work on the moduli space $\M=\M_\Sigma(\PGL_2,\bar d,\cL)$ of $\cL$-twisted $\PGL_2$-Higgs bundles of topological type $\bar d\in\pi_1(\PGL_2)\cong\Z/2$. After choosing a rank two lift whose determinant has degree $d\equiv\bar d\pmod 2$, the nonminimal critical points of $f$ are the Higgs bundles
\[
[L_1\oplus L_2,\phi],\qquad \deg L_1=\ell>\tfrac d2,\qquad 0\neq\phi\in H^0(L_1^{-1}L_2\cL),
\]
with Higgs field $\phi\colon L_1\to L_2\otimes\cL$. On the $\PGL_2$ moduli space such a point is determined by the divisor of $\phi$, so the nonminimal critical manifolds are symmetric products of the curve,
\begin{equation}\label{eq:intro-crit}
C_\ell\cong\Sym^{m(\ell)}\Sigma,\qquad m(\ell)=\deg\cL+d-2\ell,
\end{equation}
larger critical values corresponding to smaller symmetric products.

The critical manifolds $C_\ell$ lie in the smooth stable locus, and the Morse decomposition reads
\begin{equation}\label{eq:intro-perfect}
H^*(\M)\cong H^*(\cN)\oplus\bigoplus_{\tfrac{1}{2}d<\ell\leq\tfrac{1}{2}(d+\deg\cL)}H^{*-\lambda_\ell}\bigl(\Sym^{m(\ell)}\Sigma\bigr),
\end{equation}
where $\cN$ is the moduli space of semistable $\PGL_2$-bundles, on which $f$ attains its minimum, and $\lambda_\ell=2(g-1+2\ell-d)$. As $\deg\cL$ grows, the nonminimal summands exhaust the \emph{Fock space}
\[
\Hfock_\epsilon:=\bigoplus_{m\geq0,\ m\equiv\epsilon\ (2)}H^*(\Sym^m\Sigma;\Q),\qquad\epsilon\equiv\deg\cL+\bar d\pmod 2.
\]

By Wilkin's classification of flow lines \cite{Wilkin2025}, recalled in \cref{sec:flows}, the two endpoints of a gradient trajectory from $C_{\ell+1}$ down to $C_\ell$ differ by a Hecke modification at a single point $p$: the trajectories leaving $[L_1\oplus L_2,\phi]$ towards $C_\ell$ end at the points
\[
[L_1(-p)\oplus L_2(p),\phi \otimes s_p^2],\qquad p\in\Sigma,
\]
so that the Higgs field acquires a double zero at $p$. On divisors this gives the correspondence
\begin{equation}\label{eq:intro-hecke}
\cP^{\ell+1}_\ell=\bigl\{(D,D+2p)\mid D\in\Sym^{m(\ell)-2}\Sigma,\ p\in\Sigma\bigr\}\subset C_{\ell+1}\times C_\ell,
\end{equation}
and the compactified space of trajectories is a $\PP^1$-fibration over it, each fibre being the closure of a single $\C^*$-orbit. We use Wilkin's description of the trajectories, through the embedding of $\Sigma$ in the projectivised negative normal space at the upper critical point, because it describes the whole space of trajectories and not only their endpoints.

A consequence is that a nonminimal critical point $[L_1\oplus L_2,\phi]$ is the lower endpoint of a gradient trajectory if and only if $\divisor\phi$ is non-reduced, and that the points of the nilpotent cone flowing down to it, other than itself, are exactly the points on such trajectories (\cref{cor:wobbly}). For $\cL=K_\Sigma$ this recovers the rank two case of the theorem of Hausel and Hitchin that a fixed point of type $(1,\dots,1)$ is \emph{very stable}, that is, no nilpotent Higgs bundle other than itself flows down to it, exactly when the sum of the divisors of the components of its Higgs field is reduced \cite[Thm.~4.16]{HauselHitchin2022}.

\subsection*{Main results}
The tautological classes $\alpha\in H^2(\mathcal{M})$, $\psi_j\in H^3(\mathcal{M})$ and $\beta\in H^4(\mathcal{M})$ are the K\"unneth components of the normalised characteristic class $\frac14c_2(\End_0\EE)$ of the universal projective bundle (\cref{sec:tautological}). For $m\geq0$ consider the map
\[
j_m\colon\Sym^m\Sigma\times\Sigma\to\Sym^{m+2}\Sigma,\qquad(D,p)\mapsto D+2p,
\]
and the projection $\pr_m\colon\Sym^m\Sigma\times\Sigma\to\Sym^m\Sigma$.

\begin{maintheorem}\label{thm:A}
Let $C_{\ell+1}$ and $C_\ell$ be adjacent nonminimal critical manifolds of $f$, put $m=m(\ell)$, and let $\rho\colon\Fbar^{\ell+1}_\ell\to\cP^{\ell+1}_\ell$ be the compactified space of trajectories between them. For every point
\[
(x_\infty,x_0)=\bigl([L_1\oplus L_2,\phi],\,[L_1(-p)\oplus L_2(p),\phi\otimes s_p^2]\bigr)\in\cP^{\ell+1}_\ell,
\]
the family of Higgs bundles parametrised by $\rho^{-1}(x_\infty,x_0)\cong\PP^1$ is the family of elementary transformations of $L_1\oplus L_2(p)$ at $p$ along the lines in its fibre, with Higgs field induced by $\phi$, and
\[
\int_{\rho^{-1}(x_\infty,x_0)}\alpha=1.
\]
Consequently the adjacent matrix coefficient of cup product with $\alpha$ from $C_\ell$ to $C_{\ell+1}$, in the Austin--Braam model, is
\[
T^{\ell,\ell+1}_\alpha=(\pr_{m-2})_*\,j_{m-2}^*\colon H^*(\Sym^m\Sigma)\longrightarrow H^{*-2}(\Sym^{m-2}\Sigma).
\]
\end{maintheorem}

A dimension count shows that a class of degree $k$ has vanishing coefficients between nonminimal critical manifolds $C_\ell$ and $C_{\ell+\delta}$ with $2\delta>k$ (\cref{lem:bandwidth}). For $\alpha$ only the adjacent coefficients survive, so that with respect to the splitting $H^*(\M,W_{\min})\cong\bigoplus_\ell H^{*-\lambda_\ell}(C_\ell)$ of the nonminimal part of $H^*(\M)$ (\cref{lem:nonminimal}) given by the Austin--Braam model~\cite{AustinBraam1995} (\cref{sec:AB}), the off-diagonal part of cup product with $\alpha$ there is exactly the sum of the operators of \cref{thm:A} (\cref{cor:alpha-offdiagonal}). Since cup product with $\alpha$ preserves the Morse filtration, these operators also have a meaning independent of the splitting: they represent the extension classes of $\Q[\alpha]$-modules formed by consecutive graded pieces (\cref{rem:ext}).

We therefore define operators on $\Hfock_\epsilon$ by
\begin{equation}\label{eq:def-X}
\begin{aligned}
X^+&:=\tfrac12(j_m)_*\pr_m^*\colon H^k(\Sym^m\Sigma)\to H^{k+2}(\Sym^{m+2}\Sigma),\\
X^-&:=\tfrac12(\pr_{m-2})_*j_{m-2}^*\colon H^k(\Sym^m\Sigma)\to H^{k-2}(\Sym^{m-2}\Sigma),
\end{aligned}
\end{equation}
where $\Sym^{-1}\Sigma$ and $\Sym^{-2}\Sigma$ are empty, so that $X^-=0$ on $H^*(\Sym^0\Sigma)$ and $H^*(\Sym^1\Sigma)$. We also put
\[
H:=(m-g+1)\Id\qquad\text{on }H^*(\Sym^m\Sigma).
\]

By \cref{thm:A}, $X^-$ is the normalised coefficient $\frac12T_\alpha$. The operator $X^+$ comes from the same compactified trajectories with the roles of the two endpoints exchanged, that is, from the local Morse data of $-f$, and it is the Poincar\'e adjoint of $X^-$ (\cref{prop:reversed}).

\begin{maintheorem}\label{thm:B}
On each of $\Hfock_0$ and $\Hfock_1$,
\[
[H,X^+]=2X^+,\qquad[H,X^-]=-2X^-,\qquad[X^-,X^+]=H,
\]
so that $(\mathsf e,\mathsf f,\mathsf h)=(X^+,-X^-,H)$ is an $\sltwo$-triple, for which $H^*(\Sym^m\Sigma)$ is the weight space of weight $m-g+1$. In Macdonald's presentation (\cref{thm:macdonald}) we have
\[
X^-=\frac{\partial}{\partial x}+2\Lambda_\Theta,
\]
where $\Lambda_\Theta$ is the dual Lefschetz operator of the theta class, given by contraction with the intersection form on $H^1(\Sigma)$ \eqref{eq:contraction}, and for $v\in\Lambda^kH^1(\Sigma)$ primitive, that is, with $\Lambda_\Theta v=0$,
\begin{multline*}
X^+(x^r\Theta^sv)=(m+g+1-r-2k-4s)\,x^{r+1}\Theta^sv-x^r\Theta^{s+1}v\\
+2s(g-k-s+1)\,x^{r+2}\Theta^{s-1}v
\end{multline*}
on $H^*(\Sym^m\Sigma)$. For every $\cL$ and every adjacent pair $C_{\ell+1}$, $C_\ell$ of nonminimal critical manifolds of $\M$, the restrictions $X^-|_{H^*(C_\ell)}$ and $X^+|_{H^*(C_{\ell+1})}$ are the normalised adjacent coefficients $\frac12T^{\ell,\ell+1}_\alpha$ and $\frac12T^{\ell+1,\ell}_\alpha$ of the flow and of the reversed flow.
\end{maintheorem}

The $\sltwo$ of \cref{thm:B} is determined by the Morse data of $f$. The operator $X^-$ is the matrix coefficient of $\alpha$ for the flow, computed from the family over the compactified trajectories (\cref{thm:A}); the operator $X^+$ is the coefficient for the reversed flow, and is determined from $X^-$ by Poincar\'e duality on the critical manifolds (\cref{prop:reversed}); and the Cartan element is determined by the Morse index, $H|_{H^*(C_\ell)}=\deg\cL-\frac12\lambda_\ell$ (\cref{rem:weights}). The relations are then verified by a computation in the cohomology of the critical manifolds, which are symmetric products. In particular the proof does not use Polishchuk's commutation relations, which give a second proof in \cref{thm:C}(i).

\begin{maintheorem}\label{thm:C}
\leavevmode
\begin{enumerate}[label=\textup{(\roman*)}]
\item In terms of the correspondences of Polishchuk \cite{Polishchuk2007}, we have $X^+=\frac12P_{2,0}(1)$, $X^-=\frac12P_{0,2}(1)$ and $H=L_{1,1}(1)$. In particular Polishchuk's commutation relations give a second, independent proof of the relations of \cref{thm:B}.
\item For $\delta\geq1$, the pairs of endpoints of trajectories from $C_{\ell+\delta}$ to $C_\ell$ form the image of $(Z,D)\mapsto(Z,Z+2D)$, $D\in\Sym^\delta\Sigma$, and the push--pull operators through this correspondence are $2^\delta(X^\pm)^{(\delta)}$, where $(X^\pm)^{(\delta)}=(X^\pm)^\delta/\delta!$. Over a reduced divisor $D$, the points on broken and unbroken trajectories from $Z$ to $Z+2D$ form the image of $(\PP^1)^\delta$ under the family of elementary transformations of \cref{thm:A} performed at the $\delta$ points of $D$; on it $\int\alpha^\delta=\delta!$, and the Austin--Braam coefficient of $\alpha^\delta$ from $C_\ell$ to $C_{\ell+\delta}$ is $(2X^-)^\delta$.
\item The correspondences lift $\Gamma_2$-equivariantly to the critical manifolds of the $\SL_2$ moduli space, which are unramified $2^{2g}$-fold covers of symmetric products, and on the interior nonminimal critical manifolds, those not adjacent to the minimum, the relations of \cref{thm:B} hold on the whole of their cohomology, not only on the $\Gamma_2$-invariant part. An isotypic part for a nontrivial character of $\Gamma_2$ is a single graded piece of the cohomology of the Prym variety of the associated unramified double cover of $\Sigma$, and with suitably normalised identifications $X^-$ and $-X^+$ act on these pieces as the Lefschetz operators of its principal polarisation. On the $\GL_2$ moduli space the adjacent coefficients of $\frac12\alpha$ are $X^-\otimes\Id_{H^*(\Jac\Sigma)}$ for the flow and $X^+\otimes\Id_{H^*(\Jac\Sigma)}$ for the reversed flow.
\end{enumerate}
\end{maintheorem}

\subsection*{Scope}
We are explicit about what \cref{thm:B} does and does not establish. De Cataldo, Hausel and Migliorini showed that $\alpha$ is relatively ample for the rank two Hitchin map, so that cup product with $\alpha$ induces, by relative hard Lefschetz, an $\sltwo$-action on the associated graded of the perverse filtration \cite{deCataldoHauselMigliorini2012}. \Cref{thm:B} identifies the matrix coefficients of $\alpha$ between adjacent nonminimal critical manifolds with respect to the \emph{Morse} filtration, which by \cref{cor:alpha-offdiagonal} are all of its off-diagonal coefficients on the nonminimal part. It does not reconstruct the relative hard Lefschetz action, for which a comparison between the Morse and perverse filtrations would be needed (\cref{rem:rhl}).

Likewise, for fixed $\cL$ the nonminimal summands of \eqref{eq:intro-perfect} form a finite segment of $\Hfock_\epsilon$ that is not preserved by $X^+$ at its end adjacent to the minimum. The operators form an honest representation only on the direct limit $\Hfock_\epsilon$.

What we regard as the main point is the geometric mechanism: the off-diagonal part of cup product with $\alpha$ is a Hecke modification along a divisor, arising as the limit of a gradient trajectory.

\subsection*{Relation to other work}
The classification of gradient trajectories on the rank two moduli space in terms of secant varieties, and the Morse--Bott--Smale transversality on which the correspondence description depends, are due to Wilkin \cite{Wilkin2025} (see also \cite{Wilkin2020}); we use them without proof. The description of upward and downward flows by filtrations is due to Hausel and Hitchin \cite{HauselHitchin2022}.

The elementary transformation of \cref{thm:A} is the construction that defines Hecke curves in moduli spaces of bundles \cite{NarasimhanRamanan1978,HwangRamanan2004}. For $\cL=K_\Sigma$, Hausel and Hitchin use a Hecke curve inside the nilpotent cone to show that a fixed point whose Higgs field has a repeated zero is not very stable \cite[\S4.2.2]{HauselHitchin2022}, and the families of \cref{thm:A} are Hecke curves of this kind. What is new here is the identification of the whole family over the space of pairs with the compactified space of trajectories, for arbitrary $\cL$, the computation of the tautological class $\alpha$ on it, and its consequences for cup product in the Morse--Bott model. Wobbly bundles and Higgs bundles, and their relation to the properness of the Hitchin map, to shaky bundles, to holomorphic chains and to branes, are studied in \cite{PaulyPeonNieto2019,PeonNieto2024,PeonNieto2023,FrancoGothenOliveiraPeonNieto2024}, and very stable $G$-Higgs bundles with generically regular Higgs field are classified in \cite{Gonzalez2025}.

The critical $\PGL_2$-Higgs bundles also form the base of the flip loci in Thaddeus's wall-crossing for rank two stable pairs \cite{Thaddeus1994,BradlowDaskalopoulos1991,BradlowDaskalopoulos1993}, where the flips themselves arise from the Morse theory of a circle action \cite{BradlowDaskalopoulosWentworth1996}; see also \cite{Bradlow1991,BradlowDaskalopoulosGarciaPradaWentworth1995}.

For quiver varieties, Hecke correspondences arising from moment map flows, and convolution expressed through cup product on a Morse complex, were studied by Wilkin \cite{Wilkin2017,Wilkin2023}; the present paper may be read as a rank two Higgs bundle counterpart.

The ring structure of $H^*(\M)$ in rank two was studied by Hausel and Thaddeus through the same Morse decomposition \cite{HauselThaddeus2003Relations,HauselThaddeus2004Generators}. Correspondences on symmetric products of curves were studied systematically by Polishchuk \cite{Polishchuk2007}. Algebras of correspondences of a similar nature, on Hilbert schemes of points of $T^*\Sigma$, appear in the proof of $P=W$ by Hausel, Mellit, Minets and Schiffmann \cite{HauselMellitMinetsSchiffmann2022}; see also \cite{MaulikShen2024}. We are not aware of the identification of the off-diagonal Morse coefficients of $\alpha$ with the correspondence $(D,p)\mapsto D+2p$ having been made previously.

\subsection*{Organisation}
\Cref{sec:background} recalls the Morse--Bott spectral sequence of a proper function, its description by spaces of gradient trajectories, the Bia\l ynicki-Birula decomposition, including a form of the theorem of Carrell and Goresky which applies to singular varieties, and the Austin--Braam description of matrix coefficients of cup product. \Cref{sec:PGL} applies this to $\M$: it describes the moduli spaces, the critical manifolds and the Morse decomposition, also when $\M$ is singular, and introduces the tautological classes. \Cref{sec:flows} recalls the classification of trajectories and deduces the characterisation of the lower endpoints of trajectories.

\Cref{sec:family} constructs the family over a compactified trajectory, proves \cref{thm:A}, and shows by a dimension count that the adjacent coefficients are all of the off-diagonal coefficients of $\alpha$ on the nonminimal part; \cref{sec:reversed} treats the reversed flow. \Cref{sec:sl2} computes the operators and proves \cref{thm:B}. \Cref{sec:polishchuk,sec:nonadjacent,sec:SLGL} prove the three parts of \cref{thm:C}, and \cref{sec:outlook} discusses further directions.

\subsection*{Conventions}
Cohomology has rational coefficients unless stated otherwise. We write $\pt\in H^2(\Sigma)$ for the positive generator and fix a symplectic basis $e_1,\dots,e_{2g}$ of $H^1(\Sigma)$ with $e_ie_{i+g}=\pt$ for $1\leq i\leq g$, all other products of basis elements vanishing. For an effective divisor $D$ we write $s_D\in H^0(\cO(D))$ for its canonical section and $L(D)=L\otimes\cO(D)$.

Push-forward along a proper map of compact complex manifolds is the Gysin map defined by Poincar\'e duality and complex orientations; for fibre bundles it is integration over the fibre.

\subsection*{Acknowledgements}
This paper forms part of the author's PhD thesis at the University of York, funded by an EPSRC Doctoral Training Partnership grant. The author thanks Graeme Wilkin, who supervised the thesis, for many discussions.

\section{Morse--Bott theory and cup product}\label{sec:background}

This section recalls the Morse theory used in the paper. \Cref{sec:MB,sec:trajectories} recall the Morse--Bott spectral sequence of a proper function and the description of its differentials by spaces of gradient trajectories. \Cref{sec:BB} specialises to moment maps of circle actions and recalls the algebraic counterpart for $\C^*$-actions, including a form of the decomposition theorem of Carrell and Goresky which applies to singular varieties. \Cref{sec:AB} explains how cup product decomposes with respect to a Morse filtration, and how its off-diagonal components are computed from trajectories.

Most of this material is standard. We include it to fix conventions, and because several of the statements are needed in a form which applies to singular moduli spaces.

\subsection{Morse--Bott theory}\label{sec:MB}
Let $X$ be a smooth manifold and let $f\colon X\to\R$ be a smooth function which is proper, bounded below and has finitely many critical values. Following Bott \cite{Bott1954}, $f$ is \emph{Morse--Bott} if its critical set is a disjoint union of closed submanifolds, the \emph{critical manifolds}, and at every critical point $x$, lying on the critical manifold $C$, the kernel of the Hessian of $f$ is $T_xC$. The normal bundle of $C$ then splits as $N_C=N_C^+\oplus N_C^-$ into the positive and negative eigenbundles of the Hessian, and the \emph{index} of $C$ is $\lambda_C:=\rk_\R N_C^-$.

Fix a Riemannian metric on $X$ and let $\varphi_t$ be the downward gradient flow,
\[
\frac{d}{dt}\varphi_t(x)=-\nabla f(\varphi_t(x)).
\]
As $f$ is proper, bounded below and Morse--Bott, $\varphi_t(x)$ is defined for all $t\geq0$ and converges to a critical point as $t\to\infty$.

Let $C_0,\dots,C_N$ be the critical manifolds, ordered so that $f(C_0)<\dots<f(C_N)$. For simplicity we assume that distinct critical manifolds have distinct critical values, as will be the case for $\M$; in general one groups the critical manifolds by critical value. Put $\lambda_j:=\lambda_{C_j}$, and for $-1\leq j\leq N$ let
\[
X_j:=\Bigl\{x\in X:\lim_{t\to\infty}\varphi_t(x)\in C_0\cup\dots\cup C_j\Bigr\},
\]
so that $X_{-1}=\emptyset$ and $X_N=X$. If $a$ is a regular value with $f(C_j)<a<f(C_{j+1})$, then $X_j$ is the set of points which eventually flow below $a$. Hence $X_j$ is open, and flowing each point until it reaches $f^{-1}(-\infty,a]$ deformation retracts $X_j$ onto this sublevel set. Up to homotopy, $(X_j)$ is therefore the classical filtration by sublevel sets.

The main theorem of Morse--Bott theory says that $X_j$ is obtained from $X_{j-1}$, up to homotopy, by attaching the disc bundle $D(N_j^-)$ of $N_j^-:=N^-_{C_j}$ along its sphere bundle $S(N_j^-)$ \cite{Bott1954}. When $N_j^-$ is orientable, for instance when it has a complex structure, excision and the Thom isomorphism give
\begin{equation}\label{eq:thom}
H^*(X_j,X_{j-1})\cong H^*\bigl(D(N_j^-),S(N_j^-)\bigr)\cong H^{*-\lambda_j}(C_j).
\end{equation}

Filtering the singular cochain complex of $X$ by the subcomplexes $C^*(X,X_{j-1})$ gives a spectral sequence \cite[\S\S5.4--5.5]{Weibel1994}, the \emph{Morse--Bott spectral sequence},
\begin{equation}\label{eq:MBSS}
E_1=\bigoplus_{j=0}^NH^*(X_j,X_{j-1})\Longrightarrow H^*(X).
\end{equation}
Its first differential is the composite
\[
d_1\colon H^*(X_j,X_{j-1})\to H^*(X_j)\to H^{*+1}(X_{j+1},X_j)
\]
of restriction with the connecting homomorphism of the pair $(X_{j+1},X_j)$. The spectral sequence converges to the decreasing filtration
\begin{equation}\label{eq:morse-filtration}
F^jH^*(X)=\ker\bigl(H^*(X)\to H^*(X_{j-1})\bigr)=\im\bigl(H^*(X,X_{j-1})\to H^*(X)\bigr),
\end{equation}
in the sense that $E_\infty$ is the associated graded of $F^\bullet$. We call $F^\bullet$ the \emph{Morse filtration}.

Note that \eqref{eq:MBSS} and \eqref{eq:morse-filtration} are defined using only the open sets $X_j$. The smoothness of $X$ and the Morse--Bott condition enter only through the identification \eqref{eq:thom} of the first page, which will matter when the space is singular (\cref{prop:perfect}).

Since every differential raises the total degree by one, the Poincar\'e series satisfy
\begin{equation}\label{eq:MB-inequalities}
\sum_{j=0}^NP_t\bigl(H^*(X_j,X_{j-1})\bigr)=P_t(X)+(1+t)\,Q(t)
\end{equation}
for a series $Q$ with nonnegative coefficients, which vanishes if and only if \eqref{eq:MBSS} degenerates at $E_1$. By \eqref{eq:thom} the left-hand side is $\sum_jt^{\lambda_j}P_t(C_j)$, and \eqref{eq:MB-inequalities} are the Morse--Bott inequalities.

The function $f$ is \emph{perfect} if \eqref{eq:MBSS} degenerates at $E_1$. In that case there are canonical isomorphisms
\[
F^jH^*(X)/F^{j+1}H^*(X)\cong H^*(X_j,X_{j-1})\cong H^{*-\lambda_j}(C_j).
\]
In particular, degeneration can be detected numerically: \eqref{eq:MBSS} degenerates at $E_1$ as soon as
\[
\sum_j\dim H^k(X_j,X_{j-1})=\dim H^k(X)\qquad\text{for every }k.
\]

\subsection{Spaces of trajectories}\label{sec:trajectories}
For a critical manifold $C$ let
\begin{align*}
W^u(C)&=\Bigl\{x\in X:\lim_{t\to-\infty}\varphi_t(x)\in C\Bigr\},\\
W^s(C)&=\Bigl\{x\in X:\lim_{t\to\infty}\varphi_t(x)\in C\Bigr\}
\end{align*}
be its unstable and stable manifolds, where in the first case $\varphi_t(x)$ is required to be defined for all $t\leq0$. They are submanifolds of dimensions $\dim C+\lambda_C$ and $\dim X-\lambda_C$, fibred over $C$ by the limit maps, and we write $W^u(x)$ and $W^s(x)$ for the fibres over $x\in C$.

The function $f$, together with the metric, is \emph{Morse--Bott--Smale} if $W^u(x)$ meets $W^s(C')$ transversally for every critical point $x$ and every critical manifold $C'$ \cite{AustinBraam1995}.

Let $C_u$ and $C_\ell$ be critical manifolds with $f(C_u)>f(C_\ell)$, and assume the Morse--Bott--Smale condition. Then
\[
\Ftil^u_\ell:=W^u(C_u)\cap W^s(C_\ell),
\]
the set of points lying on gradient trajectories from $C_u$ down to $C_\ell$, is a submanifold of dimension $\dim C_u+\lambda_u-\lambda_\ell$. The endpoint maps
\[
\pi^u\colon\Ftil^u_\ell\to C_u,\quad x\mapsto\lim_{t\to-\infty}\varphi_t(x),\qquad\pi_\ell\colon\Ftil^u_\ell\to C_\ell,\quad x\mapsto\lim_{t\to\infty}\varphi_t(x),
\]
are smooth, and the fibres of $\pi^u$ have dimension $\lambda_u-\lambda_\ell$.

The flow acts freely on $\Ftil^u_\ell$, and $\cF^u_\ell:=\Ftil^u_\ell/\R$ is the space of unparametrised trajectories, of dimension $\dim C_u+\lambda_u-\lambda_\ell-1$. Both spaces have compactifications by broken trajectories through intermediate critical manifolds, to which the endpoint maps extend \cite{AustinBraam1995}. We write $\Fbar^u_\ell$ for the compactification of $\Ftil^u_\ell$, which also contains the endpoints, and $\ev\colon\Fbar^u_\ell\to X$ for its evaluation map. We call $C_u$ and $C_\ell$ \emph{adjacent} if no critical value lies strictly between $f(C_\ell)$ and $f(C_u)$; in that case there are no broken trajectories.

Austin and Braam use these spaces to construct a cochain model for $H^*(X)$, assuming in addition that the critical manifolds and their negative normal bundles are oriented and that the endpoint maps are locally trivial fibrations \cite{AustinBraam1995}. This \emph{Morse--Bott complex} has underlying graded vector space $\bigoplus_j\Omega^{*-\lambda_j}(C_j)$, filtered by $j$. Its differential is the sum of the exterior derivative and, for each pair with $f(C_u)>f(C_\ell)$, a component from $\Omega^*(C_\ell)$ to $\Omega^*(C_u)$ which is, up to sign, the push--pull $(\pi^u)_*\pi_\ell^*$ through the compactification of $\cF^u_\ell$.

The spectral sequence of this filtered complex is isomorphic to \eqref{eq:MBSS} from $E_1$ on. In particular, under \eqref{eq:thom} the first differential is
\begin{equation}\label{eq:d1}
d_1=(\pi^{j+1})_*\pi_j^*\colon H^{*-\lambda_j}(C_j)\to H^{*+1-\lambda_{j+1}}(C_{j+1}),
\end{equation}
the push--pull through the compact space $\overline{\cF}^{j+1}_j$ of trajectories between the adjacent critical manifolds $C_{j+1}$ and $C_j$, whose fibres over $C_{j+1}$ have dimension $\lambda_{j+1}-\lambda_j-1$.

The construction of \cite{AustinBraam1995} is carried out on a compact manifold. When $f$ is only proper and bounded below, all trajectories between critical manifolds lie in a compact sublevel set. A formulation which allows noncompact and singular spaces, with push-forward in Borel--Moore homology and a weaker transversality hypothesis, is given in \cite{Wilkin2023}.

\subsection{Circle actions and Bia\l ynicki-Birula decompositions}\label{sec:BB}
Suppose now that $X$ is a K\"ahler manifold with a holomorphic $\C^*$-action whose restriction to $\mathrm{U}(1)$ is isometric and Hamiltonian, with moment map $f$. The gradient of $f$ is a constant multiple of the vector field generating the action of $\R_{>0}\subset\C^*$, so the gradient trajectories are the $\R_{>0}$-orbits, suitably parametrised. We normalise so that $f(z\cdot x)$ decreases as $z\in\R_{>0}$ decreases to $0$, as for $\M$.

The critical points of $f$ are the fixed points of $\mathrm U(1)$, equivalently of $\C^*$. At a fixed point $x$ the tangent space splits into weight spaces as $T_xX=T_x^+\oplus T_x^0\oplus T_x^-$, according to the sign of the weight.

\begin{theorem}[Frankel {\cite{Frankel1959}}; see also {\cite[\S 5]{nakajimaLecturesHilbertSchemes1999}} for a proof and exposition]\label{thm:frankel}
If $f$ is proper and bounded below, then $f$ is a perfect Morse--Bott function. If $x$ lies on the critical manifold $C$, then $T_xC=T^0_x$ and the negative normal space of $f$ at $x$ is $T^-_x$; in particular $\lambda_C=2\dim_\C T^-_x$ is even.
\end{theorem}

Perfection is classically proved by establishing the Morse--Bott inequalities \eqref{eq:MB-inequalities} in the opposite direction as well. The spaces of trajectories give a more direct reason, which also explains the role of rational coefficients.

\begin{remark}[cf.\ {\cite{Thaddeus1997}}]\label{rem:frankel-flow}
Suppose that $f$ is also Morse--Bott--Smale. Since $\mathrm U(1)$ commutes with the flow and fixes the critical manifolds pointwise, it acts on $\cF^u_\ell$ and the endpoint maps are invariant. If $e^{\sqrt{-1}\theta}$ maps the trajectory through a point $y\in\Ftil^u_\ell$ to itself, then $e^{\sqrt{-1}\theta}y=\varphi_t(y)$ for some $t$. In fact $t=0$, because $f(e^{\sqrt{-1}\theta}y)=f(y)$ while $f$ is strictly decreasing along the trajectory; so $e^{\sqrt{-1}\theta}$ lies in the stabiliser of $y$, which is finite as $y$ is not fixed.

Thus $\mathrm U(1)$ acts on $\cF^u_\ell$ with finite stabilisers, and with rational coefficients the quotient map $q\colon\cF^u_\ell\to\cF^u_\ell/\mathrm U(1)$ behaves as an oriented circle bundle. The endpoint maps factor as $\pi^u=\bar\pi^u\circ q$ and $\pi_\ell=\bar\pi_\ell\circ q$, so
\[
(\pi^u)_*\pi_\ell^*=(\bar\pi^u)_*\,q_*q^*\,\bar\pi_\ell^*=0,
\]
because $q_*q^*a=a\smile q_*1$ and $q_*1$ has degree $-1$. The same argument applies to the compactified spaces of trajectories, so the differential of the Morse--Bott complex vanishes and $f$ is perfect.
\end{remark}

Since the trajectories are $\R_{>0}$-orbits and $\mathrm U(1)$ commutes with the flow, each $\Ftil^u_\ell$ is a union of $\C^*$-orbits, and the endpoint maps are the limits as $z\to\infty$ and as $z\to0$. Suppose that a pair $(x_u,x_\ell)\in C_u\times C_\ell$ is joined by exactly one $\C^*$-orbit, on which $\C^*$ acts freely. Then the fibre of
\[
(\pi^u,\pi_\ell)\colon\Ftil^u_\ell\to C_u\times C_\ell
\]
over $(x_u,x_\ell)$ is a copy of $\C^*$, and its closure in $X$ is a $\PP^1$ obtained by adding $x_u$ and $x_\ell$. The fibre of $\cF^u_\ell\to C_u\times C_\ell$, on the other hand, is the circle $\C^*/\R_{>0}$.

This is the situation for adjacent nonminimal critical manifolds of $\M$ (\cref{sec:pairs}). It is on these projective lines, rather than on the circles, that the degree two class is integrated in \cref{sec:family}.

The algebraic counterpart of this picture is due to Bia\l ynicki-Birula \cite{BialynickiBirula1973}, and does not require smoothness.

\begin{definition}[{\cite[Def.~1.1.1]{HauselRodriguezVillegas2015}}]\label{def:semiprojective}
A complex quasi-projective variety $X$ with an algebraic $\C^*$-action is \emph{semiprojective} if the fixed locus $X^{\C^*}$ is proper and $\lim_{z\to0}z\cdot x$ exists for every $x\in X$.
\end{definition}

Let $X$ be semiprojective, not necessarily smooth. For a connected component $C$ of $X^{\C^*}$, which we call a \emph{fixed component}, put
\[
W^+_C:=\Bigl\{x\in X:\lim_{z\to0}z\cdot x\in C\Bigr\},\qquad W^-_C:=\Bigl\{x\in X:\lim_{z\to\infty}z\cdot x\in C\Bigr\},
\]
with limit maps $\pi^\pm_C\colon W^\pm_C\to C$. Thus $W^+_C$ is the set of points flowing down to $C$, and $W^-_C$ the set of points flowing up to $C$. In the situation of \cref{thm:frankel}, $W^+_C=W^s(C)$ and $W^-_C=W^u(C)$.

Since $X$ is semiprojective, it is the disjoint union of the sets $W^+_C$, its \emph{Bia\l ynicki-Birula decomposition}. When the fixed components are ordered by critical value, the sets of \cref{sec:MB} are
\[
X_j=\bigcup_{i\leq j}W^+_{C_i}.
\]

The union
\[
\Core(X):=\bigcup_CW^-_C
\]
is the \emph{core} of $X$ \cite{Proudfoot2004,HauselRodriguezVillegas2015}. It is $\C^*$-invariant and contains $X^{\C^*}$. When $X$ is smooth the core is proper \cite[Cor.~1.2.2]{HauselRodriguezVillegas2015} and is a deformation retract of $X$ \cite[Cor.~1.3.6]{HauselRodriguezVillegas2015}; for $\M$, which may be singular, both facts are due to Hausel and to Florentino, Gothen and Nozad (\cref{lem:core}). For a $\C^*$-action on a projective variety, limits of closures of orbits are chains of closures of orbits joining fixed points \cite[Prop.~3.1]{Totaro2021}. These chains are the algebraic counterpart of broken trajectories. For moduli spaces of Higgs bundles, the Bia\l ynicki-Birula stratification and its extension to the space of $\lambda$-connections are studied in \cite{CollierWentworth2019}.

If $x$ is a fixed point in the smooth locus of $X$, then the sets of points flowing down to $x$ and flowing up to $x$ are locally closed subvarieties, $\C^*$-equivariantly isomorphic to $T_x^+$ and $T_x^-$ respectively \cite{BialynickiBirula1973}, \cite[Prop.~2.1]{HauselHitchin2022}. Since the singular locus of $X$ is closed and $\C^*$-invariant, a point whose orbit has a limit in the smooth locus is itself smooth. Consequently, if a fixed component $C$ lies in the smooth locus, then so do $W^+_C$ and $W^-_C$, and $\pi^-_C\colon W^-_C\to C$ is a $\C^*$-equivariant affine bundle with fibres $T^-_x$, and similarly for $\pi^+_C$.

The following form of the decomposition theorem of Carrell and Goresky \cite{CarrellGoresky1983} allows singular fixed components. For a fixed component $C_i$ let $\Gamma_i\subset\Core(X)\times C_i$ be the closure of the graph of $\pi^-_{C_i}$.

\begin{proposition}\label{prop:CG}
Let $X$ be a semiprojective variety with proper core, and let $C_i$, $i\in I$, be its fixed components. Suppose that
\begin{enumerate}[label=\textup{(\arabic*)}]
\item each $\pi^-_{C_i}\colon W^-_{C_i}\to C_i$ is a locally trivial affine bundle, in the classical topology, with fibres of real dimension $\lambda_i$; and
\item each singular $C_i$ admits an analytic Whitney stratification such that, for every connected component $S$ of every stratum, the preimage of $S$ under the projection $\Gamma_i\to C_i$ is irreducible.
\end{enumerate}
Then
\[
H^*(\Core(X))\cong\bigoplus_{i\in I}H^{*-\lambda_i}(C_i).
\]
Moreover, \textup{(1)} and \textup{(2)} hold for every fixed component $C$ contained in the smooth locus of $X$, and for every fixed component $C$ such that $W^-_C=C$.
\end{proposition}

\begin{proof}
The core is a closed, $\C^*$-invariant and proper subvariety of the quasi-projective variety $X$, hence projective, and it contains $X^{\C^*}$. Every point of $\Core(X)$ flows up to a fixed component, so the sets $W^-_{C_i}$ form the Bia\l ynicki-Birula decomposition of $\Core(X)$ for the inverse action $z\mapsto z^{-1}$. Conditions \textup{(1)} and \textup{(2)} say that this decomposition is good in the sense of \cite{CarrellGoresky1983}, and the theorem of Carrell and Goresky gives
\[
H_*(\Core(X);\Z)\cong\bigoplus_iH_{*-\lambda_i}(C_i;\Z).
\]
The first statement follows by the universal coefficient theorem.

If $C$ lies in the smooth locus, then it is smooth, \textup{(1)} holds by the previous paragraph, and \textup{(2)} is vacuous. If $W^-_C=C$, then $\pi^-_C$ is the identity, $\Gamma$ is the diagonal, and the preimage of a connected stratum $S$ is a copy of $S$, which is a connected complex manifold and hence irreducible.
\end{proof}

Condition \textup{(2)} admits an interpretation in terms of the smoothing of broken trajectories over the singular strata, which we shall not need: for $\M$ only the two cases in the last sentence of \cref{prop:CG} occur.

\subsection{Matrix coefficients of cup product}\label{sec:AB}
Let $f\colon X\to\R$ be a perfect Morse--Bott function as in \cref{sec:MB}, with oriented negative normal bundles, so that \eqref{eq:thom} identifies the graded pieces of the Morse filtration \eqref{eq:morse-filtration} with the groups $H^{*-\lambda_j}(C_j)$. The resulting decomposition of $H^*(X)$ is additive rather than multiplicative, but cup product is triangular with respect to it.

\begin{lemma}\label{lem:triangular}
Let $\omega\in H^k(X)$ and let $U_\omega: H^*(X) \to H^{*+k}(X)$ denote cup product with $\omega$. Then $U_\omega$ maps $F^jH^*(X)$ into $F^jH^{*+k}(X)$, and the induced endomorphism of
\[
F^jH^*(X)/F^{j+1}H^*(X)\cong H^{*-\lambda_j}(C_j)
\]
is cup product with $\omega|_{C_j}$, up to the sign $(-1)^{k\lambda_j}$.
\end{lemma}

\begin{proof}
Cup product with a cocycle representing $\omega$ preserves the subcomplexes $C^*(X,X_{j-1})$ of the singular cochain complex, so it is an endomorphism of the filtered complex defining \eqref{eq:MBSS}. This gives the first statement, and shows that the induced endomorphism of $E_1=E_\infty$ is relative cup product with $\omega|_{X_j}$ on $H^*(X_j,X_{j-1})$.

Let $p\colon D(N_j^-)\to C_j$ be the projection. Under excision, relative cup product with $\omega|_{X_j}$ becomes relative cup product with $p^*(\omega|_{C_j})$ on $H^*\bigl(D(N_j^-),S(N_j^-)\bigr)$. The Thom isomorphism $a\mapsto p^*a\smile\mathrm{Th}_j$ satisfies
\[
(p^*a\smile\mathrm{Th}_j)\smile p^*(\omega|_{C_j})=(-1)^{k\lambda_j}\,p^*(a\smile\omega|_{C_j})\smile\mathrm{Th}_j,
\]
which is the second statement.
\end{proof}

In our applications every $\lambda_j$ is even, so no sign arises.

Over $\Q$ the filtration splits, and a compatible choice of splittings gives an isomorphism $\bigoplus_jH^{*-\lambda_j}(C_j)\cong H^*(X)$, which is not canonical. With respect to such a splitting $U_\omega$ has components
\[
U^{\ell,u}_\omega\colon H^{*-\lambda_\ell}(C_\ell)\to H^{*+k-\lambda_u}(C_u),
\]
which vanish unless $f(C_u)\geq f(C_\ell)$. By \cref{lem:triangular}, the diagonal components are cup product with $\omega|_{C_\ell}$. The off-diagonal components depend on the splitting, as follows.

\begin{lemma}\label{lem:splitting}
Let $V=\bigoplus_pG_p$ with filtration $F^p=\bigoplus_{p'\geq p}G_{p'}$, and let $U\colon V\to V$ preserve $F^\bullet$, with components $U_{p'p}\colon G_p\to G_{p'}$. The diagonal components $U_{pp}$ are independent of the splitting. Any other splitting is obtained by a filtered automorphism $\Id+N$ with $N$ strictly filtration-raising, and the adjacent components of $(\Id+N)^{-1}U(\Id+N)$ are
\[
U'_{p+1,p}=U_{p+1,p}+U_{p+1,p+1}N_{p+1,p}-N_{p+1,p}U_{pp}.
\]
\end{lemma}

\begin{proof}
Expand $(\Id+N)^{-1}U(\Id+N)$ using $(\Id+N)^{-1}=\Id-N+N^2-\cdots$. The only terms of bidegree $(p+1,p)$ are the three displayed, since $U_{ab}=0$ for $a<b$ and a product of two strictly filtration-raising maps raises the filtration degree by at least two.
\end{proof}

Thus adjacent off-diagonal coefficients are well defined only modulo commutator terms, and statements about them refer to a particular splitting. We use the splitting determined by the Morse--Bott complex of Austin and Braam (\cref{sec:trajectories}). The class of an adjacent coefficient modulo commutator terms is, however, an invariant.

\begin{remark}[The invariant of an adjacent coefficient]\label{rem:ext}
In the situation of \cref{lem:splitting}, suppose that $V$ and the $G_p$ are graded, that the splittings preserve the grading, and that $U$ has degree $k$. Regard $V$ as a graded module over the polynomial ring $\Q[U]$, with $U$ of degree $k$. Then $F^p/F^{p+2}$ is an extension of graded $\Q[U]$-modules
\[
0\to G_{p+1}\to F^p/F^{p+2}\to G_p\to0,
\]
in which $U$ acts on $G_p$ and on $G_{p+1}$ by the diagonal components, and its class in $\Ext^1_{\Q[U]}(G_p,G_{p+1})$, taken in the category of graded modules and morphisms of degree $0$, depends on no choices. Applying $\Hom_{\Q[U]}(-,G_{p+1})$ to the resolution
\[
0\to\Q[U]\otimes G_p\to\Q[U]\otimes G_p\to G_p\to0,\qquad 1\otimes v\mapsto U\otimes v-1\otimes U_{pp}v,
\]
in whose first term the grading is shifted so that $1\otimes v$ has degree $\deg v+k$, identifies this group with the space of linear maps $G_p\to G_{p+1}$ of degree $k$ modulo the maps $U_{p+1,p+1}N-NU_{pp}$ with $N$ of degree $0$, and the class of the extension with the class of $U_{p+1,p}$, up to a sign depending on conventions. So \cref{lem:splitting} says that an adjacent coefficient is well defined as an element of this group, and that it can be made to vanish by a change of splitting if and only if the extension splits.
\end{remark}

Suppose that $f$ is Morse--Bott--Smale. In the Morse--Bott complex, cup product with $\omega$ is represented by the operator whose diagonal components are cup product with $\omega|_{C_\ell}$ and whose component from $C_\ell$ to $C_u$, for $f(C_u)>f(C_\ell)$, is \cite[\S3.5]{AustinBraam1995}, see also \cite{Wilkin2023},
\begin{equation}\label{eq:AB}
T^{\ell,u}_\omega(a)=(\pi^u)_*\bigl(\pi_\ell^*a\smile\ev^*\omega\bigr),\qquad a\in H^*(C_\ell).
\end{equation}
Here $\pi^u\colon\Fbar^u_\ell\to C_u$ and $\pi_\ell\colon\Fbar^u_\ell\to C_\ell$ are the endpoint maps on the compactified space of points on trajectories, $(\pi^u)_*$ is integration over the fibre, of real dimension $\lambda_u-\lambda_\ell$, and the degree shifts are accounted for by the Thom isomorphisms.

This is the Morse--Bott counterpart of the description of the cup product on the Morse complex by integration over spaces of trajectories \cite{Viterbo1995}. When the differential of the Morse--Bott complex vanishes, as for the moment map of a circle action (\cref{rem:frankel-flow}), the operators \eqref{eq:AB} are the off-diagonal components of $U_\omega$ with respect to the splitting given by the model.

Let $\cP^u_\ell\subset C_u\times C_\ell$ be the set of pairs of endpoints of unbroken trajectories, with projections $p^u$ and $p_\ell$. Suppose that the endpoint maps factor as $\pi^u=p^u\circ\rho$ and $\pi_\ell=p_\ell\circ\rho$ for a proper oriented fibration $\rho\colon\Fbar^u_\ell\to\cP^u_\ell$, as will be the case for adjacent critical manifolds. Then the projection formula gives
\begin{equation}\label{eq:AB-pairs}
T^{\ell,u}_\omega(a)=(p^u)_*\bigl(p_\ell^*a\smile\rho_*\ev^*\omega\bigr).
\end{equation}

In particular, if $\rho_*\ev^*\omega=1\in H^0(\cP^u_\ell)$, then $T^{\ell,u}_\omega=(p^u)_*p_\ell^*$ is push--pull through the space of pairs. This happens, for instance, if $\rho$ is a $\PP^1$-fibration, as in the situation described after \cref{rem:frankel-flow}, and $\ev^*\omega$ restricts to the positive generator $\zeta$ of the second cohomology of each fibre: then $\rho_*\ev^*\omega$ is the locally constant function $\int_{\PP^1}\zeta=1$.

The space of pairs is usually much simpler than the space of trajectories, and for moment maps on moduli spaces it often has a moduli-theoretic meaning of its own \cite{Wilkin2017,Wilkin2025}.

\begin{remark}[Reversing the function]\label{rem:reverse}
Suppose that $X$ is compact and that $f$ is the moment map of a circle action as in \cref{thm:frankel}. Then $-f$ is the moment map of the inverse action, so it is also a perfect Morse--Bott function with the same critical manifolds. Its index at $C_j$ is $\dim_\R X-\dim_\R C_j-\lambda_j$, and its trajectories are those of $f$, traversed in the opposite direction.

The two functions give two additive decompositions of $H^*(X)$ with the same summands. The coefficients \eqref{eq:AB} for $-f$ are push--pull maps through the same spaces of trajectories with the roles of the two endpoint maps exchanged: they lower the critical value of $f$, whereas those of $f$ raise it. Austin and Braam identify the Morse--Bott complexes of $f$ and $-f$ through Poincar\'e duality on the critical manifolds \cite[Cor.~3.12]{AustinBraam1995}. Correspondingly, the projection formula shows that the coefficient of $\omega$ from $C_u$ to $C_\ell$ for $-f$ is, up to sign, the Poincar\'e adjoint of the coefficient from $C_\ell$ to $C_u$ for $f$.

Summing the coefficients which change the critical level by a fixed amount in one direction or the other gives raising and lowering operators on $\bigoplus_jH^*(C_j)$, and one may ask which relations their commutators satisfy. On $\M$ the function $-f$ is not bounded below, and its sublevel sets, which are superlevel sets of $f$, are not compact, so this picture is not available globally. In \cref{sec:reversed} we use only its local part, for adjacent nonminimal critical manifolds, and \cref{thm:B} computes the commutator of the resulting operators for $\omega=\alpha$.
\end{remark}

\section{The moduli space of \texorpdfstring{$\PGL_2$}{PGL2}-Higgs bundles}\label{sec:PGL}

We now apply \cref{sec:background} to the moduli space $\M$. \Cref{sec:moduli} introduces the moduli spaces, the Hitchin map and the Hitchin function, and identifies the core. \Cref{sec:critical,sec:nonminimal} describe the critical manifolds and the Morse decomposition, also when $\M$ is singular. \Cref{sec:tautological} introduces the tautological classes, and \cref{sec:AB-M} explains how the Austin--Braam coefficients will be applied to $\M$. Finally, \cref{sec:perverse} recalls, for comparison, the perverse filtration.

\subsection{Moduli spaces}\label{sec:moduli}
An \emph{$\cL$-twisted Higgs bundle} is a pair $(E,\Phi)$ consisting of a holomorphic vector bundle $E$ on $\Sigma$ and a section $\Phi\in H^0(\End E\otimes\cL)$; for $\cL=K_\Sigma$ these are the Higgs bundles of \cite{Hitchin1987,Simpson1992}. A subbundle $F\subset E$ is \emph{$\Phi$-invariant} if $\Phi(F)\subset F\otimes\cL$. The pair $(E,\Phi)$ is \emph{stable} (respectively \emph{semistable}) if the \textit{slope} $\mu(E) :=\deg E/\rk E$ satisfies $\mu(F)<\mu(E)$ (respectively $\leq$) for every proper nonzero $\Phi$-invariant subbundle $F\subset E$, and \emph{polystable} if it is a direct sum of stable $\cL$-twisted Higgs bundles of the same slope.

Moduli spaces of semistable objects were constructed by Nitsure using geometric invariant theory \cite{Nitsure1991}; see also \cite{Simpson1992,BiswasGothenLogares2011}. Their points are S-equivalence classes, each of which contains a unique polystable object up to isomorphism, namely the associated graded object of a Jordan--H\"older filtration.

Polystability also has a gauge-theoretic characterisation, which is used to define the Hitchin function. Suppose first that $\cL=K_\Sigma$, and fix a K\"ahler form $\omega_\Sigma$ on $\Sigma$ of volume $2\pi$. By theorems of Hitchin \cite{Hitchin1987} (in rank two) and Simpson \cite{Simpson1988}, $(E,\Phi)$ is polystable if and only if $E$ admits a Hermitian metric whose Chern connection $A$ satisfies \emph{Hitchin's equation}
\begin{equation}\label{eq:hitchin}
F_A+[\Phi,\Phi^\dagger]=-\sqrt{-1}\,\mu(E)\,\omega_\Sigma\Id_E,
\end{equation}
where $F_A$ is the curvature of $A$ and $\Phi^\dagger$ is the adjoint of $\Phi$ with respect to the metric.

For general $\cL$ the analogous equation also involves a Hermitian metric on $\cL$, and the same correspondence holds \cite{AlvarezConsulGarciaPrada2003}. When $(E,\Phi)$ is stable the metric solving \eqref{eq:hitchin}, which we call the \emph{harmonic metric}, is unique up to a constant multiple. Correspondingly, the moduli space may be described as the space of solutions of \eqref{eq:hitchin} modulo the unitary gauge group \cite{Hitchin1987}.

An \emph{$\cL$-twisted $\PGL_2$-Higgs bundle} is a pair $(P,\Phi)$ consisting of a holomorphic principal $\PGL_2$-bundle $P$ on $\Sigma$ and a section $\Phi\in H^0(\ad P\otimes\cL)$. Its topological type is the class $\bar d\in\pi_1(\PGL_2)\cong\Z/2$ of $P$, which is the obstruction $w_2(P)\in H^2(\Sigma;\Z/2)$ to lifting $P$ to an $\SL_2$-bundle, coming from the extension $1\to\mu_2\to\SL_2\to\PGL_2\to1$. Since $H^2(\Sigma,\cO_\Sigma^*)=0$, every holomorphic $\PGL_2$-bundle is the projectivisation of a rank two vector bundle $E$, unique up to tensoring by a line bundle, and $\Phi$ is then a trace-free Higgs field on $E$.

Fix $\bar d\in\Z/2$, an integer $d\equiv\bar d\pmod2$ and $\Lambda\in\Pic^d\Sigma$. Let $\M_\Sigma(\SL_2,\Lambda,\cL)$ be the moduli space of rank two $\cL$-twisted Higgs bundles with $\det E\cong\Lambda$ and $\tr\Phi=0$. The group $\Gamma_2:=\Jac(\Sigma)[2]\cong(\Z/2)^{2g}$ acts on it by $M\cdot(E,\Phi)=(E\otimes M,\Phi)$, and by the previous paragraph
\begin{equation}\label{eq:PGL}
\M:=\M_\Sigma(\PGL_2,\bar d,\cL)=\M_\Sigma(\SL_2,\Lambda,\cL)/\Gamma_2
\end{equation}
\cite{HauselThaddeus2003Mirror}.

Since $\Gamma_2$ is finite, $H^*(\M)\cong H^*(\M_\Sigma(\SL_2,\Lambda,\cL))^{\Gamma_2}$; the other $\Gamma_2$-isotypic parts of the $\SL_2$ cohomology appear in \cref{sec:SLGL}. The integer $d$ is not intrinsic: replacing a rank two lift by its tensor product with a line bundle $M$ changes $d$ by $2\deg M$. It is used only after $\Lambda$ has been fixed.

When $\bar d=1$ every semistable point is stable and $\M$ is an orbifold; when $\bar d=0$, $\M$ is singular along its strictly semistable locus. We write $\M^s\subset\M$ for the stable locus.

The group $\C^*$ acts on $\M$ by $z\cdot[E,\Phi]=[E,z\Phi]$. The \emph{Hitchin map}
\[
h\colon\M\to\cA:=H^0(\Sigma,\cL^2),\qquad[E,\Phi]\mapsto\det\Phi,
\]
is well defined on the quotient \eqref{eq:PGL}, proper \cite{Hitchin1987,Nitsure1991}, and $\C^*$-equivariant, $\C^*$ acting on $\cA$ with weight two. Its zero fibre $h^{-1}(0)$ is the \emph{nilpotent cone} of Laumon \cite{laumon1988}.

Since $h(z\cdot x)=z^2h(x)$, every fixed point lies in the nilpotent cone, so the fixed locus is proper, and the properness of $h$ shows that $\lim_{z\to0}z\cdot x$ exists for every $x\in\M$. That is, $\M$ is \emph{semiprojective} in the sense of \cref{def:semiprojective}.

On the smooth part of $\M$ the $L^2$-metric on the space of solutions of \eqref{eq:hitchin} induces a K\"ahler metric (for $\cL=K_\Sigma$, this is the hyperk\"ahler metric of \cite{Hitchin1987}). For this metric the restriction of the action to $\mathrm{U}(1)$ is isometric and Hamiltonian, with moment map, up to normalisation, the \emph{Hitchin function}
\[
f\colon\M\to\R,\qquad f([E,\Phi])=\norm{\Phi}^2_{L^2}=\int_\Sigma|\Phi|^2\,\omega_\Sigma,
\]
the pointwise norm being computed with respect to the harmonic metric \cite[\S7]{Hitchin1987}.

The function $f$ is proper, its critical points are the fixed points of $\C^*$, it is Morse--Bott near every critical point in the smooth locus of $\M$ (\cref{thm:frankel}), and its downward gradient trajectories lie in orbits of $\R_{>0}\subset\C^*$, moving towards $z=0$. We say that $x$ \emph{flows down} to $y$ if $\lim_{z\to0}z\cdot x=y$, and that $x$ \emph{flows up} to $y$ if $\lim_{z\to\infty}z\cdot x=y$.

The core and its topology are described as follows, also for the $\SL_2$ and $\GL_2$ moduli spaces. Write $\M^{\SL}:=\M_\Sigma(\SL_2,\Lambda,\cL)$, and $\M^{\GL}:=\M_\Sigma(\GL_2,d,\cL)$ for the moduli space in which neither the determinant nor the trace is fixed (\cref{sec:SLGL}). Their Hitchin maps are $\det\Phi$ and $(\tr\Phi,\det\Phi)\in H^0(\cL)\oplus H^0(\cL^2)$, again proper \cite{Nitsure1991} and $\C^*$-equivariant, with $\C^*$ acting on $H^0(\cL)$ with weight one.

\begin{lemma}[{\cite{Hausel1998}, \cite[Props.~2.9 and~2.10]{FlorentinoGothenNozad2019}}]\label{lem:core}
Let $X$ be $\M$, $\M^{\SL}$ or $\M^{\GL}$, with Hitchin map $h$. The core of $X$ is the nilpotent cone $h^{-1}(0)$; in particular it is proper. Moreover $h^{-1}(0)$ is a $\mathrm U(1)$-equivariant strong deformation retract of $X$, so restriction $H^*(X)\to H^*(h^{-1}(0))$ is an isomorphism, and so is its $\mathrm U(1)$-equivariant analogue.
\end{lemma}

Florentino, Gothen and Nozad prove this, without the equivariance, for $\cL=K_\Sigma$ and for $G$-Higgs bundles with $G$ any real reductive group \cite[Props.~2.9 and~2.10]{FlorentinoGothenNozad2019}, extending the case of complex semisimple $G$ treated in \cite{BiswasFlorentino2011}. The description of the nilpotent cone as the union of the downward flows goes back to Hausel's thesis \cite{Hausel1998}. Their argument uses only the properness and $\C^*$-equivariance of the Hitchin map, so it applies without change when $\deg\cL>2g-2$. The first step of the argument is already $\mathrm U(1)$-equivariant, and for the second we use the equivariant neighbourhood deformation retractions of Pflaum and Wilkin \cite{PflaumWilkin2019}.

\begin{proof}
If $\lim_{z\to\infty}z\cdot x$ exists, then $h(z\cdot x)$ remains bounded as $z\to\infty$, and since $\C^*$ acts on the base of $h$ with positive weights, $h(x)=0$. Conversely, the orbit of a point of $h^{-1}(0)$ lies in the proper variety $h^{-1}(0)$, so its limit as $z\to\infty$ exists.

For the second statement, fix a norm $\nu$ on the base of $h$ with $\nu(h(z\cdot x))=|z|^2\nu(h(x))$: a Hermitian norm on $H^0(\cL^2)$ for $\M$ and $\M^{\SL}$, and $\nu(a,b)=|a|^2+|b|$, for Hermitian norms on $H^0(\cL)$ and $H^0(\cL^2)$, for $\M^{\GL}$. For $r>0$ put $K_r:=h^{-1}\{\nu\leq r\}$. Writing
\[
s_r(x):=\min\bigl\{1,(r/\nu(h(x)))^{1/2}\bigr\},
\]
with $s_r(x)=1$ when $h(x)=0$, the homotopy
\[
H_r\colon X\times[0,1]\to X,\qquad(x,t)\mapsto\bigl(1-t+t s_r(x)\bigr)\cdot x,
\]
is a strong deformation retraction of $X$ onto $K_r$: it is stationary on $K_r$, where $s_r=1$, and $\nu(h(s_r(x)\cdot x))=s_r(x)^2\nu(h(x))\leq r$. It is $\mathrm U(1)$-equivariant, because $\nu(h(u\cdot x))=\nu(h(x))$ for $|u|=1$, so that $s_r$ is $\mathrm U(1)$-invariant, and because the action of $\R_{>0}\subset\C^*$ commutes with that of $\mathrm U(1)$. As $h$ is proper, the sets $K_r$ form a fundamental system of $\mathrm U(1)$-invariant compact neighbourhoods of $h^{-1}(0)$.

Suppose that $U$ is a $\mathrm U(1)$-invariant neighbourhood of $h^{-1}(0)$ with a $\mathrm U(1)$-equivariant strong deformation retraction $\psi\colon U\times[0,1]\to U$ onto $h^{-1}(0)$, and choose $r$ with $K_r\subset U$. Then
\[
F(x,t):=\begin{cases}H_r(x,2t),&0\leq t\leq\frac12,\\\psi\bigl(H_r(x,1),2t-1\bigr),&\frac12\leq t\leq1,\end{cases}
\]
is a $\mathrm U(1)$-equivariant strong deformation retraction of $X$ onto $h^{-1}(0)$, which proves the second statement.

To construct $U$ and $\psi$ we apply the theorem of Pflaum and Wilkin: if a compact Lie group $G$ acts real-analytically on a real-analytic manifold $P$, and $A\subset X\subset P$ are closed $G$-invariant analytic subsets, then $X$ has a $G$-invariant Whitney (B) regular stratification of which $A$ is a union of strata \cite[Thm.~3.1]{PflaumWilkin2019}, and consequently $A$ has a $G$-invariant open neighbourhood in $X$ with a $G$-equivariant strong deformation retraction onto $A$ \cite[Thm.~1.1]{PflaumWilkin2019}. We take $G=\mathrm U(1)$ and $A=h^{-1}(0)$.

It remains to find $P$. If $X$ is normal, a power of an ample line bundle on $X$ is $\C^*$-linearisable \cite[Thm.~1.6]{Sumihiro1975}, giving a $\C^*$-equivariant locally closed embedding $X\hookrightarrow\PP(V)$ with $V$ a finite-dimensional representation of $\C^*$ \cite[Prop.~1.7]{MumfordFogartyKirwan1994}. And $X$ is normal. As explained in \cref{sec:SLGL}, $\M^{\GL}$ is the quotient of $\Jac(\Sigma)\times H^0(\cL)\times\M^{\SL}$ by a free action of $\Gamma_2$, and $\M=\M^{\SL}/\Gamma_2$ by \eqref{eq:PGL}. If $\bar d=1$, every point of $\M^{\SL}$ is stable, so $\M^{\SL}$ is smooth (proof of \cref{lem:smooth}), hence so is $\M^{\GL}$, and $\M$ is an orbifold. If $\bar d=0$ and $\cL=K_\Sigma$, take $d=0$: $\M^{\GL}$ is normal \cite[Cor.~11.7]{Simpson1994II}, hence so are its \'etale cover $\Jac(\Sigma)\times H^0(K_\Sigma)\times\M^{\SL}$, then $\M^{\SL}$ by flat descent \cite[Cor.~to Thm.~23.9]{Matsumura1986}, and finally $\M=\M^{\SL}/\Gamma_2$. If $\deg\cL>2g-2$, deformations of semistable points of $X$ are unobstructed: with $\mathfrak g_E=\End E$ for $\M^{\GL}$ and $\mathfrak g_E=\End_0E$ otherwise, the obstruction space is Serre dual to $\{\varphi\in H^0(\mathfrak g_E\otimes K_\Sigma\cL^{-1}):[\varphi,\Phi]=0\}$, and such $\varphi$ is a morphism of semistable Higgs bundles $(E,\Phi)\to(E\otimes K_\Sigma\cL^{-1},\Phi)$ of decreasing slope, hence zero. By Luna's \'etale slice theorem \cite{Luna1973}, $X$ is then \'etale-locally a quotient of a smooth variety by a reductive group, hence normal.
Let $\overline X$ be the closure of $X$ in $\PP(V)$. Then $\overline X\setminus X$ is closed and $\C^*$-invariant, so $P:=\PP(V)\setminus(\overline X\setminus X)$ is a $\mathrm U(1)$-invariant open subset of $\PP(V)$, on which $\mathrm U(1)$ acts real-analytically. The sets $X$ and $h^{-1}(0)$ are closed $\mathrm U(1)$-invariant complex-analytic, hence real-analytic, subsets of $P$.

Finally, a $\mathrm U(1)$-equivariant homotopy equivalence induces isomorphisms on ordinary and on $\mathrm U(1)$-equivariant cohomology.
\end{proof}

\subsection{Critical manifolds}\label{sec:critical}
The minimum of $f$ is the locus $\Phi=0$, which is isomorphic to the moduli space $\cN=\cN_\Sigma(\PGL_2,\bar d)$ of semistable $\PGL_2$-bundles. Every other fixed point is the class of a stable Higgs bundle \cite[Prop.~7.1]{Hitchin1987}
\begin{equation}\label{eq:fixed}
x=[L_1\oplus L_2,\phi],\qquad\Phi=\begin{pmatrix}0&0\\\phi&0\end{pmatrix},\qquad0\neq\phi\in H^0(L_1^{-1}L_2\cL),
\end{equation}
where $L_1L_2\cong\Lambda$ and $\deg L_1=\ell$, and we regard $\phi$ as a map $L_1\to L_2\otimes\cL$. Since $L_2=\ker\Phi$ is the only $\Phi$-invariant line subbundle, stability means $\ell>d/2$, while $\phi\neq0$ forces $\deg(L_1^{-1}L_2\cL)\geq0$. Thus
\begin{equation}\label{eq:ell-range}
\tfrac d2<\ell\leq\tfrac12(d+\deg\cL).
\end{equation}

The divisor $D=\divisor\phi$ has degree
\[
m(\ell):=\deg\cL+d-2\ell.
\]
Since $L_2\cong\Lambda L_1^{-1}$ we have $\cO(D)\cong L_1^{-2}\Lambda\cL$, so the point $x$ of $\M_\Sigma(\SL_2,\Lambda,\cL)$ is determined by $D$ together with a square root $L_1$ of $\Lambda\cL(-D)$, and $\Gamma_2$ acts simply transitively on these square roots. Hence the fixed component $C^{\SL}_\ell$ containing $x$ is a $\Gamma_2$-torsor over $\Sym^{m(\ell)}\Sigma$ (when $m(\ell)=0$ it consists of $2^{2g}$ points), $\Gamma_2$ acts freely on it, and
\begin{equation}\label{eq:crit-sym}
C_\ell:=C^{\SL}_\ell/\Gamma_2\cong\Sym^{m(\ell)}\Sigma.
\end{equation}

The critical value $f(C_\ell)$ is a positive multiple of $2\ell-d$ \cite[\S7]{Hitchin1987}. Thus the critical manifolds are ordered by $\ell$, with distinct critical values, and $C_{\ell+1}$ and $C_\ell$ are adjacent in the sense of \cref{sec:trajectories}. Since $m(\ell+1)=m(\ell)-2$, higher critical values correspond to smaller symmetric products, and the top critical manifold is $\Sym^0\Sigma$ or $\Sym^1\Sigma$.

By \cref{thm:frankel}, the negative normal space of $f$ at $x$ is the part of the deformation space on which $\C^*$ acts with negative weight, namely $H^1(L_1^{-1}L_2)$ \cite[\S7]{Hitchin1987}; for the weight decomposition of the deformation complex of a twisted quiver bundle, of which this is a special case, see \cite{GothenKing2005}. As $h^0(L_1^{-1}L_2)=0$, Riemann--Roch gives the Morse index
\begin{equation}\label{eq:index}
\lambda_\ell=2h^1(L_1^{-1}L_2)=2(g-1+2\ell-d).
\end{equation}

\begin{remark}[Real forms]\label{rem:real}
Suppose that $\cL=K_\Sigma$. Higgs bundles $[L_1\oplus L_2,\Phi]$ with $\Phi=\bigl(\begin{smallmatrix}0&\beta\\\phi&0\end{smallmatrix}\bigr)$, $\beta\colon L_2\to L_1\otimes K_\Sigma$, correspond under non-abelian Hodge theory to representations of $\pi_1(\Sigma)$ in $\mathrm{PSL}(2,\R)$, with Euler number $\tau=\deg L_1-\deg L_2=2\ell-d$. Hitchin showed that for $0<\tau\leq2g-2$ the locus of these Higgs bundles is a vector bundle over $\Sym^{2g-2-\tau}\Sigma$, whose projection sends a Higgs bundle to $\divisor\phi$ and whose zero section, $\beta=0$, is $C_\ell$ \cite[\S10]{Hitchin1987}. Thus the correspondence $\cP^{\ell+1}_\ell$ relates the zero sections of the components with Euler numbers $\tau+2$ and $\tau$. The trajectories between them leave this real locus. Indeed, if a Higgs field of the above form is nilpotent then $\beta\phi=0$, so one of $\beta$ and $\phi$ vanishes and $\ker\Phi$ is a direct summand of the underlying bundle. On the other hand, a point other than its endpoints on a trajectory leaving a critical point $[L_1'\oplus L_2',\phi']$ is a non-split extension \eqref{eq:ext} of $L_1'$ by $\ker\Phi=L_2'$ (\cref{sec:flows}; see also \cref{lem:higgs,lem:extension}). For the Morse theory of moduli spaces of $\mathrm U(p,q)$-Higgs bundles, in which the Toledo invariant plays the role of $\tau$, see \cite{BradlowGarciaPradaGothen2003}; for wobbly fixed points of type $(n_0,n_1)$ and their relation to $\mathrm U(n_0,n_1)$-Higgs bundles, see \cite{PeonNieto2023}.
\end{remark}

\begin{lemma}\label{lem:smooth}
Every point of $\M$ that flows down, or up, to a nonminimal critical point is stable, and $\M$ is smooth there. In particular each $C_\ell$ lies in the smooth part of $\M$.
\end{lemma}

\begin{proof}
Stability is an open condition preserved by the $\C^*$-action. If $z\cdot y$ converges to a stable point as $z\to0$ or $z\to\infty$, then $z\cdot y$ is stable for some $z$, and hence so is $y$. Since $\cL=K_\Sigma$ or $\deg\cL>2g-2$, the deformation theory of stable trace-free $\cL$-twisted Higgs bundles is unobstructed \cite{Nitsure1991,BiswasGothenLogares2011,GothenKing2005}, so $\M_\Sigma(\SL_2,\Lambda,\cL)$ is smooth at stable points.

Finally, $\Gamma_2$ commutes with $\C^*$, so the stabiliser of $y$ in $\Gamma_2$ fixes the limit of $y$. Since $\Gamma_2$ acts freely on $C^{\SL}_\ell$, this stabiliser is trivial, and the quotient \eqref{eq:PGL} is smooth at $y$.
\end{proof}

\begin{proposition}\label{prop:perfect}
The function $f$ is perfect: with rational coefficients, $H^*(\M)$ carries a filtration whose graded pieces are $H^*(\cN)$ and $H^{*-\lambda_\ell}(C_\ell)$ for $\ell$ in the range \eqref{eq:ell-range}. In particular there is an additive isomorphism \eqref{eq:intro-perfect}.
\end{proposition}

For $\bar d=1$, where $\M$ is an orbifold, this is the perfection of the moment map of a circle action (\cref{thm:frankel}; see \cite{Frankel1959,Kirwan1984}), as in \cite{Hitchin1987,HauselThaddeus2003Relations}. The following proof applies to both values of $\bar d$. The point is that, by \cref{lem:smooth}, every singular point of the core of $\M$ lies in the minimum $\cN$.

\begin{proof}
The fixed components of $\M$ are $\cN$ and the $C_\ell$. By \cref{lem:smooth}, each set $W^-_{C_\ell}$ of points flowing up to $C_\ell$ lies in the smooth locus, so it is an affine bundle over $C_\ell$ with fibre $H^1(L_1^{-1}L_2)$, of real dimension $\lambda_\ell$ (\cref{sec:BB}). On the other hand $W^-_\cN=\cN$: if $y$ flows up to $\cN$, then since $f(z\cdot y)$ increases with $z\in\R_{>0}$ we have $f(y)\leq f(\cN)=0$, so $y\in\cN$. By \cref{lem:core} and \cref{prop:CG},
\begin{equation}\label{eq:dimension-count}
H^*(\M)\cong H^*(\Core(\M))\cong H^*(\cN)\oplus\bigoplus_\ell H^{*-\lambda_\ell}(C_\ell).
\end{equation}

Now consider the filtration of $\M$ by the sets $X_j$ of points flowing down to $\cN$ or to one of the $j$ lowest nonminimal critical manifolds, as in \cref{sec:MB}; they are open by the argument given there, with the action of $\R_{>0}$ in place of the gradient flow. Its spectral sequence \eqref{eq:MBSS} is defined although $\M$ may be singular. Its first term is the sum of $H^*(X_0)$ and the groups $H^*(X_j,X_{j-1})$, $j\geq1$, which we identify in turn.

The flow retracts $X_0$ onto $\cN$, so $H^*(X_0)\cong H^*(\cN)$. If $C_\ell$ is the critical manifold added at step $j\geq1$, then $X_j\setminus X_{j-1}=W^+_{C_\ell}$ is closed in $X_j$ and, by \cref{lem:smooth}, contained in the smooth locus, where it is a submanifold whose normal bundle restricts to $N^-_{C_\ell}$ on $C_\ell$. Excision to a tubular neighbourhood of $W^+_{C_\ell}$ in the smooth locus and the Thom isomorphism give, as in \eqref{eq:thom},
\[
H^*(X_j,X_{j-1})\cong H^{*-\lambda_\ell}(W^+_{C_\ell})\cong H^{*-\lambda_\ell}(C_\ell).
\]
Comparing with \eqref{eq:dimension-count}, the total dimension of the first term equals $\dim H^k(\M)$ in each degree $k$, so the spectral sequence degenerates at $E_1$ (\cref{sec:MB}). This is the statement.
\end{proof}

\subsection{The nonminimal part}\label{sec:nonminimal}
Let $W_{\min}\subset\M$ be the set of points that flow down to $\cN$, that is, the set $X_0$ in the proof of \cref{prop:perfect}. A stable Higgs bundle $(E,\Phi)$ flows down to $\cN$ if $E$ is semistable, and otherwise to $[L_1'\oplus E/L_1',\phi']$, where $L_1'\subset E$ is the maximal destabilising subbundle \cite{Hitchin1987}, \cite{Hausel1998}. In other words, in rank two the Bia\l ynicki-Birula stratification agrees with the Shatz stratification by the Harder--Narasimhan type of the underlying bundle; in higher rank the two differ \cite{GothenZunigaRojas2017}. Hence $W_{\min}$ is the open set of points represented by Higgs bundles with semistable underlying bundle, and by \cref{lem:smooth} its complement lies in the smooth part of $\M^s$.

\begin{lemma}\label{lem:nonminimal}
Restriction to $W_{\min}$ gives a split short exact sequence
\[
0\to H^*(\M,W_{\min})\to H^*(\M)\to H^*(\cN)\to0,
\]
and the filtration induced on $H^*(\M,W_{\min})$ has graded pieces $H^{*-\lambda_\ell}(C_\ell)$, with $\ell$ in the range \eqref{eq:ell-range}. Moreover $H^*(\M,W_{\min})\cong H^*(\M^s,\M^s\cap W_{\min})$, so every class $\omega\in H^*(\M^s)$ acts on $H^*(\M,W_{\min})$ by cup product, preserving this filtration.
\end{lemma}

\begin{proof}
The flow retracts $W_{\min}$ onto $\cN$, so $H^*(W_{\min})\cong H^*(\cN)$, and by \cref{prop:perfect} the restriction $H^*(\M)\to H^*(W_{\min})$ is surjective. The long exact sequence of the pair gives the short exact sequence, which splits over $\Q$, and the statement about the filtration.

The polystable representative of a strictly semistable point is a direct sum of two Higgs line bundles of the same degree, whose underlying bundle is semistable. So the closed set $\M\setminus\M^s$ is contained in the open set $W_{\min}$, and excision gives $H^*(\M,W_{\min})\cong H^*(\M^s,\M^s\cap W_{\min})$. The last statement is the relative cup product
\[
H^*(\M^s,\M^s\cap W_{\min})\otimes H^*(\M^s)\to H^*(\M^s,\M^s\cap W_{\min}),
\]
which preserves the Morse filtration because the latter is defined by restriction to the open subsets of points flowing down below given critical values.
\end{proof}

\cref{lem:nonminimal} is needed to make precise in what sense cup product with $\alpha$ acts when $\bar d=0$, where $\alpha$ is only defined on $\M^s$.

\subsection{Tautological classes}\label{sec:tautological}
The moduli stack of stable $\PGL_2$-Higgs bundles carries a universal projective bundle, and since $\M^s$ has finite stabilisers its rational characteristic classes descend to $\M^s$. Let
\[
\PP\EE\to\M^s\times\Sigma
\]
denote this bundle (for $\bar d=1$ we have $\M^s=\M$), and define its normalised second characteristic class by $c_2(\PP\EE):=\frac14c_2(\ad\PP\EE)$. If $\EE$ is a rank two lift of $\PP\EE$ over an open set, then $\ad\PP\EE\cong\End_0\EE$ and
\begin{equation}\label{eq:c2P}
c_2(\PP\EE)=c_2(\EE)-\tfrac14c_1(\EE)^2,
\end{equation}
which is unchanged when $\EE$ is twisted by a line bundle pulled back from the base.

Two rank two families of stable Higgs bundles with isomorphic fibres differ by such a twist, since stable objects are simple (cf.\ \cite[\S\S4--5]{HauselThaddeus2004Generators}). Hence \eqref{eq:c2P} may be computed from a rank two lift of any family under consideration.

We write the K\"unneth decomposition as
\begin{equation}\label{eq:kunneth}
c_2(\PP\EE)=\alpha\otimes\pt+\sum_{j=1}^{2g}\psi_j\otimes e_j+\beta\otimes1,
\end{equation}
with $\alpha\in H^2(\M^s)$, $\psi_j\in H^3(\M^s)$ and $\beta\in H^4(\M^s)$. These are the tautological classes; for $\cL=K_\Sigma$ and $\bar d=1$ they generate the cohomology ring \cite{HauselThaddeus2004Generators,Markman2002}. Equation \eqref{eq:kunneth} fixes the normalisation of $\alpha$ used throughout.

\subsection{Matrix coefficients on \texorpdfstring{$\M$}{M}}\label{sec:AB-M}
We apply \cref{sec:AB} to $\M$ as follows. By \cref{lem:smooth} and the Morse--Bott--Smale property between nonminimal critical manifolds \cite[Prop.~5.2]{Wilkin2025}, all spaces of trajectories between nonminimal critical manifolds are smooth and lie in $\M^s$, and \eqref{eq:AB} is applied only to them.

For $\bar d=0$ we use it for the nonminimal part $H^*(\M,W_{\min})$ of \cref{lem:nonminimal} and classes $\omega\in H^*(\M^s)$. No coefficient involving the minimum is considered in this paper.

\subsection{The perverse filtration}\label{sec:perverse}
For comparison with the Morse filtration, we recall the filtration of $H^*(\M)$ defined by the Hitchin map; it is not used in the proofs. Suppose that $\cL=K_\Sigma$ and $\bar d=1$, so that $\M$ is an orbifold of complex dimension $6g-6$ and $h$ is proper with fibres of dimension $3g-3$. The decomposition theorem of Beilinson, Bernstein, Deligne and Gabber \cite{BeilinsonBernsteinDeligne1982}, applied to $Rh_*\Q_\M$, defines the \emph{perverse filtration} \cite{deCataldoHauselMigliorini2012}
\[
P_0H^*(\M)\subset P_1H^*(\M)\subset\dots\subset P_{6g-6}H^*(\M)=H^*(\M).
\]

If $\eta\in H^2(\M)$ is relatively ample for $h$, the relative hard Lefschetz theorem \cite{BeilinsonBernsteinDeligne1982} gives isomorphisms
\[
\eta^i\smile\colon\Gr^P_{3g-3-i}H^*(\M)\xrightarrow{\ \sim\ }\Gr^P_{3g-3+i}H^{*+2i}(\M),\qquad i\geq0.
\]
Thus cup product with $\eta$ extends to an action of $\sltwo$ on $\Gr^PH^*(\M)$ in which the Cartan element acts on $\Gr^P_k$ by $k-3g+3$.

De Cataldo, Hausel and Migliorini showed that $\alpha$ is relatively ample, and that the perverse filtration corresponds to the weight filtration of the character variety under non-abelian Hodge theory \cite{deCataldoHauselMigliorini2012}. This ``$P=W$'' statement has since been proved for $\GL_n$ and $\PGL_n$ in coprime degree \cite{MaulikShen2024,HauselMellitMinetsSchiffmann2022,MaulikShenYin2025}.

The Morse filtration of \cref{prop:perfect} is a third filtration of $H^*(\M)$, a priori unrelated to the perverse and weight filtrations; see \cref{rem:rhl}.

\section{Gradient trajectories between nonminimal critical manifolds}\label{sec:flows}

This section recalls, mostly from \cite{Wilkin2025}, the gradient trajectories between nonminimal critical points. The fixed-determinant, trace-free locus is invariant under the flow, and the flow commutes with the action of $\Gamma_2$ \cite[\S9]{HauselThaddeus2003Mirror}, so the classification may be carried out for rank two Higgs bundles and then descended to $\M$. We use the notation \eqref{eq:fixed} throughout.

\subsection{Trajectories leaving a critical point}
Let $x=[L_1\oplus L_2,\phi]\in C_\ell$. By \cite[\S3]{HauselHitchin2022}, a stable Higgs bundle $(E,\Phi)$ flows up to $x$ if and only if $E$ is an extension
\begin{equation}\label{eq:ext}
0\to L_2\to E\to L_1\to0
\end{equation}
and $\Phi$ is the composite
\[
E\to L_1\xrightarrow{\ \phi\ }L_2\otimes\cL\to E\otimes\cL.
\]
The unstable manifold of $x$ is identified $\C^*$-equivariantly with the negative normal space $H^1(L_1^{-1}L_2)$ \cite[Prop.~2.1]{HauselHitchin2022}, the extension class $e=0$ corresponding to $x$ itself. The trajectories leaving $x$ are the orbits $\C^*\cdot e$, parametrised by $[e]\in\PP H^1(L_1^{-1}L_2)$.

If $E$ is semistable, $(E,\Phi)$ flows down to $\cN$. Otherwise its downward limit is
\begin{equation}\label{eq:down-limit}
\lim_{z\to0}(E,z\Phi)=[L_1'\oplus E/L_1',\phi'],
\end{equation}
where $L_1'\subset E$ is the maximal destabilising subbundle \cite{Hitchin1987}.

As $L_1'$ is not $\Phi$-invariant, it maps nontrivially to $L_1$, so $L_1'\cong L_1(-D)$ and $E/L_1'\cong L_2(D)$ for an effective divisor $D$: the two summands undergo simultaneous and opposite Hecke modifications. Which subsheaves $L_1(-D)\subset L_1$ lift to $E$ is decided by the following lemma.

\begin{lemma}[{\cite[Lem.~3.1]{NarasimhanRamanan1969}}; see also {\cite{LangeNarasimhan1983}}]\label{lem:NR}
Let $E$ be an extension \eqref{eq:ext} with class $0\neq e\in H^1(L_1^{-1}L_2)$, and let $i\colon L_1'\hookrightarrow L_1$ be a subsheaf. Then $L_1'$ lifts to a subsheaf of $E$ if and only if $i^*e=0$ in $H^1(L_1'^{-1}L_2)$. The lift is a subbundle if and only if there is no subsheaf $L_1'\subsetneq L_1''\subseteq L_1$ to which $e$ also pulls back to zero.
\end{lemma}

Suppose that $2\ell-d\geq3$, that is, that $C_{\ell-1}$ is also nonminimal. Then $L_1L_2^{-1}K_\Sigma$ has degree at least $2g+1$, and its complete linear system gives an embedding
\begin{equation}\label{eq:iota}
\iota\colon\Sigma\hookrightarrow\PP H^0(L_1L_2^{-1}K_\Sigma)^*\cong\PP H^1(L_1^{-1}L_2),
\end{equation}
the isomorphism being Serre duality.

For an effective divisor $D$ of degree $\delta$, the sequence
\[
0\to L_1^{-1}L_2\to L_1^{-1}L_2(D)\to L_1^{-1}L_2(D)|_D\to0
\]
has a connecting map
\[
\partial_D\colon H^0\bigl(L_1^{-1}L_2(D)|_D\bigr)\to H^1(L_1^{-1}L_2)
\]
whose image is the kernel of $i^*$ for $i\colon L_1(-D)\hookrightarrow L_1$. Its projectivisation is the linear span $\langle D\rangle$ of $D$ on $\iota(\Sigma)$, which has dimension $\delta-1$ in the range considered below, multiplicities being accounted for by osculation \cite[Lem.~3.2]{Wilkin2025}, \cite[Prop.~2.4]{Hitching2013}. Let $\Sec^\delta(\Sigma)$ be the union of these spans over $D\in\Sym^\delta\Sigma$, with $\Sec^0(\Sigma)=\emptyset$.

\begin{proposition}[{\cite[Thm.~4.8 and \S4.2]{Wilkin2025}, \cite{Wilkin2020}}]\label{prop:classification}
Let $x=[L_1\oplus L_2,\phi]\in C_\ell$ and $\delta\geq1$ with $C_{\ell-\delta}$ nonminimal. The trajectory leaving $x$ with class $[e]$ flows down to a point of $C_{\ell-\delta}$ if and only if $[e]\in\Sec^\delta(\Sigma)\setminus\Sec^{\delta-1}(\Sigma)$. In that case, if $[e]\in\langle D\rangle$ with $D\in\Sym^\delta\Sigma$, its lower limit is
\[
[L_1(-D)\oplus L_2(D),\phi \otimes s_D^2],
\]
where $\phi \otimes s_D^2$ denotes the composite
\[
L_1(-D)\hookrightarrow L_1\xrightarrow{\phi}L_2\otimes\cL\hookrightarrow L_2(D)\otimes\cL.
\]
\end{proposition}

\begin{corollary}\label{cor:adjacent}
The trajectories from $x\in C_\ell$ to $C_{\ell-1}$ are those with $[e]=\iota(p)$ for $p\in\Sigma$, and the trajectory with $[e]=\iota(p)$ flows down to $[L_1(-p)\oplus L_2(p),\phi \otimes s_p^2]$.
\end{corollary}

\begin{proof}[Sketch of proof of \cref{prop:classification}]
By the above, $e\in\ker i^*=\im\partial_D$ exactly when $[e]\in\langle D\rangle$. Tensoring \eqref{eq:ext} by $L_1^{-1}(D)$ gives
\[
0\to L_1^{-1}L_2(D)\to E\otimes L_1^{-1}(D)\to\cO(D)\to0,
\]
whose connecting map sends $s_D$ to $i^*e$. So if $i^*e=0$ then $s_D$ lifts, giving an injection $L_1(-D)\hookrightarrow E$, which is a subbundle when $[e]\notin\Sec^{\delta-1}(\Sigma)$ by \cref{lem:NR}. Since $\det E\cong L_1L_2$, the quotient is $L_2(D)$, and the destabilising sequence
\[
0\to L_1(-D)\to E\to L_2(D)\to0
\]
determines the lower limit by \eqref{eq:down-limit}.

The Higgs field along the trajectory is computed gauge-theoretically in \cite[\S4.2]{Wilkin2025}. At the lower limit it is the composite of $\phi$ with the two modifications $L_1(-D)\hookrightarrow L_1$ and $L_2\hookrightarrow L_2(D)$, and so acquires a zero of order $2m_j$ at each point of $D$ of multiplicity $m_j$. For $\cL=K_\Sigma$, Hausel and Hitchin obtain the fixed points of type $(1,\dots,1)$ from the uniformising Higgs bundle by Hecke transformations, and use Hecke curves in the nilpotent cone to detect the repeated zeros that such modifications create \cite[\S4.2.2]{HauselHitchin2022}.
\end{proof}

\begin{corollary}\label{cor:wobbly}
Let $x=[L_1\oplus L_2,\phi]$ be a nonminimal critical point of $f$. The following are equivalent:
\begin{enumerate}[label=\textup{(\roman*)}]
\item some point of the nilpotent cone $h^{-1}(0)$ other than $x$ flows down to $x$;
\item $x$ is the lower endpoint of a gradient trajectory leaving a nonminimal critical manifold;
\item $\divisor\phi$ is non-reduced.
\end{enumerate}
\end{corollary}

\begin{proof}
If $y\neq x$ lies in $h^{-1}(0)$ and flows down to $x$, then $y$ is not fixed, and by \cref{lem:core} it flows up to a fixed point $x'$. The orbit of $y$ is a trajectory from $x'$ to $x$, and $f(x')>f(x)>0$, so $x'$ is nonminimal; thus (i) implies (ii). If $x$ is the lower endpoint of a trajectory leaving $x'=[L_1'\oplus L_2',\phi']$, then by \cref{prop:classification} $\divisor\phi=\divisor\phi'+2D$ with $D$ effective and nonzero, which is (iii). Conversely, if $\divisor\phi=Z+2p$, then $\deg Z=m(\ell)-2\geq0$, so $C_{\ell+1}$ is a nonminimal critical manifold, and by \cref{cor:adjacent} there is a trajectory from the point of $C_{\ell+1}$ with divisor $Z$ to $x$. Its interior points flow up to a fixed point, so they lie in $h^{-1}(0)$ by \cref{lem:core}, and they flow down to $x$; this is (i).
\end{proof}

For $\cL=K_\Sigma$, condition (i) says that $x$ is not \emph{very stable} in the sense of Hausel and Hitchin, so the equivalence of (i) and (iii) is the rank two case of their theorem that a fixed point of type $(1,\dots,1)$ is very stable exactly when the sum of the divisors of the components of its Higgs field is reduced \cite[Thm.~4.16]{HauselHitchin2022}. The non-very stable fixed points are called \emph{wobbly}; see \cite{PaulyPeonNieto2019,PeonNieto2024} for the case of vector bundles, \cite{PeonNieto2023} for fixed points of type $(n_0,n_1)$, \cite{FrancoGothenOliveiraPeonNieto2024} for their relation to the Narasimhan--Ramanan branes, and \cite{Gonzalez2025} for $G$-Higgs bundles with generically regular Higgs field. For general $\cL$, \cref{cor:wobbly} is the analogous statement.

\subsection{Spaces of pairs and compactified trajectories}\label{sec:pairs}
On $\M$ a critical point is determined by the divisor of its Higgs field, and $\divisor(\phi \otimes s_D^2)=\divisor\phi+2D$. Hence, for $u>\ell$, $m=m(u)$ and $\delta=u-\ell$, the space of pairs of endpoints of unbroken trajectories from $C_u$ down to $C_\ell$ is the image
\begin{equation}\label{eq:pairs}
\cP^u_\ell=\Psi_{m,\delta}\bigl(\Sym^m\Sigma\times\Sym^\delta\Sigma\bigr)\subset\Sym^m\Sigma\times\Sym^{m+2\delta}\Sigma
\end{equation}
of the map
\[
\Psi_{m,\delta}\colon\Sym^m\Sigma\times\Sym^\delta\Sigma\to\Sym^m\Sigma\times\Sym^{m+2\delta}\Sigma,\qquad(Z,D)\mapsto(Z,Z+2D).
\]
We write $j_{m,\delta}(Z,D)=Z+2D$, so that $j_m=j_{m,1}$.

The map $\Psi_{m,1}$ is a closed embedding: it is injective, since $Z$ and $Z+2p$ determine $p$, and it is an immersion, since in local coordinates the derivative of $q\mapsto\prod_i(z-a_i)\cdot(z-q)^2$ with respect to $q$ is the nonzero polynomial $-2(z-q)\prod_i(z-a_i)$. Thus, with $m=m(\ell+1)$,
\[
\cP^{\ell+1}_\ell\cong\Sym^m\Sigma\times\Sigma,\qquad p^{\ell+1}=\pr_m,\qquad p_\ell=j_m.
\]

The Morse--Bott--Smale condition holds between nonminimal critical manifolds \cite[Prop.~5.2]{Wilkin2025}, so the spaces of trajectories between them are smooth; we orient them, and the critical manifolds, by their complex orientations.

For an adjacent pair $C_{\ell+1}$, $C_\ell$ there are no broken trajectories, and by \cref{cor:adjacent} each $(x_\infty,x_0)\in\cP^{\ell+1}_\ell$ is joined by exactly one $\C^*$-orbit, that of an extension class $e$ with $[e]=\iota(p)$. Adjoining the two limits of each orbit, the compactified trajectory space is a $\PP^1$-fibration
\[
\rho\colon\Fbar^{\ell+1}_\ell\to\cP^{\ell+1}_\ell,
\]
whose fibre over $(x_\infty,x_0)$ is the closure of that orbit, and the endpoint maps factor through $\rho$:
\begin{equation}\label{eq:diagram}
\begin{tikzcd}[column sep=1.2em,row sep=2.4em]
& \Fbar^{\ell+1}_\ell \arrow[d,"\rho"] \arrow[ddl,bend right=32,"\pi^{\ell+1}"'] \arrow[ddr,bend left=32,"\pi_\ell"] & \\
& \cP^{\ell+1}_\ell\cong\Sym^m\Sigma\times\Sigma \arrow[dl,"p^{\ell+1}=\pr_m" near start] \arrow[dr,"p_\ell=j_m"' near start] & \\
C_{\ell+1}\cong\Sym^m\Sigma & & C_\ell\cong\Sym^{m+2}\Sigma
\end{tikzcd}
\end{equation}

\begin{remark}\label{rem:pairs}
The spaces of pairs are Hecke correspondences between Higgs bundles in the sense of \cite{Wilkin2020,Wilkin2025}. The critical $\PGL_2$-Higgs bundles are also the base of the flip loci in Thaddeus's wall-crossing for rank two $\sigma$-stable pairs of fixed determinant \cite{Thaddeus1994,BradlowDaskalopoulos1991,BradlowDaskalopoulos1993}, and these flips arise from the Morse theory of a circle action on a K\"ahler manifold whose symplectic quotients are the moduli spaces of pairs \cite{BradlowDaskalopoulosWentworth1996}. It would be interesting to compare the correspondences $\cP^{\ell+1}_\ell$ with the geometry of these flips; we do not do so here.
\end{remark}

\section{The family over a compactified trajectory}\label{sec:family}

Throughout this section we fix an adjacent pair of nonminimal critical manifolds and a point
\begin{equation}\label{eq:pair}
(x_\infty,x_0)=\bigl([L_1\oplus L_2,\phi],\ [L_1(-p)\oplus L_2(p),\phi_p]\bigr)\in\cP^{\ell+1}_\ell\subset C_{\ell+1}\times C_\ell,
\end{equation}
so that $\deg L_1=\ell+1$, $\phi\colon L_1\to L_2\otimes\cL$ is nonzero, and
\begin{equation}\label{eq:phip}
\phi_p:=(\jmath_2\otimes1_\cL)\circ\phi\circ\jmath_1\colon L_1(-p)\to L_2(p)\otimes\cL
\end{equation}
for the canonical inclusions $\jmath_1\colon L_1(-p)\hookrightarrow L_1$ and $\jmath_2\colon L_2\hookrightarrow L_2(p)$; thus $\divisor\phi_p=\divisor\phi+2p$. Since $x_0$ is a nonminimal critical point, $\ell>d/2$, that is,
\begin{equation}\label{eq:standing}
\deg L_2+1<\tfrac12(\deg L_1+\deg L_2).
\end{equation}

We construct the family of Higgs bundles over the closure of the orbit from $x_\infty$ to $x_0$ in steps, so that the point at which each hypothesis is used is visible:
\begin{enumerate}[label=\textup{(\roman*)}]
\item a rank two bundle on $\PP^1\times\Sigma$, as the kernel of an explicit surjection (\cref{lem:elementary});
\item its Higgs field, and the stability of every fibre (\cref{lem:higgs});
\item the extension class of the general fibre (\cref{lem:extension});
\item the identification with the compactified orbit (\cref{lem:orbit}).
\end{enumerate}
\Cref{prop:alpha} then computes the restriction of $\alpha$ by Grothendieck--Riemann--Roch. The construction of the Hecke curves is similar to that involved in the proof of \cite[Thm.~4.16]{HauselHitchin2022}; our presentation allows for the Chern class computation that follows.

\subsection{The elementary transformation}
Consider the quotient
\begin{equation}\label{eq:Qp}
0\to L_2\to L_2(p)\xrightarrow{q_2}Q_p\to0,\qquad Q_p:=L_2(p)/L_2,
\end{equation}
a skyscraper sheaf of length one at $p$, and let $V_p:=H^0(\Sigma,Q_p)$, a line with no preferred basis. Choose an isomorphism $\kappa_p\colon L_1|_p\to V_p$, and let $q_1\colon L_1\to Q_p$ be evaluation at $p$ followed by $\kappa_p$, where we identify $Q_p$ with the skyscraper sheaf at $p$ with stalk $V_p$. Thus $q_1$ and $q_2$ are surjections onto the same sheaf, with kernels $L_1(-p)$ and $L_2$.

Let $Y=\PP^1\times\Sigma$, with projections $\pr_{\PP^1}$ and $\pr_\Sigma$; let $D_p=\PP^1\times\{p\}$, with inclusion $i_p\colon D_p\hookrightarrow Y$ and isomorphism $\pi_p=\pr_{\PP^1}|_{D_p}\colon D_p\to\PP^1$; and let $\cQ_p=V_p\otimes\cO_{D_p}$. Pulling back $q_1$ and $q_2$ gives morphisms
\[
\tilde q_1\colon\pr_\Sigma^*L_1\to i_{p*}\cQ_p,\qquad\tilde q_2\colon\pr_\Sigma^*L_2(p)\to i_{p*}\cQ_p,
\]
given by restriction to $D_p$ followed by $\kappa_p$, respectively by the identification $L_2(p)|_p\cong V_p$ induced by $q_2$.

With $t_0,t_1\in H^0(\PP^1,\cO(1))$ the homogeneous coordinates, define
\begin{equation}\label{eq:qmap}
\begin{gathered}
q\colon\pr_\Sigma^*L_1\oplus\pr_\Sigma^*L_2(p)\to i_{p*}\bigl(\cQ_p\otimes\pi_p^*\cO_{\PP^1}(1)\bigr),\\
(s_1,s_2)\mapsto t_0\tilde q_1(s_1)-t_1\tilde q_2(s_2).
\end{gathered}
\end{equation}
At each point of $D_p$ one of $t_0,t_1$ is nonzero and both $\tilde q_i$ are surjective, so $q$ is surjective. Define $\cS$ by the exact sequence
\begin{equation}\label{eq:S}
0\to\cS\to\pr_\Sigma^*L_1\oplus\pr_\Sigma^*L_2(p)\xrightarrow{\ q\ }i_{p*}\bigl(\cQ_p\otimes\pi_p^*\cO_{\PP^1}(1)\bigr)\to0.
\end{equation}
This is the elementary transformation of $\pr_\Sigma^*(L_1\oplus L_2(p))$ along $D_p$ determined by the tautological family of lines in the fibre $(L_1\oplus L_2(p))_p$, parametrised by $\PP\bigl((L_1\oplus L_2(p))_p\bigr)\cong\PP^1$. It is the construction that defines Hecke curves \cite{NarasimhanRamanan1978,HwangRamanan2004}.

The sign in \eqref{eq:qmap} is a convention, chosen so that the extension class of the fibre over $z=t_0/t_1$ is $z\,e_p$ (\cref{lem:extension}); with the opposite sign the local frames and the extension class below change sign. For $t\in\PP^1$ let $\nu_t\colon\Sigma\to Y$, $y\mapsto(t,y)$, and put $\cS_t:=\nu_t^*\cS$.

\begin{lemma}[The elementary transformation]\label{lem:elementary}
The sheaf $\cS$ is a rank two vector bundle on $Y$ with $\det\cS\cong\pr_\Sigma^*(L_1L_2)$. For every $t=[t_0:t_1]\in\PP^1$ the restriction of \eqref{eq:S} to $\{t\}\times\Sigma$ is the exact sequence
\begin{equation}\label{eq:St}
0\to\cS_t\to L_1\oplus L_2(p)\xrightarrow{\ t_0q_1-t_1q_2\ }Q_p\to0.
\end{equation}
In particular
\[
\cS_{[0:1]}=L_1\oplus\ker q_2\cong L_1\oplus L_2,\qquad\cS_{[1:0]}=\ker q_1\oplus L_2(p)\cong L_1(-p)\oplus L_2(p).
\]
\end{lemma}

\begin{proof}
Away from $D_p$ the target of $q$ vanishes and $\cS=\pr_\Sigma^*L_1\oplus\pr_\Sigma^*L_2(p)$. Near a point of $D_p$, let $w$ be a local coordinate on $\Sigma$ centred at $p$, pulled back to $Y$, so that $D_p=\{w=0\}$, and choose local frames $\varepsilon_1$ of $\pr_\Sigma^*L_1$ and $\varepsilon_2$ of $\pr_\Sigma^*L_2(p)$ with $\tilde q_1(\varepsilon_1)=\tilde q_2(\varepsilon_2)$. On the chart $t_1\neq0$, with $z=t_0/t_1$, a local section $a\varepsilon_1+b\varepsilon_2$ lies in $\cS$ if and only if $(za-b)|_{D_p}=0$, that is, $b=za+wc$ for a local function $c$. Hence
\[
a\varepsilon_1+b\varepsilon_2=a\,(\varepsilon_1+z\varepsilon_2)+c\,(w\varepsilon_2),
\]
so $\cS$ is free on $\varepsilon_1+z\varepsilon_2$ and $w\varepsilon_2$.

On the chart $t_0\neq0$ the same argument, with $v=t_1/t_0$ and the summands exchanged, gives the frame $v\varepsilon_1+\varepsilon_2$, $w\varepsilon_1$. Thus $\cS$ is locally free of rank two. Since $(\varepsilon_1+z\varepsilon_2)\wedge w\varepsilon_2=w\,\varepsilon_1\wedge \varepsilon_2$, and similarly on the other chart,
\[
\det\cS\cong\pr_\Sigma^*\bigl(L_1\otimes L_2(p)\bigr)\otimes\cO_Y(-D_p)\cong\pr_\Sigma^*(L_1L_2),
\]
as $\cO_Y(D_p)\cong\pr_\Sigma^*\cO_\Sigma(p)$.

For the fibres, restrict the frame to $\{t\}\times\Sigma$ and continue to write $w$ for the restriction of $w$. On the chart $t_1\neq0$, the images of the frame in $L_1\oplus L_2(p)$ are $\varepsilon_1+z\varepsilon_2$ and $w\varepsilon_2$, with $z$ now constant. They generate exactly the local sections whose value at $p$ lies in the line spanned by $\varepsilon_1+z\varepsilon_2$, which is the kernel of $t_0q_1-t_1q_2$ at $p$, and they are linearly independent away from $p$; so $\cS_t\to L_1\oplus L_2(p)$ is injective with image $\ker(t_0q_1-t_1q_2)$, which is \eqref{eq:St}.

The chart $t_0\neq0$ is identical. At $z=0$ the generators are $\varepsilon_1$ and $w\varepsilon_2$, which span $L_1\oplus L_2$; at $v=0$ they are $w\varepsilon_1$ and $\varepsilon_2$, which span $L_1(-p)\oplus L_2(p)$.
\end{proof}

\subsection{The Higgs field}
Since $\tilde q_2$ vanishes on $\pr_\Sigma^*L_2\subset\pr_\Sigma^*L_2(p)$, inclusion into the second summand induces $k_2\colon\pr_\Sigma^*L_2\hookrightarrow\cS$. The inclusion of $\cS$ into the middle term of \eqref{eq:S}, followed by projection to the first summand, gives $r_1\colon\cS\to\pr_\Sigma^*L_1$. Define
\begin{equation}\label{eq:PhiS}
\Phi_\cS:=(k_2\otimes1_\cL)\circ\pr_\Sigma^*\phi\circ r_1\colon\cS\to\cS\otimes\pr_\Sigma^*\cL,
\end{equation}
and write $\Phi_{\cS_t}:=\nu_t^*\Phi_\cS$.

\begin{lemma}[The Higgs field and stability]\label{lem:higgs}
The pair $(\cS,\Phi_\cS)$ is a family, parametrised by $\PP^1$, of stable trace-free $\cL$-twisted Higgs bundles with determinant $L_1L_2$. Its fibres at $[0:1]$ and $[1:0]$ are
\[
(\cS_{[0:1]},\Phi_{\cS_{[0:1]}})\cong(L_1\oplus L_2,\phi),\qquad(\cS_{[1:0]},\Phi_{\cS_{[1:0]}})\cong(L_1(-p)\oplus L_2(p),\phi_p).
\]
\end{lemma}

\begin{proof}
The map $\Phi_\cS$ is holomorphic by construction, and $r_1\circ k_2=0$, so $\Phi_\cS^2=0$ and $\tr\Phi_\cS=0$; the same holds on every fibre. At $[0:1]$ the decomposition of \cref{lem:elementary} identifies $\Phi_{\cS_{[0:1]}}$ with $\phi$. At $[1:0]$ its only nonzero component is the composite
\[
L_1(-p)\hookrightarrow L_1\xrightarrow{\phi}L_2\otimes\cL\hookrightarrow L_2(p)\otimes\cL,
\]
which is $\phi_p$ by \eqref{eq:phip}. (In the coordinate $w$ of the proof of \cref{lem:elementary}, a frame of $L_1(-p)$ is $w$ times a frame of $L_1$ and a frame of $L_2(p)$ is $w^{-1}$ times a frame of $L_2$, so relative to the endpoint frames the local coefficient is $w^2\phi$, verifying that $\phi_p=\phi \otimes s_p^2$.)

For stability, let $t=[z:1]$ with $z\in\C$. By \eqref{eq:St}, $\cS_t$ is the sheaf of local sections $(s_1,s_2)$ of $L_1\oplus L_2(p)$ with $q_2(s_2)=zq_1(s_1)$, and $\Phi_{\cS_t}(s_1,s_2)=(0,\jmath_2\phi(s_1))$. Thus $\ker\Phi_{\cS_t}=L_2$ and the image of $\Phi_{\cS_t}$ lies in $L_2\otimes\cL$. If $M\subset\cS_t$ were a saturated $\Phi_{\cS_t}$-invariant line subbundle different from $L_2$, then $\Phi_{\cS_t}(M)$ would lie in both $M\otimes\cL$ and $L_2\otimes\cL$, hence vanish generically, forcing $M\subset\ker\Phi_{\cS_t}=L_2$, a contradiction.

So $L_2$ is the only invariant line subbundle of every finite fibre, and by the same argument $L_2(p)$ is the only one at $[1:0]$. As $\det\cS_t\cong L_1L_2$ for all $t$, the finite fibres are stable when $\deg L_2<\frac12(\deg L_1+\deg L_2)$ and the fibre at $[1:0]$ is stable when \eqref{eq:standing} holds; the latter implies the former.
\end{proof}

\subsection{The extension class and the orbit}
For $t=[z:1]$ write $\cS_z:=\cS_t$. Projection to the first summand gives an exact sequence
\begin{equation}\label{eq:Sz-ext}
0\to L_2\to\cS_z\to L_1\to0,
\end{equation}
in which $L_2\to\cS_z$ is $s_2\mapsto(0,s_2)$: the projection is surjective because $q_2$ is, and its kernel is $\{(0,s_2):q_2(s_2)=0\}=L_2$. Hence $\cS_z$ is the fibre product of $zq_1\colon L_1\to Q_p$ and $q_2\colon L_2(p)\to Q_p$.

Applying $\Hom(L_1,-)$ to \eqref{eq:Qp} gives a connecting map
\begin{equation}\label{eq:deltap}
\partial_p\colon\Hom(L_1,Q_p)\to\Ext^1(L_1,L_2)=H^1(L_1^{-1}L_2),
\end{equation}
and we put $e_p:=\partial_p(q_1)$.

\begin{lemma}[The extension class]\label{lem:extension}
For $z\in\C$, the fibre $\cS_z$ is the extension \eqref{eq:Sz-ext} of class $z\,e_p$. The class $e_p$ is nonzero and $[e_p]=\iota(p)$ in $\PP H^1(L_1^{-1}L_2)$, where $\iota$ is the embedding \eqref{eq:iota}. In particular the fibres with $z\in\C^*$ run through the punctured line $\C^*e_p$, and changing $\kappa_p$ rescales $e_p$, changing only the affine parametrisation of the same projective line.
\end{lemma}

\begin{proof}
The relation $q_2(s_2)=zq_1(s_1)$ identifies \eqref{eq:Sz-ext} with the pullback of \eqref{eq:Qp} along $zq_1\colon L_1\to Q_p$: in the diagram
\[
\begin{tikzcd}
0\arrow[r] & L_2\arrow[r]\arrow[d,equal] & \cS_z\arrow[r,"\pr_1"]\arrow[d,"\pr_2"] & L_1\arrow[r]\arrow[d,"zq_1"] & 0\\
0\arrow[r] & L_2\arrow[r,"\jmath_2"] & L_2(p)\arrow[r,"q_2"] & Q_p\arrow[r] & 0
\end{tikzcd}
\]
the right-hand square commutes by definition of $\cS_z$ and is cartesian. Under $\Ext^1(L_1,L_2)\cong H^1(L_1^{-1}L_2)$, the connecting map sends a homomorphism $L_1\to Q_p$ to the class of the pullback of \eqref{eq:Qp} along it (see e.g.\ \cite[\S3.4]{Weibel1994}), so $e(\cS_z)=\partial_p(zq_1)=z\,e_p$.

By \eqref{eq:standing}, $\deg(L_1^{-1}L_2(p))<0$, so $H^0(L_1^{-1}L_2(p))=0$ and the long exact sequence shows that $\partial_p$ is injective; since $q_1\neq0$, $e_p\neq0$. Under Serre duality and the identification $\Hom(L_1,Q_p)^*\cong(L_1L_2^{-1}K_\Sigma)|_p$, the dual of $\partial_p$ is evaluation at $p$, so $e_p$ spans the image of the dual of evaluation at $p$, which is the point $\iota(p)$. Changing $\kappa_p$ rescales $q_1$ and hence $e_p$.
\end{proof}

\begin{lemma}[The orbit]\label{lem:orbit}
For $z\in\C^*$ we have $[\cS_z,\Phi_{\cS_z}]=[\cS_1,z^{-1}\Phi_{\cS_1}]$ in $\M$. Hence the fibres over $\C^*$ form a single $\C^*$-orbit, whose limits at $z=0$ and $z=\infty$ are $x_\infty$ and $x_0$, and $(\cS,\Phi_\cS)$ defines a morphism
\[
\gamma=\gamma_{(x_\infty,x_0)}\colon\PP^1\to\M
\]
which is the classifying morphism of the compactified trajectory over $(x_\infty,x_0)$. If $\PP\EE$ is the universal projective bundle, then $(\gamma\times\Id_\Sigma)^*\PP\EE\cong\PP\cS$.
\end{lemma}

\begin{proof}
Choose a Dolbeault representative $\eta_p\in\Omega^{0,1}(L_1^{-1}L_2)$ of $e_p$ and use the smooth splitting $L_1\oplus L_2$. By \cref{lem:extension} the fibre over $z\in\C$ is represented by
\[
\bar\partial_z=\begin{pmatrix}\bar\partial_{L_1}&0\\z\,\eta_p&\bar\partial_{L_2}\end{pmatrix},\qquad\Phi=\begin{pmatrix}0&0\\\phi&0\end{pmatrix}.
\]
For $\lambda\in\C^*$ the gauge transformation $g_\lambda=\operatorname{diag}(1,\lambda)$ satisfies
\[
g_\lambda\cdot(\bar\partial_z,\Phi)=(\bar\partial_{\lambda z},\lambda\Phi);
\]
taking $\lambda=z^{-1}$ gives the first statement.

By \cref{lem:higgs} the fibre at $z=0$ is $x_\infty$ and the fibre at $z=\infty$ is $x_0$, and these are the limits of the orbit. By \cref{cor:adjacent} and \cref{lem:extension} this is the unique orbit from $x_\infty$ to $x_0$. Since every fibre is stable (\cref{lem:higgs}), $(\cS,\Phi_\cS)$ defines a morphism $\PP^1\to\M$, and the universal property of $\PP\EE$ gives the last statement. Passing to projectivisations removes the dependence on the rank two lift, so neither the morphism nor the identification depends on $\kappa_p$.
\end{proof}

\subsection{The Chern class computation}

\begin{proposition}\label{prop:alpha}
Let $\zeta\in H^2(\PP^1)$ be the positive generator. Under the identification $\PP^1\cong\rho^{-1}(x_\infty,x_0)$ of \cref{lem:orbit}, the restriction of $\ev^*\alpha$ to the fibre $\rho^{-1}(x_\infty,x_0)\subset\Fbar^{\ell+1}_\ell$ is
\[
\ev^*\alpha|_{\rho^{-1}(x_\infty,x_0)}=\zeta.
\]
In particular $\rho_*\ev^*\alpha=1\in H^0(\cP^{\ell+1}_\ell)$.
\end{proposition}

\begin{proof}
By \cref{lem:orbit}, $\ev$ restricts to $\gamma$ on $\rho^{-1}(x_\infty,x_0)$ and $(\gamma\times\Id_\Sigma)^*\PP\EE\cong\PP\cS$, so we must compute $c_2(\PP\cS)$. The normal bundle of $i_p\colon D_p\hookrightarrow Y$ is the trivial bundle with fibre $T_p\Sigma$, so Grothendieck--Riemann--Roch for this regular embedding \cite[Ex.~15.2.15]{Fulton1998} gives
\[
\ch\bigl(i_{p*}(\cQ_p\otimes\pi_p^*\cO(1))\bigr)=i_{p*}\bigl(\ch(\pi_p^*\cO(1))\Td(N_{i_p})^{-1}\bigr)=i_{p*}(1+\zeta)=\pt+\zeta\pt,
\]
where we suppress pullbacks along $\pr_{\PP^1}$ and $\pr_\Sigma$. Since $\ch(L_2(p))=1+c_1(L_2)+\pt$, the sequence \eqref{eq:S} gives
\[
\ch(\cS)=\ch(L_1)+\ch(L_2(p))-\pt-\zeta\pt=2+c_1(L_1)+c_1(L_2)-\zeta\pt.
\]
Hence $c_1(\cS)=c_1(L_1)+c_1(L_2)$, which is pulled back from $\Sigma$, so $c_1(\cS)^2=0$, and comparing with $\ch_2(\cS)=\frac12c_1(\cS)^2-c_2(\cS)$ gives $c_2(\cS)=\zeta\pt$. By \eqref{eq:c2P},
\[
c_2(\PP\cS)=c_2(\cS)-\tfrac14c_1(\cS)^2=\zeta\otimes\pt.
\]
On the other hand, pulling back \eqref{eq:kunneth} gives
\[
c_2(\PP\cS)=\gamma^*\alpha\otimes\pt+\sum_j\gamma^*\psi_j\otimes e_j+\gamma^*\beta\otimes1.
\]
Since $H^3(\PP^1)=H^4(\PP^1)=0$, the classes $\gamma^*\psi_j$ and $\gamma^*\beta$ vanish for degree reasons, and comparing the two expressions gives $\gamma^*\alpha=\zeta$.

As the classes are pulled back from $\M^s$ along $\ev$, the result is independent of the auxiliary choices made in the construction. Finally, $\cP^{\ell+1}_\ell$ is connected and $\int_{\PP^1}\zeta=1$, so $\rho_*\ev^*\alpha=1$.
\end{proof}

\begin{proof}[Proof of \cref{thm:A}]
The description of the family is \cref{lem:elementary,lem:higgs,lem:orbit}, and the integral of $\alpha$ over the fibres is given by \cref{prop:alpha}. By \cref{prop:alpha} and \eqref{eq:AB-pairs}, $T^{\ell,\ell+1}_\alpha=(p^{\ell+1})_*p_\ell^*$, which under the identification \eqref{eq:diagram} of $\cP^{\ell+1}_\ell$ with $\Sym^{m(\ell)-2}\Sigma\times\Sigma$ is $(\pr_{m(\ell)-2})_*j_{m(\ell)-2}^*$.
\end{proof}

\subsection{Nonadjacent coefficients}
The coefficients \eqref{eq:AB} between nonadjacent critical manifolds involve spaces of broken trajectories, but for classes of low degree they vanish for dimensional reasons.

\begin{lemma}\label{lem:bandwidth}
Let $C_u$ and $C_\ell$ be nonminimal critical manifolds with $u=\ell+\delta$, $\delta\geq1$, and let $\omega\in H^k(\M^s)$. If $2\delta>k$, then $T^{\ell,u}_\omega=0$.
\end{lemma}

\begin{proof}
Put $m=m(u)$. The map $\Psi_{m,\delta}$ of \eqref{eq:pairs} is a closed embedding: it is injective, since $Z$ and $Z+2D$ determine $D$, and, as in \cref{sec:pairs}, it is an immersion because the derivative of the squaring map $s\mapsto s^2$ on monic polynomials is multiplication by $2s$. So $\cP^u_\ell$ is a closed submanifold of $C_u\times C_\ell$ of real dimension $2m+2\delta$.

The endpoint maps of $\Fbar^u_\ell$ take values in $\cP^u_\ell$. For unbroken trajectories this is \eqref{eq:pairs}; for a trajectory broken at intermediate critical points it follows by applying \eqref{eq:pairs} to each piece, since endpoints $(Z,Z+2D_1)$ and $(Z+2D_1,Z+2D_1+2D_2)$ compose to $(Z,Z+2(D_1+D_2))$. Hence $\pi^u=p^u\circ\rho$ and $\pi_\ell=p_\ell\circ\rho$ for a smooth map $\rho\colon\Fbar^u_\ell\to\cP^u_\ell$. Let $a\in H^*(C_\ell)$ and $b\in H^*(C_u)$ be represented by closed forms. By \eqref{eq:AB} and the definition of integration over the fibre,
\[
\int_{C_u}T^{\ell,u}_\omega(a)\smile b=\pm\int_{\Fbar^u_\ell}\ev^*\omega\wedge\rho^*\bigl((p_\ell^*a\wedge(p^u)^*b)|_{\cP^u_\ell}\bigr).
\]
By \eqref{eq:index}, $\Fbar^u_\ell$ has real dimension $\dim C_u+\lambda_u-\lambda_\ell=2m+4\delta$, so only the component of degree $2m+4\delta-k$ of the form on $\cP^u_\ell$ contributes. This component vanishes when $2m+4\delta-k>2m+2\delta$, that is, when $2\delta>k$, and then $T^{\ell,u}_\omega(a)=0$ by Poincar\'e duality on $C_u$.
\end{proof}

\begin{corollary}\label{cor:alpha-offdiagonal}
Consider the nonminimal part $H^*(\M,W_{\min})$ of the cohomology, with the splitting given by the Austin--Braam model. The off-diagonal components of cup product with $\alpha$ are the adjacent coefficients $T^{\ell,\ell+1}_\alpha$ of \cref{thm:A}, and all other off-diagonal components vanish. The off-diagonal components of cup product with $\psi_j$ also vanish except between adjacent critical manifolds, and those of cup product with $\beta$ vanish except between $C_\ell$ and $C_{\ell+\delta}$ with $\delta\leq2$.
\end{corollary}

\begin{proof}
Apply \cref{lem:bandwidth} with $k=2,3,4$.
\end{proof}

\begin{remark}\label{rem:psi-beta}
By \eqref{eq:AB-pairs}, the adjacent coefficients of $\psi_j$ and $\beta$ are determined by $\rho_*\ev^*\psi_j\in H^1(\cP^{\ell+1}_\ell)$ and $\rho_*\ev^*\beta\in H^2(\cP^{\ell+1}_\ell)$. Unlike $\rho_*\ev^*\alpha$, these classes are not determined by the restrictions of $\psi_j$ and $\beta$ to the fibres of $\rho$, which vanish for degree reasons. Computing them requires the family of \cref{lem:elementary} over the whole of $\Fbar^{\ell+1}_\ell$, which we do not carry out here.
\end{remark}

By \cref{rem:ext}, \cref{thm:A} also computes an invariant that does not depend on the splitting: for each adjacent pair of nonminimal critical manifolds, the extension of $\Q[\alpha]$-modules formed by $H^{*-\lambda_{\ell+1}}(C_{\ell+1})$ and $H^{*-\lambda_\ell}(C_\ell)$ in the Morse filtration has class represented by $T^{\ell,\ell+1}_\alpha$.

\section{Reversing the flow}\label{sec:reversed}

The operator in the opposite direction, which raises the degree of the symmetric product, also has a Morse-theoretic origin: it is not introduced merely as a formal adjoint, but comes from reversing the same adjacent flow correspondence.

A downward trajectory of $f$ from $C_{\ell+1}$ to $C_\ell$ is a downward trajectory of $-f$ from $C_\ell$ to $C_{\ell+1}$, with the endpoints interchanged. We do not use $-f$ to build a second Morse filtration of $\M$: its sublevel sets are superlevel sets of $f$, which are not compact. We use only the reversed local Morse data of the adjacent pair, for which $\cP^{\ell+1}_\ell$ is compact and $\Fbar^{\ell+1}_\ell\to\cP^{\ell+1}_\ell$ is a $\PP^1$-fibration.

In the compact setting, the Morse--Bott complexes of $f$ and $-f$ are identified through Poincar\'e duality on the critical manifolds \cite[Cor.~3.12]{AustinBraam1995} (\cref{rem:reverse}); the following is the local version. Define
\begin{equation}\label{eq:reversed}
T^{\ell+1,\ell}_\alpha(b):=(\pi_\ell)_*\bigl((\pi^{\ell+1})^*b\smile\ev^*\alpha\bigr),\qquad b\in H^*(C_{\ell+1}),
\end{equation}
the adjacent coefficient of $\alpha$ for the reversed local Morse data.

The order of the superscripts records the direction: $T^{\ell,\ell+1}_\alpha$ maps $H^*(C_\ell)$ to $H^{*-2}(C_{\ell+1})$, and $T^{\ell+1,\ell}_\alpha$ maps $H^*(C_{\ell+1})$ to $H^{*+2}(C_\ell)$.

\begin{proposition}\label{prop:reversed}
For all $a\in H^*(C_\ell)$ and $b\in H^*(C_{\ell+1})$,
\[
\int_{C_{\ell+1}}T^{\ell,\ell+1}_\alpha(a)\smile b=\int_{C_\ell}a\smile T^{\ell+1,\ell}_\alpha(b),
\]
that is, $T^{\ell+1,\ell}_\alpha$ is the Poincar\'e adjoint of $T^{\ell,\ell+1}_\alpha$. Moreover
\[
T^{\ell+1,\ell}_\alpha=(p_\ell)_*(p^{\ell+1})^*=(j_{m})_*\pr_{m}^*,\qquad m=m(\ell+1).
\]
Consequently $X^+\colon H^*(\Sym^m\Sigma)\to H^{*+2}(\Sym^{m+2}\Sigma)$ is the Poincar\'e adjoint of $X^-\colon H^*(\Sym^{m+2}\Sigma)\to H^{*-2}(\Sym^m\Sigma)$.
\end{proposition}

\begin{proof}
Let $a\in H^r(C_\ell)$. Since $T^{\ell,\ell+1}_\alpha$ lowers degree by two, only classes $b$ on $C_{\ell+1}$ of degree $2m(\ell+1)-r+2$ contribute. For such $b$, the class $T^{\ell+1,\ell}_\alpha(b)$ has degree $2m(\ell+1)-r+4=2m(\ell)-r$, complementary to $r$ on $C_\ell$. By the projection formula,
\begin{align*}
\int_{C_{\ell+1}}T^{\ell,\ell+1}_\alpha(a)\smile b
&=\int_{\Fbar^{\ell+1}_\ell}\pi_\ell^*a\smile\ev^*\alpha\smile(\pi^{\ell+1})^*b\\
&=\int_{C_\ell}a\smile(\pi_\ell)_*\bigl((\pi^{\ell+1})^*b\smile\ev^*\alpha\bigr),
\end{align*}
with no Koszul sign since $\deg\alpha=2$; this is the first statement.

Applying \eqref{eq:AB-pairs} to \eqref{eq:reversed} with $\rho_*\ev^*\alpha=1$ (\cref{prop:alpha}) gives $T^{\ell+1,\ell}_\alpha=(p_\ell)_*(p^{\ell+1})^*$, and \eqref{eq:diagram} identifies this with $(j_m)_*\pr_m^*$. The last statement follows by dividing by two, or directly from the projection formula for $j_m$ and $\pr_m$.
\end{proof}

Thus, for every adjacent pair of nonminimal critical manifolds, the operators $X^-$ from $H^*(C_\ell)$ to $H^{*-2}(C_{\ell+1})$ and $X^+$ from $H^*(C_{\ell+1})$ to $H^{*+2}(C_\ell)$ are the two orientations of the same geometric correspondence.

\section{The correspondence operators and the \texorpdfstring{$\sltwo$}{sl2}-action}\label{sec:sl2}

In this section we compute $X^\pm$ explicitly and prove \cref{thm:B}. We first treat the subring of $H^*(\Sym^m\Sigma)$ invariant under monodromy, following the intersection theory of \cite[Ch.~VIII]{ACGH1985}, and then pass to the whole ring using the decomposition of $H^*(\Sym^m\Sigma)$ into $\Sp(2g)$-isotypic pieces.

\subsection{Cohomology of symmetric products}
Let $\cD_m\subset\Sym^m\Sigma\times\Sigma$ be the universal divisor. Slant product with its class defines a map $\mu\colon H_*(\Sigma)\to H^{2-*}(\Sym^m\Sigma)$. Let $e_1,\dots,e_{2g}\in H_1(\Sigma)$ be the basis Poincar\'e dual to the symplectic basis of $H^1(\Sigma)$ fixed in the introduction, and put
\begin{gather*}
\xi_i=\mu(e_i)\in H^1(\Sym^m\Sigma),\qquad x=\mu(1)\in H^2(\Sym^m\Sigma),\\
\sigma_i=\xi_i\xi_{i+g},\qquad\Theta=\sum_{i=1}^g\sigma_i.
\end{gather*}
The class $x$ is Poincar\'e dual to the image of $\Sym^{m-1}\Sigma\to\Sym^m\Sigma$, $D\mapsto D+y$, for any $y\in\Sigma$. If $u_m\colon\Sym^m\Sigma\to\Pic^m\Sigma$ is the Abel--Jacobi map, then $\xi_i=u_m^*e_i$ under $H^1(\Pic^m\Sigma)\cong H_1(\Sigma)$, and $\Theta=u_m^*\theta$ for the theta class $\theta$. We use the same symbols on symmetric products of all degrees.

\begin{theorem}[Macdonald {\cite{Macdonald1962}}]\label{thm:macdonald}
The ring $H^*(\Sym^m\Sigma;\Z)$ is generated by $x$ and $\xi_1,\dots,\xi_{2g}$, subject to the relations
\[
x^r\prod_{i\in I}(x-\sigma_i)\prod_{j\in J}\xi_j\prod_{k\in K}\xi_{k+g}=0
\]
for disjoint $I,J,K\subset\{1,\dots,g\}$ with $r+2|I|+|J|+|K|\geq m+1$.
\end{theorem}

The mapping class group acts on $H^1(\Sigma)$ through $\Sp(2g,\Z)$; the classes $x$ and $\Theta$ are invariant, and the subring $H^*_\inv(\Sym^m\Sigma)$ of $H^*(\Sym^m\Sigma;\Q)$ invariant under monodromy is generated by $x$ and $\Theta$ \cite{Macdonald1962,BertramThaddeus2001}.

\begin{lemma}\label{lem:pairing}
For $0\leq k\leq m$,
\begin{equation}\label{eq:Ik}
\int_{\Sym^m\Sigma}x^{m-k}\Theta^k=I_k:=\begin{cases}g!/(g-k)!&k\leq g,\\0&k>g.\end{cases}
\end{equation}
The Poincar\'e pairing is nondegenerate on the invariant subring. In particular, a class $c\in H^{2k}_\inv(\Sym^m\Sigma)$ is determined by the numbers $\int c\,x^t\Theta^u$ with $t+u=m-k$.
\end{lemma}

\begin{proof}
The integrals are computed in \cite[Ch.~VIII]{ACGH1985}; for $k>g$, $\Theta^k=u_m^*\theta^k=0$. The Poincar\'e pairing is $\Sp(H^1(\Sigma;\Q))$-invariant, so by Schur's lemma it pairs the trivial isotypic component trivially with every other isotypic component; since it is nondegenerate on $H^*(\Sym^m\Sigma;\Q)$, it is nondegenerate on the trivial component.
\end{proof}

\subsection{Lefschetz operators}
Let $V=H^1(\Sigma;\Q)$ with the symplectic form $\langle e_a,e_b\rangle$ defined by $e_ae_b=\langle e_a,e_b\rangle\pt$. Let $L_\Theta$ be multiplication by $\Theta=\sum_ie_ie_{i+g}$ on $\Lambda^*V$, and define the contraction $\Lambda_\Theta\colon\Lambda^kV\to\Lambda^{k-2}V$ by
\begin{equation}\label{eq:contraction}
\Lambda_\Theta(e_{i_1}\cdots e_{i_k})=\sum_{a<b}(-1)^{a+b-1}\langle e_{i_a},e_{i_b}\rangle\,e_{i_1}\cdots\widehat{e_{i_a}}\cdots\widehat{e_{i_b}}\cdots e_{i_k},
\end{equation}
so that $\Lambda_\Theta(e_ae_b)=\langle e_a,e_b\rangle$ and $\Lambda_\Theta(\Theta)=g$.

With $H_\Theta=g-k$ on $\Lambda^kV$, the operators $L_\Theta,\Lambda_\Theta,H_\Theta$ satisfy the Lefschetz relations \cite[pp.~118--122]{GriffithsHarris1994}
\[
[\Lambda_\Theta,L_\Theta]=H_\Theta,\qquad[H_\Theta,L_\Theta]=-2L_\Theta,
\]
and hence $[\Lambda_\Theta,L_\Theta^s]=sL_\Theta^{s-1}(H_\Theta-s+1)$. For $0\leq k\leq g$ let
\[
P^kV=\ker\bigl(\Lambda_\Theta\colon\Lambda^kV\to\Lambda^{k-2}V\bigr),
\]
the irreducible $\Sp(V)$-representation of highest weight $\varpi_k$. Then
\begin{equation}\label{eq:lefschetz}
\begin{gathered}
\Lambda^*V=\bigoplus_{k=0}^g\bigoplus_{s=0}^{g-k}\Theta^sP^kV,\\
\Lambda_\Theta(\Theta^sv)=s(g-k-s+1)\,\Theta^{s-1}v\quad(v\in P^kV).
\end{gathered}
\end{equation}

By \cref{thm:macdonald} there is a surjection
\[
\varrho_m\colon\Q[x]\otimes\Lambda^*V\to H^*(\Sym^m\Sigma;\Q),\qquad \varrho_m(x)=x,\quad \varrho_m(e_a)=\xi_a,
\]
and for $v\in\Lambda^*V$ we write $v_m=\varrho_m(v)$.

\subsection{The lowering operator}

\begin{lemma}\label{lem:pullback}
In $H^*(\Sym^m\Sigma\times\Sigma)$,
\[
\pr_m^*x=x,\qquad\pr_m^*\xi_a=\xi_a,\qquad j_m^*x=x+2\pt,\qquad j_m^*\xi_a=\xi_a+2e_a,
\]
where classes from the two factors are written side by side. Consequently
\[
j_m^*\Theta=\Theta+4g\pt+2\Upsilon,\qquad\Upsilon=\sum_{i=1}^g(\xi_ie_{i+g}-\xi_{i+g}e_i),
\]
and $\Upsilon^2=-2\Theta\pt$.
\end{lemma}

\begin{proof}
Pulling back the universal divisor $\cD_{m+2}$ along $j_m\times\Id_\Sigma$ replaces $Z$ by $Z+2p$, so $(j_m\times\Id_\Sigma)^*[\cD_{m+2}]$ is the class of $\cD_m$ plus twice the class of the diagonal of $\Sigma\times\Sigma$; comparing K\"unneth components gives the first four identities. Expanding $\sum_i(\xi_i+2e_i)(\xi_{i+g}+2e_{i+g})$ with the Koszul sign rule gives the formula for $j_m^*\Theta$. In $\Upsilon^2$ only products of a symplectically paired $e_i$, $e_{i+g}$ survive; moving the degree one classes past one another gives the sign, and the two possible orders give the factor two.
\end{proof}

\begin{lemma}\label{lem:prj}
For $r\geq0$ and $\eta\in\Lambda^*V$, in $\Q[x]\otimes\Lambda^*V$,
\[
(\pr_m)_*j_m^*\,\varrho_{m+2}(x^r\eta)=\varrho_m\bigl(2r\,x^{r-1}\eta+4\,x^r\Lambda_\Theta\eta\bigr).
\]
\end{lemma}

\begin{proof}
By \cref{lem:pullback}, $j_m^*$ is the ring homomorphism $x\mapsto x+2\pt$, $\xi_a\mapsto\xi_a+2e_a$. For $\eta=e_{i_1}\cdots e_{i_k}$,
\[
j_m^*\,\varrho_{m+2}(x^r\eta)=(x+2\pt)^r\prod_{a=1}^k(\xi_{i_a}+2e_{i_a}).
\]
The map $(\pr_m)_*$ is integration over $\Sigma$: it extracts the component of $\Sigma$-degree two and sends $\pt\mapsto1$. Since $\pt^2=0$ and $e_ae_b=\langle e_a,e_b\rangle\pt$, that component has two sources.

Taking $\pt$ from $(x+2\pt)^r$ and no $e$'s contributes $2rx^{r-1}\eta_m\pt$. Taking $x^r$ and exactly two factors $2e_{i_a}$, $2e_{i_b}$ with $a<b$ contributes
\[
4x^r(-1)^{a+b-1}\langle e_{i_a},e_{i_b}\rangle\,\xi_{i_1}\cdots\widehat{\xi_{i_a}}\cdots\widehat{\xi_{i_b}}\cdots\xi_{i_k}\pt,
\]
the sign arising from moving $e_{i_a}$ past the intervening classes. By \eqref{eq:contraction} the sum of these is $4x^r(\Lambda_\Theta\eta)_m\pt$. All other terms have $\Sigma$-degree different from two.
\end{proof}

\begin{corollary}\label{cor:lowering}
The operator $X^-$ satisfies
\[
X^-\circ \varrho_{m+2}=\varrho_m\circ\bigl(\partial/\partial x+2\Lambda_\Theta\bigr);
\]
in particular $\partial/\partial x+2\Lambda_\Theta$ maps $\ker \varrho_{m+2}$ into $\ker \varrho_m$. For $v\in P^kV$,
\begin{equation}\label{eq:Xminus}
X^-(x^r\Theta^sv)=r\,x^{r-1}\Theta^sv+2s(g-k-s+1)\,x^r\Theta^{s-1}v,
\end{equation}
and on the invariant subring
\[
X^-(x^r\Theta^s)=r\,x^{r-1}\Theta^s+2s(g-s+1)\,x^r\Theta^{s-1}.
\]
\end{corollary}

\begin{proof}
Divide \cref{lem:prj} by two and apply \eqref{eq:lefschetz}.
\end{proof}

\subsection{The raising operator on the invariant subring}

\begin{proposition}\label{prop:raising-inv}
For $x^r\Theta^s\in H^*_\inv(\Sym^m\Sigma)$,
\begin{multline*}
X^+(x^r\Theta^s)=(m+g+1-r-4s)\,x^{r+1}\Theta^s-x^r\Theta^{s+1}\\
+2s(g-s+1)\,x^{r+2}\Theta^{s-1}\in H^*_\inv(\Sym^{m+2}\Sigma),
\end{multline*}
where terms involving $\Theta^{-1}$ are zero and all formulae are read modulo the relations of \cref{thm:macdonald}.
\end{proposition}

\begin{proof}
The correspondence $j_m$ is defined without choosing a basis of $H^1(\Sigma)$, so $X^\pm$ commute with monodromy and preserve the invariant subrings. By \cref{lem:pairing}, it suffices to compare the pairings of both sides with the monomials $x^t\Theta^u$ on $\Sym^{m+2}\Sigma$, where $t+u=m+1-r-s$. By \cref{prop:reversed} and \cref{cor:lowering},
\[
\int_{\Sym^{m+2}\Sigma}X^+(x^r\Theta^s)\,x^t\Theta^u=\int_{\Sym^m\Sigma}x^r\Theta^s\,X^-(x^t\Theta^u)=t\,I_k+2u(g-u+1)\,I_{k-1},
\]
with $k=s+u$ and $I_k$ as in \eqref{eq:Ik}, which does not depend on the symmetric product.

Put $I_{-1}=1/(g+1)$ and $w=g-k+1$; then $I_k=wI_{k-1}$ and $I_{k+1}=w(w-1)I_{k-1}$ for all $k\geq0$. Since $u=g+1-s-w$ and $t=m-r-g+w$, the right-hand side is $P(w)I_{k-1}$, where
\[
P(w)=-w^2+(m+g+2-r-4s)\,w+2s(g-s+1).
\]
On the other hand, $Ax^{r+1}\Theta^s+Bx^r\Theta^{s+1}+Cx^{r+2}\Theta^{s-1}$ pairs with $x^t\Theta^u$ to
\[
AI_k+BI_{k+1}+CI_{k-1}=\bigl(Aw+Bw(w-1)+C\bigr)I_{k-1}.
\]
With $A=m+g+1-r-4s$, $B=-1$ and $C=2s(g-s+1)$ this equals $P(w)I_{k-1}$ for every $w$, so the two classes have the same pairing with every $x^t\Theta^u$ and coincide by \cref{lem:pairing}.
\end{proof}

\subsection{The whole cohomology ring}
To pass from the invariant subring to the whole ring we use the following decomposition, due to Hausel and Thaddeus. Write $\Sigma_{g'}$ for a curve of genus $g'$.

\begin{proposition}[{\cite[Prop.~11.1]{HauselThaddeus2003Relations}}]\label{prop:HT}
As a graded $\Sp(2g,\Z)$-module,
\[
H^*(\Sym^m\Sigma_g)\cong\bigoplus_{k=0}^gP^kV\otimes R_{m-k,g-k},\qquad R_{n,g'}:=\Q[x,\Theta]/I(\Sym^n\Sigma_{g'}),
\]
where $I(\Sym^n\Sigma_{g'})$ is the ideal of relations between $x$ and $\Theta$ in $H^*(\Sym^n\Sigma_{g'})$, with $R_{n,g'}=0$ for $n<0$; the summand $P^kV\otimes R_{m-k,g-k}$ is spanned by the classes $v_m\,a(x,\Theta)$ with $v\in P^kV$.
\end{proposition}

This is a decomposition of graded $\Sp(2g)$-modules, not of rings. Its proof rests on the following reduction: for invariant polynomials $a,b$ of complementary degrees,
\begin{multline}\label{eq:HT-reduction}
\int_{\Sym^m\Sigma_g}\xi_1\cdots\xi_k\,\xi_{g+1}\cdots\xi_{g+k}\,a(x,\Theta)\,b(x,\Theta)\\
=\pm\int_{\Sym^{m-k}\Sigma_{g-k}}a(x,\Theta)\,b(x,\Theta),
\end{multline}
with a sign depending only on the ordering of the degree one generators.

Indeed, multiplication by $\xi_1\cdots\xi_k\xi_{g+1}\cdots\xi_{g+k}$ kills every term of $\Theta$ involving one of the first $k$ symplectic pairs, so the surviving part of $\Theta$ is $\sum_{i>k}\xi_i\xi_{i+g}$, the theta class of a curve of genus $g-k$, while the symmetric product degree drops from $m$ to $m-k$ \cite[\S11]{HauselThaddeus2003Relations}.

For $g'\geq0$ write $X^\pm_{(g')}$ for the operators of \cref{cor:lowering} and \cref{prop:raising-inv} on the invariant rings of symmetric products of $\Sigma_{g'}$.

\begin{proposition}\label{prop:full-ring}
Let $v\in P^kV$ and $a\in R_{m-k,g-k}$. Then
\[
X^-(v_m\,a)=v_{m-2}\,X^-_{(g-k)}(a),\qquad X^+(v_m\,a)=v_{m+2}\,X^+_{(g-k)}(a).
\]
Explicitly, \eqref{eq:Xminus} holds, and
\begin{multline}\label{eq:Xplus}
X^+(x^r\Theta^sv)=(m+g+1-r-2k-4s)\,x^{r+1}\Theta^sv-x^r\Theta^{s+1}v\\
+2s(g-k-s+1)\,x^{r+2}\Theta^{s-1}v.
\end{multline}
\end{proposition}

\begin{proof}
The correspondence is $\Sp(V)$-equivariant, so by Schur's lemma it acts on each $P^kV$-isotypic summand as $\Id_{P^kV}\otimes T_k$ for an operator $T_k$ on the multiplicity space; equivariance alone does not determine $T_k$. For $X^-$, \eqref{eq:Xminus} is exactly the invariant formula of \cref{cor:lowering} for a curve of genus $g-k$ and symmetric product degree $m-k$, which gives the first identity.

For $X^+$ we use adjunction. The vector $\xi_1\cdots\xi_k$ lies in $P^kV$ (it involves no symplectic pair), so by equivariance $X^+(\xi_1\cdots\xi_k\,a)=\xi_1\cdots\xi_k\,c$ for some $c\in R_{m-k+2,g-k}$. Let $b\in R_{m-k+2,g-k}$ have complementary degree. By \eqref{eq:HT-reduction},
\[
\int_{\Sym^{m+2}\Sigma_g}X^+(\xi_1\cdots\xi_k\,a)\,\xi_{g+1}\cdots\xi_{g+k}\,b=\pm\int_{\Sym^{m-k+2}\Sigma_{g-k}}c\,b.
\]

On the other hand, by \cref{prop:reversed}, by the first identity applied to $\xi_{g+1}\cdots\xi_{g+k}\in P^kV$, and by two applications of \eqref{eq:HT-reduction},
\begin{align*}
&\int_{\Sym^{m+2}\Sigma_g}X^+(\xi_1\cdots\xi_k\,a)\,\xi_{g+1}\cdots\xi_{g+k}\,b\\
&\qquad=\int_{\Sym^m\Sigma_g}\xi_1\cdots\xi_k\,a\,X^-(\xi_{g+1}\cdots\xi_{g+k}\,b)\\
&\qquad=\int_{\Sym^m\Sigma_g}\xi_1\cdots\xi_k\,\xi_{g+1}\cdots\xi_{g+k}\,a\,X^-_{(g-k)}(b)\\
&\qquad=\pm\int_{\Sym^{m-k}\Sigma_{g-k}}a\,X^-_{(g-k)}(b)\\
&\qquad=\pm\int_{\Sym^{m-k+2}\Sigma_{g-k}}X^+_{(g-k)}(a)\,b,
\end{align*}
with the same sign. By nondegeneracy (\cref{lem:pairing} for genus $g-k$), $c=X^+_{(g-k)}(a)$.

This proves the second identity for the highest weight vector $\xi_1\cdots\xi_k$, and hence for all $v\in P^kV$, since $P^kV$ is spanned by the $\Sp(V)$-orbit of this vector. Substituting $m\mapsto m-k$ and $g\mapsto g-k$ in \cref{prop:raising-inv} gives \eqref{eq:Xplus}.
\end{proof}

\subsection{Proof of \texorpdfstring{\cref{thm:B}}{Theorem B}}

\begin{proof}[Proof of \cref{thm:B}]
The formulae for $X^\pm$ are \cref{cor:lowering} and \cref{prop:full-ring}, and the Morse-theoretic interpretation is \cref{thm:A} and \cref{prop:reversed}. It remains to prove the relations; the first two hold because $X^\pm$ change $m$ by $\pm2$ and $H$ acts on $H^*(\Sym^m\Sigma)$ by $m-g+1$, so we must show $X^-X^+-X^+X^-=H$.

\emph{The invariant subring, $m\geq2$.} By \cref{cor:lowering} and \cref{prop:raising-inv}, on $x^r\Theta^s\in H^*_\inv(\Sym^m\Sigma)$,
\begin{align*}
&X^-X^+(x^r\Theta^s)\\
&\quad=(m+g+1-r-4s)\bigl[(r+1)\,x^r\Theta^s+2s(g-s+1)\,x^{r+1}\Theta^{s-1}\bigr]\\
&\qquad-\bigl[r\,x^{r-1}\Theta^{s+1}+2(s+1)(g-s)\,x^r\Theta^s\bigr]\\
&\qquad+2s(g-s+1)(r+2)\,x^{r+1}\Theta^{s-1}\\
&\qquad+4s(s-1)(g-s+1)(g-s+2)\,x^{r+2}\Theta^{s-2},\\[3pt]
&X^+X^-(x^r\Theta^s)\\
&\quad=r\bigl[(m+g-r-4s)\,x^r\Theta^s-x^{r-1}\Theta^{s+1}+2s(g-s+1)\,x^{r+1}\Theta^{s-1}\bigr]\\
&\qquad+2s(g-s+1)\bigl[(m+g+3-r-4s)\,x^{r+1}\Theta^{s-1}-x^r\Theta^s\bigr]\\
&\qquad+4s(s-1)(g-s+1)(g-s+2)\,x^{r+2}\Theta^{s-2},
\end{align*}
where in the second computation $X^+$ is applied on $\Sym^{m-2}\Sigma$. Subtracting, the coefficients of $x^{r\pm1}\Theta^{s\mp1}$ and $x^{r+2}\Theta^{s-2}$ cancel, and the coefficient of $x^r\Theta^s$ is
\begin{multline*}
(m+g+1-r-4s)(r+1)-r(m+g-r-4s)\\
-2(s+1)(g-s)+2s(g-s+1)=m-g+1.
\end{multline*}

\emph{The whole ring, $m\geq2$.} By \cref{prop:full-ring}, on the summand $P^kV\otimes R_{m-k,g-k}$ the commutator is the invariant commutator for genus $g-k$ and degree $m-k$, which is $(m-k)-(g-k)+1=m-g+1$; when $m-k\in\{0,1\}$ this uses the boundary cases below for genus $g-k$.

\emph{The boundary cases $m=0,1$}, where $X^-=0$. For $m=0$, $H^*(\Sym^0\Sigma)=\Q$ and $X^+(1)=(g+1)x-\Theta$, so $X^-X^+(1)=(g+1)-2g=1-g$.

For $m=1$, write $\eta\in H^*(\Sym^1\Sigma)=H^*(\Sigma)$ as $\eta=a+v+bx$ with $a,b\in\Q$ and $v\in H^1(\Sigma)=P^1V$, and recall that $\Theta=gx$ and $x^2=0$ on $\Sym^1\Sigma$. Then
\[
X^+(\eta)=a\bigl((g+2)x-\Theta\bigr)+\bigl(gxv-\Theta v\bigr)+b\bigl((g+1)x^2-x\Theta\bigr),
\]
and on $\Sym^3\Sigma$ we have
\begin{gather*}
X^-(x)=1,\qquad X^-(\Theta)=2g,\qquad X^-(xv)=v,\\
X^-(\Theta v)=2(g-1)v,\qquad X^-(x^2)=2x,\qquad X^-(x\Theta)=\Theta+2gx.
\end{gather*}
Hence
\[
X^-X^+(\eta)=(2-g)a+(2-g)v+b(2x-\Theta)=(2-g)\eta.
\]
This proves the relations on $\Hfock_0$ and $\Hfock_1$.

Finally, for each $m\geq2$ and all $\cL$ with $\deg\cL>m+2$ and $\deg\cL+d\equiv m\pmod2$, the summand $H^*(\Sym^m\Sigma)$ occurs in \eqref{eq:intro-perfect} as a nonminimal critical manifold both of whose neighbours are nonminimal, so the commutator $H$ is computed there by the Morse-theoretic operators.
\end{proof}

\subsection{Remarks}

\begin{remark}[Weights]\label{rem:weights}
Each summand $H^*(\Sym^m\Sigma)$ of $\Hfock_\epsilon$ is a single weight space, of weight $m-g+1$; the weights are bounded below, by $1-g$ on $\Hfock_0$ and $2-g$ on $\Hfock_1$, and unbounded above. In terms of Morse data, \eqref{eq:crit-sym} and \eqref{eq:index} give
\[
H|_{H^*(C_\ell)}=m(\ell)-g+1=\dim_\C C_\ell-(g-1)=\deg\cL-\tfrac12\lambda_\ell.
\]

Since $f(C_\ell)$ is a positive multiple of $2\ell-d$, the weight of a critical manifold is a decreasing affine function of its critical value, with constant term depending only on $\deg\cL$. Thus, on the critical manifolds, $H$ is an affine function of $f$.
\end{remark}

\begin{example}[The diagonal]\label{ex:diagonal}
For $m=0$, \cref{prop:raising-inv} gives $X^+(1)=(g+1)x-\Theta$ in $H^2(\Sym^2\Sigma)$. Since $j_0\colon\Sigma\to\Sym^2\Sigma$, $p\mapsto2p$, parametrises the diagonal $\Delta$, this says $[\Delta]=2\bigl((g+1)x-\Theta\bigr)$, which is the classical formula \cite[Ch.~VIII]{ACGH1985}.

It can be checked directly against \cref{lem:pairing}: $\Delta\cdot x=2$, because the divisor of points $p$ with $2p\geq y$ is $2y$; and $\Delta\cdot\Theta=4g$, because $p\mapsto\cO(2p)$ is the Abel--Jacobi map followed by multiplication by two on the Jacobian, which acts by $4$ on $H^2$. These numbers are $2X^-(x)$ and $2X^-(\Theta)$, as they must be by \cref{prop:reversed}.
\end{example}

\begin{remark}[The wobbly locus]\label{rem:wobbly-locus}
The image of $j_m$ is the locus of non-reduced divisors in $\Sym^{m+2}\Sigma$, and $j_m$ is injective over a dense open subset of it, so $2X^+(1)=(j_m)_*1$ is the class of this locus. By \cref{cor:wobbly}, when $C_\ell\cong\Sym^{m+2}\Sigma$ and $\cL=K_\Sigma$ this is the locus of wobbly points of $C_\ell$, so that $2X^+(1)$ is the class of the wobbly locus; \cref{ex:diagonal} is the case $m=0$.
\end{remark}

\begin{remark}[Relation with relative hard Lefschetz]\label{rem:rhl}
\Cref{thm:B} should be regarded as a calculation of certain matrix coefficients of a relative Lefschetz operator rather than as an independent construction of the relative Lefschetz action. De Cataldo, Hausel and Migliorini prove that $\alpha$ is relatively ample for the rank two Hitchin map and that cup product with $\alpha$ induces, by relative hard Lefschetz, an $\sltwo$-action on the associated graded of the perverse filtration, with a Cartan operator whose eigenspaces are the centred perverse-graded pieces \cite{deCataldoHauselMigliorini2012} (see \cref{sec:perverse}).

Our calculation concerns instead the components of cup product with $\alpha$ with respect to the Morse decomposition: between adjacent nonminimal critical manifolds they are given by the correspondence $(D,p)\mapsto D+2p$, by \cref{cor:alpha-offdiagonal} there are no others on the nonminimal part, the reversed flow gives the Poincar\'e adjoint, and the two generate the $\sltwo$ above.

Identifying the complete Morse-theoretic action with the relative hard Lefschetz action would additionally require the coefficients involving the minimum and a comparison between the Morse and perverse filtrations. Moreover, \cite{deCataldoHauselMigliorini2012} treat odd degree only. They compare the perverse filtration with the weight filtration of the character variety when $\mathcal{L}=K_\Sigma$, and with the filtration by weights of the generators when $\deg\mathcal{L}>2g-2$ \cite[Thm.~4.2.2]{deCataldoHauselMigliorini2012}; we allow both parities.
\end{remark}

\section{Relation with Polishchuk's algebra}\label{sec:polishchuk}

Polishchuk \cite{Polishchuk2007} constructs an action of a Lie superalgebra of correspondences on the cohomology (indeed on the Chow groups) of the relative symmetric powers of a family of curves. We recall his operators for a single curve. For integers $m\geq n\geq0$ let
\[
s_{n,m}\colon\Sigma\times\Sym^{m-n}\Sigma\to\Sym^m\Sigma,\qquad(p,D)\mapsto D+np,
\]
and for $a\in H^*(\Sigma)$ and $n,k\geq0$ define operators on $\bigoplus_mH^*(\Sym^m\Sigma)$ by
\[
P_{n,k}(a)(u)=(s_{n,m-k+n})_*\bigl(\pr_\Sigma^*a\smile s_{k,m}^*u\bigr),\qquad u\in H^*(\Sym^m\Sigma).
\]
In rational cohomology the class of a theta characteristic is $\frac12c_1(K_\Sigma)$, with $\int_\Sigma\frac12c_1(K_\Sigma)=g-1$. The reduced operators
\[
L_{n,k}(a)=P_{n,k}(a)-nk\,P_{n-1,k-1}\bigl(\tfrac12c_1(K_\Sigma)\,a\bigr)
\]
satisfy, for even classes $a,a'$,
\begin{equation}\label{eq:polishchuk}
[L_{n,k}(a),L_{n',k'}(a')]=(kn'-nk')\,L_{n+n'-1,k+k'-1}(aa')
\end{equation}
\cite{Polishchuk2007}.

These are the relations of the Lie algebra of polynomial Hamiltonian vector fields on the plane,
\[
\{t^np^k,t^{n'}p^{k'}\}=(kn'-nk')\,t^{n+n'-1}p^{k+k'-1},
\]
tensored with $H^{0}(\Sigma) \oplus H^2(\Sigma)$.

\begin{proposition}\label{prop:polishchuk}
On $\bigoplus_mH^*(\Sym^m\Sigma)$, we have
\[
X^+=\tfrac12P_{2,0}(1)=\tfrac12L_{2,0}(1),\qquad X^-=\tfrac12P_{0,2}(1)=\tfrac12L_{0,2}(1),\qquad H=L_{1,1}(1).
\]
Consequently \eqref{eq:polishchuk} gives $[X^-,X^+]=H$, $[H,X^\pm]=\pm2X^\pm$, and the $\sltwo$ of \cref{thm:B} is the subalgebra of Polishchuk's algebra spanned by $L_{2,0}(1)$, $L_{1,1}(1)$ and $L_{0,2}(1)$.
\end{proposition}

\begin{proof}
The map $s_{0,m}$ is the projection and $s_{2,m+2}$ is $j_m$ up to the order of the factors, so $P_{2,0}(1)=(j_m)_*\pr_m^*=2X^+$ on $H^*(\Sym^m\Sigma)$; similarly $P_{0,2}(1)=(\pr_{m-2})_*j_{m-2}^*=2X^-$. The reduced and unreduced operators agree when $nk=0$.

The addition map $s_{1,m}$ is generically finite of degree $m$, so $P_{1,1}(1)=m\Id$, while $P_{0,0}(\frac12c_1(K_\Sigma))(u)=(\int_\Sigma\frac12c_1(K_\Sigma))\,u=(g-1)u$; hence $L_{1,1}(1)=(m-g+1)\Id=H$. Finally \eqref{eq:polishchuk} gives
\begin{gather*}
[L_{2,0}(1),L_{0,2}(1)]=-4L_{1,1}(1),\\
[L_{1,1}(1),L_{2,0}(1)]=2L_{2,0}(1),\qquad[L_{1,1}(1),L_{0,2}(1)]=-2L_{0,2}(1),
\end{gather*}
which are the stated relations.
\end{proof}

The proof of \cref{thm:B} in \cref{sec:sl2} does not use \eqref{eq:polishchuk}; \cref{prop:polishchuk} gives an independent verification of it, given \cite{Polishchuk2007}, and a point of contact with the algebras of correspondences appearing in the proof of $P=W$ \cite{HauselMellitMinetsSchiffmann2022}, although the relation between the two appearances is not clear to us. 

For a fixed twisting bundle the nonminimal critical manifolds select only a finite collection of summands; all interior arrows agree with the restrictions of Polishchuk's operators, but the collection is not a subrepresentation, since $X^+$ leaves it at the end adjacent to the minimum.

\section{Nonadjacent critical manifolds and divided powers}\label{sec:nonadjacent}

For $u>\ell+1$ the compactified space of trajectories from $C_u$ to $C_\ell$ contains broken trajectories through intermediate critical manifolds, and its structure is related to the resolutions of secant varieties studied by Bertram \cite{Bertram1992}; see \cite[\S6]{Wilkin2025}. We do not analyse it in general, but over reduced divisors the image of each fibre is described by the elementary transformations of \cref{sec:family}, performed at several points (\cref{prop:product-fibres}).

The classification \eqref{eq:pairs} of the pairs of endpoints nevertheless allows us to compute the push--pull operators through the spaces of pairs. For $m\geq0$ and $\delta\geq1$ define
\begin{gather*}
X^{+,(\delta)}:=2^{-\delta}(j_{m,\delta})_*\pr_m^*\colon H^*(\Sym^m\Sigma)\to H^{*+2\delta}(\Sym^{m+2\delta}\Sigma),\\
X^{-,(\delta)}:=2^{-\delta}(\pr_m)_*j_{m,\delta}^*\colon H^*(\Sym^{m+2\delta}\Sigma)\to H^{*-2\delta}(\Sym^m\Sigma),
\end{gather*}
where now $\pr_m\colon\Sym^m\Sigma\times\Sym^\delta\Sigma\to\Sym^m\Sigma$ is the projection. By the projection formula, $X^{-,(\delta)}$ is the Poincar\'e adjoint of $X^{+,(\delta)}$.

\begin{proposition}\label{prop:divided}
For $m\geq0$ and $\delta\geq1$,
\[
X^{\pm,(\delta)}=(X^\pm)^{(\delta)}:=\frac1{\delta!}(X^\pm)^\delta.
\]
\end{proposition}

\begin{proof}
For $i\geq1$ let $\tilde\jmath_i\colon\Sym^m\Sigma\times\Sigma^i\to\Sym^{m+2i}\Sigma$, $(Z,p_1,\dots,p_i)\mapsto Z+2(p_1+\dots+p_i)$, so that $\tilde\jmath_1=j_m$ and $j_{m+2i}\circ(\tilde\jmath_i\times\Id_\Sigma)=\tilde\jmath_{i+1}$. The square
\[
\begin{tikzcd}
\Sym^m\Sigma\times\Sigma^i\times\Sigma\arrow[r,"\tilde\jmath_i\times\Id_\Sigma"]\arrow[d] & \Sym^{m+2i}\Sigma\times\Sigma\arrow[d,"\pr"]\\
\Sym^m\Sigma\times\Sigma^i\arrow[r,"\tilde\jmath_i"] & \Sym^{m+2i}\Sigma
\end{tikzcd}
\]
whose vertical maps forget the last factor $\Sigma$, is cartesian, being the product of its bottom row with $\Sigma$. Base change in it, and induction on $i$, show that the $\delta$-fold composite of the adjacent correspondences is parametrised by $\Sym^m\Sigma\times\Sigma^\delta$, a point $(Z,p_1,\dots,p_\delta)$ recording the successive modifications $Z_i=Z+2p_1+\dots+2p_i$:
\[
X^+\circ\dots\circ X^+=2^{-\delta}(\tilde\jmath)_*\widetilde{\pr}^*,\qquad\tilde\jmath:=\tilde\jmath_\delta,
\]
with $\widetilde{\pr}$ the projection to $\Sym^m\Sigma$.

Now $\tilde\jmath=j_{m,\delta}\circ(\Id\times q_\delta)$, where $q_\delta\colon\Sigma^\delta\to\Sym^\delta\Sigma$ is the quotient map, which is generically finite of degree $\delta!$, so that $(q_\delta)_*1=\delta!$. The projection formula gives $(X^+)^\delta=\delta!\,X^{+,(\delta)}$. The statement for $X^-$ follows by taking Poincar\'e adjoints.
\end{proof}

Thus the correspondence $(Z,D)\mapsto(Z,Z+2D)$ realises the divided powers of the adjacent operators, which proves the first part of \cref{thm:C}(ii); the second part is \cref{prop:product-fibres,cor:alpha-delta} below. The factor $\delta!$ has a simple origin: an iterated adjacent modification remembers the ordered tuple $(p_1,\dots,p_\delta)$, whereas the nonadjacent one remembers only the divisor $D=p_1+\dots+p_\delta$, and the diagonals do not contribute because degree is computed at a generic point.

In particular the spaces of pairs between nonadjacent critical manifolds produce nothing beyond the $\sltwo$ of \cref{thm:B}.

The iterated operators are nevertheless explicit:

\begin{proposition}\label{prop:iterated}
Let $v\in P^kV$. On $H^*(\Sym^m\Sigma)$,
\[
(X^-)^{(\delta)}(x^r\Theta^sv)=\sum_{j=\max\{0,\delta-r\}}^{\min\{\delta,s\}}2^jj!\binom{s}{j}\binom{r}{\delta-j}\binom{g-k-s+j}{j}\,x^{r-\delta+j}\Theta^{s-j}v,
\]
and
\[
(X^+)^{(\delta)}(x^r\Theta^sv)=\frac1{\delta!}\sum_{j=-\min\{\delta,s\}}^{\delta}c_{\delta,j}\,x^{r+\delta-j}\Theta^{s+j}v,
\]
where $c_{0,0}=1$, $c_{0,j}=0$ for $j\neq0$, $c_{\delta,j}=0$ outside the stated range, and
\[
c_{\delta+1,j}=(m+g+1-r-2k-4s+\delta-3j)\,c_{\delta,j}-c_{\delta,j-1}+2(s+j+1)(g-k-s-j)\,c_{\delta,j+1}.
\]
\end{proposition}

\begin{proof}
Since $\partial/\partial x$ and $\Lambda_\Theta$ commute, \cref{cor:lowering} and the binomial theorem give
\[
(X^-)^{(\delta)}=\frac1{\delta!}\sum_j2^j\binom\delta j(\partial/\partial x)^{\delta-j}\Lambda_\Theta^j.
\]
Now
\[
(\partial/\partial x)^{\delta-j}x^r=\frac{r!}{(r-\delta+j)!}\,x^{r-\delta+j},
\]
which vanishes unless $j\geq\delta-r$, and by \eqref{eq:lefschetz}
\[
\Lambda_\Theta^j(\Theta^sv)=\frac{s!\,(g-k-s+j)!}{(s-j)!\,(g-k-s)!}\,\Theta^{s-j}v,
\]
which vanishes unless $j\leq s$. Combining these gives the first formula.

For the second, each application of $X^+$, by \eqref{eq:Xplus}, changes the exponents by $(r,s)\mapsto(r+1,s)$, $(r,s+1)$ or $(r+2,s-1)$, so after $i$ steps every monomial has the form $x^{r+i-j}\Theta^{s+j}v$ on $\Sym^{m+2i}\Sigma$, with coefficient $c_{i,j}$. Applying \eqref{eq:Xplus} on $\Sym^{m+2i}\Sigma$ to this monomial contributes $(m+g+1-r-2k-4s+i-3j)c_{i,j}$ to $c_{i+1,j}$, $-c_{i,j}$ to $c_{i+1,j+1}$, and $2(s+j)(g-k-s-j+1)c_{i,j}$ to $c_{i+1,j-1}$, which is the stated recursion.
\end{proof}

\subsection{Fibres over reduced divisors}
The fibres of the compactified trajectory spaces over $\cP^{\ell+\delta}_\ell$ have complex dimension $\delta$, and $\alpha^\delta$ plays for them the role that $\alpha$ plays for adjacent pairs.

\begin{proposition}\label{prop:product-fibres}
Let $u=\ell+\delta$ with $\delta\geq1$ and $C_u$, $C_\ell$ nonminimal, let $x_u=[L_1\oplus L_2,\phi]\in C_u$, and let $D=p_1+\dots+p_\delta$ be a reduced effective divisor, so that $x_\ell=[L_1(-D)\oplus L_2(D),\phi\otimes s_D^2]\in C_\ell$. Performing the construction of \cref{lem:elementary} on $L_1\oplus L_2(D)$ at each of the points $p_i$ gives a family of stable Higgs bundles parametrised by $(\PP^1)^\delta$, and hence a morphism $\gamma_D\colon(\PP^1)^\delta\to\M$. The morphism $\gamma_D$ is injective, its image is the set of points lying on unbroken or broken trajectories from $x_u$ to $x_\ell$, the open subset $(\C^*)^\delta$ is mapped onto the points on unbroken trajectories, and
\[
\gamma_D^*\alpha=\zeta_1+\dots+\zeta_\delta,\qquad\int_{(\PP^1)^\delta}\gamma_D^*\alpha^\delta=\delta!,
\]
where $\zeta_i$ is the positive generator of $H^2$ of the $i$-th factor.
\end{proposition}

\begin{proof}
Put $Q_D=L_2(D)/L_2=\bigoplus_iQ_{p_i}$, choose $q_{1,i}$ and $q_{2,i}$ at each $p_i$ as in \cref{sec:family}, and let $[t_{i,0}:t_{i,1}]$ be the coordinates on the $i$-th factor of $(\PP^1)^\delta$. Let $\cS$ be the kernel of the sum over $i$ of the maps \eqref{eq:qmap} at $p_i$, with $t_0,t_1$ replaced by $t_{i,0},t_{i,1}$. The divisors $(\PP^1)^\delta\times\{p_i\}$ are disjoint, so the proof of \cref{lem:elementary} applies near each of them: $\cS$ is a rank two vector bundle with $\det\cS\cong\pr_\Sigma^*(L_1L_2)$, and its fibre $\cS_t$ is the subsheaf of $L_1\oplus L_2(D)$ cut out by $t_{i,0}q_{1,i}=t_{i,1}q_{2,i}$ at each $p_i$. The Higgs field $\Phi_\cS$ is defined by \eqref{eq:PhiS}.

Let $A=\{i:t_i=[1:0]\}$ and $D_A=\sum_{i\in A}p_i$. As in the proof of \cref{lem:higgs}, $\ker\Phi_{\cS_t}=\{(0,s_2)\in\cS_t\}=L_2(D_A)$ is the only $\Phi_{\cS_t}$-invariant line subbundle, and $\deg L_2(D_A)\leq\deg L_2(D)<\frac12(\deg L_1+\deg L_2)$ because $x_\ell$ is stable. So every fibre is stable, and $(\cS,\Phi_\cS)$ defines $\gamma_D$.

Suppose first that $t_i=[z_i:1]$ with $z_i\in\C^*$ for all $i$. As in \cref{lem:extension}, $\cS_t$ is the extension \eqref{eq:ext} of class $\sum_iz_ie_{p_i}$, so $\gamma_D(t)$ flows up to $x_u$. The classes $e_{p_i}$ are linearly independent, since their projectivisations $\iota(p_i)$ span $\langle D\rangle$, which has dimension $\delta-1$ (\cref{sec:flows}); as the unstable manifold of $x_u$ is identified with $H^1(L_1^{-1}L_2)$, distinct $t$ give distinct points. Moreover $\cS_t\cap(L_1\oplus0)=L_1(-D)$, and in the local frames of the proof of \cref{lem:elementary} the quotient $\cS_t/L_1(-D)$ is generated at $p_i$ by the image of $\varepsilon_1+z_i\varepsilon_2$, so it is torsion-free, isomorphic to $L_2(D)$. Since $\deg L_1(-D)=\ell>d/2$, this is the destabilising subbundle, and by \eqref{eq:down-limit} and the computation in the proof of \cref{lem:higgs}, $\gamma_D(t)$ flows down to $x_\ell$. Conversely, a point on an unbroken trajectory from $x_u$ to $x_\ell$ is an extension of class $e$ with $[e]\in\langle D\rangle\setminus\Sec^{\delta-1}(\Sigma)$ by \cref{prop:classification}. For reduced $D$ the image of $\partial_D$ is spanned by the classes $e_{p_i}$, so $e=\sum_iz_ie_{p_i}$, and all $z_i$ are nonzero since otherwise $[e]$ would lie in the span of a divisor of degree less than $\delta$.

A broken trajectory from $x_u$ to $x_\ell$ passes through critical points whose divisors lie between $\divisor\phi$ and $\divisor\phi+2D$, that is, through the points $x_B=[L_1(-D_B)\oplus L_2(D_B),\phi\otimes s_{D_B}^2]$ for subsets $B$. The argument of the previous paragraph, applied to $x_B$ and $D_{B'}-D_B$ for $B\subset B'$, shows that the points on trajectories from $x_B$ to $x_{B'}$ are the $\gamma_D(t)$ with $t_i=[1:0]$ for $i\in B$, $t_i=[z_i:1]$ with $z_i\neq0$ for $i\in B'\setminus B$ and $t_i=[0:1]$ for $i\notin B'$, and that $\gamma_D$ is injective on this stratum. This identifies the image of $\gamma_D$. Since a point which is not fixed lies on a single $\C^*$-orbit, and the critical points $x_B$ are distinct, the images of distinct strata are disjoint, so $\gamma_D$ is injective.

Finally, Grothendieck--Riemann--Roch applied at each $p_i$ exactly as in the proof of \cref{prop:alpha} gives
\[
\ch(\cS)=\ch(L_1)+\ch(L_2(D))-\sum_i(\pt+\zeta_i\pt)=2+c_1(L_1)+c_1(L_2)-\sum_i\zeta_i\pt,
\]
so $c_2(\PP\cS)=\sum_i\zeta_i\otimes\pt$ and $\gamma_D^*\alpha=\sum_i\zeta_i$. The coefficient of $\zeta_1\cdots\zeta_\delta$ in $(\zeta_1+\dots+\zeta_\delta)^\delta$ is $\delta!$.
\end{proof}

\begin{corollary}\label{cor:alpha-delta}
Let $C_u$ and $C_\ell$ be nonminimal critical manifolds with $u=\ell+\delta$. The coefficient \eqref{eq:AB} of $\alpha^\delta$ from $C_\ell$ to $C_u$ is
\[
T^{\ell,u}_{\alpha^\delta}=\delta!\,(p^u)_*p_\ell^*=2^\delta\delta!\,(X^-)^{(\delta)}=(2X^-)^\delta.
\]
\end{corollary}

\begin{proof}
Let $\rho\colon\Fbar^u_\ell\to\cP^u_\ell$ be as in the proof of \cref{lem:bandwidth}, and let $a$ and $b$ be closed forms on $C_\ell$ and $C_u$. As there, $\int_{C_u}T^{\ell,u}_{\alpha^\delta}(a)\smile b$ is the integral over $\Fbar^u_\ell$ of $\ev^*\alpha^\delta\wedge\rho^*\kappa$, where $\kappa$ is the component of $(p_\ell^*a\wedge(p^u)^*b)|_{\cP^u_\ell}$ of top degree $2m+2\delta$, $m=m(u)$, with the sign of \eqref{eq:AB-pairs}. Integrating over the fibres of $\rho$,
\[
\int_{\Fbar^u_\ell}\ev^*\alpha^\delta\wedge\rho^*\kappa=\int_{\cP^u_\ell}c\,\kappa,\qquad c(y)=\int_{\rho^{-1}(y)}\ev^*\alpha^\delta,
\]
for $y$ a regular value of $\rho$. If moreover $y=(x_u,x_\ell)$ with $D$ reduced, then $\rho^{-1}(y)$ consists of the points on broken and unbroken trajectories from $x_u$ to $x_\ell$, so by \cref{prop:product-fibres} the map $\ev$ sends it onto $\gamma_D((\PP^1)^\delta)$. It does so injectively over the dense open subset of points on unbroken trajectories, while the boundary of $\rho^{-1}(y)$, consisting of broken trajectories, is sent into the image of the boundary strata of $(\PP^1)^\delta$, of real dimension at most $2\delta-2$. Hence $c(y)=\int\gamma_D^*\alpha^\delta=\delta!$. Such $y$ form a subset of full measure, so the integral equals $\delta!\int_{\cP^u_\ell}\kappa$, which gives $T^{\ell,u}_{\alpha^\delta}=\delta!\,(p^u)_*p_\ell^*$. Under the identification of $\cP^u_\ell$ with $\Sym^m\Sigma\times\Sym^\delta\Sigma$, $(p^u)_*p_\ell^*=(\pr_m)_*j_{m,\delta}^*=2^\delta(X^-)^{(\delta)}$ by \cref{prop:divided}.
\end{proof}

This agrees with \cref{cor:alpha-offdiagonal}. In the Austin--Braam splitting, cup product with $\alpha^\delta$ is the $\delta$-th power of cup product with $\alpha$. Since the only off-diagonal components of the latter are the adjacent coefficients $2X^-$, the component of its $\delta$-th power from $C_\ell$ to $C_{\ell+\delta}$ is $(2X^-)^\delta$. \Cref{prop:product-fibres} also explains the factor $\delta!$ in \cref{prop:divided} geometrically: it is $\int\alpha^\delta$ over a product of $\delta$ projective lines on which $\alpha$ has degree one in each factor.

\section{The \texorpdfstring{$\SL_2$}{SL2} and \texorpdfstring{$\GL_2$}{GL2} moduli spaces}\label{sec:SLGL}

The calculation was carried out on the $\PGL_2$ moduli space because its nonminimal critical manifolds are symmetric products. We record which parts extend to $\SL_2$ and $\GL_2$. All statements concern the adjacent correspondences between nonminimal critical manifolds; as before, no correspondence with the minimum is computed, and the finite collection of nonminimal critical manifolds for fixed $\cL$ is not claimed to be an $\sltwo$-module.

\subsection{Fixed determinant}
Fix $\Lambda\in\Pic^d\Sigma$ as in \cref{sec:moduli}. By \cref{sec:critical}, the nonminimal critical manifolds of the moduli space $\M_\Sigma(\SL_2,\Lambda,\cL)$ are
\[
C^{\SL}_\ell=\bigl\{(D,L_1)\in\Sym^{m(\ell)}\Sigma\times\Pic^\ell\Sigma | L_1^2\cong\Lambda\cL(-D)\bigr\},
\]
and $q_\ell(D,L_1)=D$ is the pullback of the squaring map $\Pic^\ell\Sigma\to\Pic^{2\ell}\Sigma$ along $D\mapsto\Lambda\cL(-D)$. It is a finite \'etale $\Gamma_2$-torsor, $\Gamma_2$ acting by $M\cdot(D,L_1)=(D,L_1\otimes M)$; connectedness of the cover is not needed.

When $C^{\SL}_\ell$ and $C^{\SL}_{\ell-1}$ are both nonminimal, the adjacent correspondence lifts to
\[
j^{\SL}\colon C^{\SL}_\ell\times\Sigma\to C^{\SL}_{\ell-1},\qquad(D,L_1,p)\mapsto(D+2p,L_1(-p)),
\]
which lands in $C^{\SL}_{\ell-1}$ because $L_1(-p)^2\cong\Lambda\cL(-D-2p)$. The pair $(\pr,j^{\SL})$ is $\Gamma_2$-equivariant, with quotient $(\pr_m,j_m)$ for $m=m(\ell)$.

The family \eqref{eq:S} has determinant $L_1L_2\cong\Lambda$ and trace-free Higgs field, so it lies in the fixed-determinant locus; with \cref{cor:adjacent} this identifies $(\pr,j^{\SL})$ with the endpoint correspondence of adjacent trajectories in $\M_\Sigma(\SL_2,\Lambda,\cL)$. Define
\begin{gather*}
X^+_{\SL}:=\tfrac12j^{\SL}_*\pr^*\colon H^*(C^{\SL}_\ell)\to H^{*+2}(C^{\SL}_{\ell-1}),\\
X^-_{\SL}:=\tfrac12\pr_*(j^{\SL})^*\colon H^*(C^{\SL}_{\ell-1})\to H^{*-2}(C^{\SL}_\ell).
\end{gather*}
They commute with $\Gamma_2$, so they preserve the decomposition $H^*(C^{\SL}_\ell)=\bigoplus_\chi H^*(C^{\SL}_\ell)_\chi$ over characters $\chi\colon\Gamma_2\to\{\pm1\}$.

We call a nonminimal critical manifold $C_\ell$, or $C^{\SL}_\ell$, \emph{interior} if it is not adjacent to the minimum, that is, if $C_{\ell-1}$ is also nonminimal; equivalently, $2\ell-d\geq3$.

\begin{proposition}\label{prop:SL}
We have $q_{\ell-1}^*\circ X^+=X^+_{\SL}\circ q_\ell^*$ and $q_\ell^*\circ X^-=X^-_{\SL}\circ q_{\ell-1}^*$. Consequently $q^*$ identifies $\bigl(H^*(\Sym^{m(\ell)}\Sigma),X^+,X^-\bigr)$ with $\bigl(H^*(C^{\SL}_\ell)^{\Gamma_2},X^+_{\SL},X^-_{\SL}\bigr)$, and the relations of \cref{thm:B} hold on the $\Gamma_2$-invariant parts of the interior nonminimal summands, with $H=(m(\ell)-g+1)\Id$.
\end{proposition}

\begin{proof}
With $m=m(\ell)$, consider the squares
\begin{equation}\label{eq:SL-squares}
\begin{tikzcd}
C^{\SL}_\ell\times\Sigma\arrow[r,"j^{\SL}"]\arrow[d,"q_\ell\times\Id_\Sigma"'] & C^{\SL}_{\ell-1}\arrow[d,"q_{\ell-1}"]\\
\Sym^m\Sigma\times\Sigma\arrow[r,"j_m"] & \Sym^{m+2}\Sigma
\end{tikzcd}
\qquad
\begin{tikzcd}
C^{\SL}_\ell\times\Sigma\arrow[r,"\pr"]\arrow[d,"q_\ell\times\Id_\Sigma"'] & C^{\SL}_\ell\arrow[d,"q_\ell"]\\
\Sym^m\Sigma\times\Sigma\arrow[r,"\pr_m"] & \Sym^m\Sigma
\end{tikzcd}
\end{equation}
Both are cartesian. The second is the product of $q_\ell$ with $\Sigma$. For the first, the fibre product of $q_{\ell-1}$ and $j_m$ consists of triples $(D,p,L_1')$ with $L_1'^2\cong\Lambda\cL(-D-2p)$, and $(D,L_1,p)\mapsto(D,p,L_1(-p))$ identifies $C^{\SL}_\ell\times\Sigma$ with it, with inverse $L_1=L_1'(p)$.

Base change for these finite \'etale maps gives the two identities, with no factor of $2^{2g}$, which enters only in the transfer identity $q_{\ell*}q_\ell^*=2^{2g}\Id$. Since $q_\ell^*$ is an isomorphism onto the invariant part, the rest follows from \cref{thm:B}.
\end{proof}

\subsection{The nontrivial isotypic parts}
We identify the group $\Gamma_2$ of points of order two of $\Jac(\Sigma)$ with $H_1(\Sigma;\Z/2)$: writing $\Jac(\Sigma)$ as the quotient of $H^0(\Sigma,K_\Sigma)^*$ by $H_1(\Sigma;\Z)$, these points are
\[
\tfrac12H_1(\Sigma;\Z)/H_1(\Sigma;\Z)\cong H_1(\Sigma;\Z)/2H_1(\Sigma;\Z)=H_1(\Sigma;\Z/2).
\]
For a loop $\gamma$ in $\Sigma$ we write $\bar\gamma\in\Gamma_2$ for its class.

\emph{Local systems.} Let $m=m(\ell)$ and let $\chi$ be a character of $\Gamma_2$. The functions on a fibre of $q_\ell$ that are multiplied by $\chi(M)$ under translation by each $M\in\Gamma_2$ form a line, and these lines form a rank one local system $\mathbb L_{\ell,\chi}$ on $\Sym^m\Sigma$. Since $q_\ell$ is a finite covering, $H^*(C^{\SL}_\ell)_\chi=H^*(\Sym^m\Sigma;\mathbb L_{\ell,\chi})$. For $\chi\neq1$, let $\pi_\chi\colon\Sigma_\chi\to\Sigma$ be the connected \'etale double cover whose monodromy along $\gamma$ is $\chi(\bar\gamma)$, and let $\mathbb L_\chi$ be the local system on $\Sigma$ of functions on the fibres of $\pi_\chi$ which change sign under the deck involution $\iota_\chi$. The product of two such functions is $\iota_\chi$-invariant, hence constant on the fibre; this gives an isomorphism $\mathbb L_\chi\otimes\mathbb L_\chi\cong\Q$, which we use throughout. Let $\mathbb L^{(m)}_\chi$ be the local system on $\Sym^m\Sigma$ whose fibre over $D=p_1+\dots+p_m$ is $\mathbb L_{\chi,p_1}\otimes\dots\otimes\mathbb L_{\chi,p_m}$, with repeated factors at repeated points. Its pullback along $q_m\colon\Sigma^m\to\Sym^m\Sigma$ is $\mathbb L_\chi^{\boxtimes m}$, on which $S_m$ acts by permuting the factors, and moving one point of $D$ once around $\gamma$ multiplies its fibres by $\chi(\bar\gamma)$.

Put $W_\chi:=H^1(\Sigma;\mathbb L_\chi)$, and for $v,w\in W_\chi$ let $\omega_\chi(v,w)=\int_\Sigma v\smile w$, where $v\smile w\in H^2(\Sigma;\mathbb L_\chi\otimes\mathbb L_\chi)=H^2(\Sigma;\Q)$.

\begin{lemma}[cf.\ {\cite[proof of Thm.~7.6]{Hitchin1987}}]\label{lem:W-chi}
If $\chi\neq1$, then $H^*(\Sigma;\mathbb L_\chi)=W_\chi$ is concentrated in degree one, $\dim W_\chi=2g-2$, and $\omega_\chi$ is a symplectic form. Moreover $W_\chi$ is the subspace of $H^1(\Sigma_\chi)$ on which $\iota_\chi^*$ acts by $-1$, that is, the first cohomology of the Prym variety of $\Sigma_\chi\to\Sigma$.
\end{lemma}

\begin{proof}
The local system of functions on the fibres of $\pi_\chi$ is $\Q\oplus\mathbb L_\chi$, so $H^*(\Sigma_\chi)=H^*(\Sigma)\oplus H^*(\Sigma;\mathbb L_\chi)$, the summands being the $(+1)$- and $(-1)$-eigenspaces of $\iota_\chi^*$. As $\chi\neq1$, $\Sigma_\chi$ is connected, of genus $2g-1$ by the Riemann--Hurwitz formula. So $H^0(\Sigma_\chi)$ and $H^2(\Sigma_\chi)$ are one-dimensional and fixed by $\iota_\chi^*$, which preserves orientation, and the $(-1)$-eigenspace on $H^1(\Sigma_\chi)$ has dimension $2(2g-1)-2g=2g-2$. For $v,w$ in this eigenspace, $\int_{\Sigma_\chi}v\smile w=2\,\omega_\chi(v,w)$. Poincar\'e duality on $\Sigma_\chi$ pairs the two eigenspaces trivially, since the product of an invariant and an anti-invariant class has integral zero, so it restricts to a nondegenerate form on each, and $\omega_\chi$ is nondegenerate.
\end{proof}

Let $n=g-1$, and choose a symplectic basis $f_1,\dots,f_{2n}$ of $W_\chi$: that is, $\omega_\chi(f_i,f_{i+n})=1$ for $i\leq n$, and $\omega_\chi(f_i,f_j)=0$ for all other $i<j$; and put $\theta_\chi=\sum_{i=1}^nf_i\wedge f_{i+n}$. Let $\Lambda_{\theta_\chi}\colon\Lambda^kW_\chi\to\Lambda^{k-2}W_\chi$ be the contraction \eqref{eq:contraction} defined by $\omega_\chi$, and $L_{\theta_\chi}=\theta_\chi\wedge-$. For $v_1,\dots,v_k\in W_\chi$ write $v_1\times\dots\times v_k:=\pr_1^*v_1\smile\dots\smile\pr_k^*v_k$ on $\Sigma^k$, and
\[
\mathrm{Alt}(v_1,\dots,v_k):=\sum_{\sigma\in S_k}\operatorname{sgn}(\sigma)\,v_{\sigma(1)}\times\dots\times v_{\sigma(k)}.
\]

\begin{proposition}\label{prop:SL-chi}
Let $\chi\neq1$ and $m=m(\ell)$.
\begin{enumerate}[label=\textup{(\roman*)}]
\item \textup{(Hitchin)} $H^*(C^{\SL}_\ell)_\chi$ is concentrated in degree $m$, and $\mathbb L_{\ell,\chi}\cong\mathbb L^{(m)}_\chi$. Any such isomorphism induces an isomorphism $\Lambda^mW_\chi\cong H^m(C^{\SL}_\ell)_\chi$, which sends $v_1\wedge\dots\wedge v_m$ to the class whose pullback along $q_m$ is $\mathrm{Alt}(v_1,\dots,v_m)$.
\item If $C^{\SL}_{\ell-1}$ is also nonminimal, the isomorphisms in \textup{(i)} for $\ell$ and $\ell-1$ can be chosen so that $X^-_{\SL}=\Lambda_{\theta_\chi}$ and $X^+_{\SL}=-L_{\theta_\chi}$.
\item Consequently, if $C^{\SL}_\ell$ is interior, then $[X^-_{\SL},X^+_{\SL}]$ acts on $H^*(C^{\SL}_\ell)_\chi$ as $(m-g+1)\Id$, and together with \cref{prop:SL} the relations of \cref{thm:B} hold on the whole cohomology of the interior nonminimal critical manifolds of $\M_\Sigma(\SL_2,\Lambda,\cL)$.
\end{enumerate}
\end{proposition}

\begin{proof}
\emph{Step 1: part \textup{(i)}.} This is due to Hitchin \cite[proof of Thm.~7.6]{Hitchin1987}, who computes the $\Gamma_2$-isotypic parts of the cohomology of the critical manifolds. He writes $H^*(C^{\SL}_\ell)_\chi$ as the cohomology of $\Sym^m\Sigma$ with coefficients in $\mathbb L_{\ell,\chi}$, identifies the pullback of this local system to $\Sigma^m$ with $\mathbb L_\chi^{\boxtimes m}$, and computes its cohomology as the $S_m$-invariant part of $H^*(\Sigma^m;\mathbb L_\chi^{\boxtimes m})=W_\chi^{\otimes m}$, which is concentrated in degree $m$ by \cref{lem:W-chi}. His argument uses only that $q_\ell$ is the pullback of the squaring map of $\Pic\Sigma$, and so applies for every $\cL$.

We record the form of the invariant classes. Let $\sigma\in S_m$ act on $\Sigma^m$ by $(z_i)_i\mapsto(z_{\sigma(i)})_i$, so that $\sigma^*\pr_i^*=\pr_{\sigma(i)}^*$. Reordering the degree one factors of $\sigma^*(v_1\times\dots\times v_m)$ gives $\operatorname{sgn}(\sigma)\,v_{\sigma^{-1}(1)}\times\dots\times v_{\sigma^{-1}(m)}$, and hence
\begin{equation}\label{eq:sym-Alt}
\textstyle\sum_{\sigma\in S_m}\sigma^*(v_1\times\dots\times v_m)=\mathrm{Alt}(v_1,\dots,v_m).
\end{equation}
Because $q_m^*q_{m*}=\sum_{\sigma\in S_m}\sigma^*$, it follows that the invariant classes are spanned by the classes $\mathrm{Alt}(v_1,\dots,v_m)$. Since $\mathrm{Alt}$ is multilinear and alternating, $v_1\wedge\dots\wedge v_m\mapsto\mathrm{Alt}(v_1,\dots,v_m)$ is a well-defined map from $\Lambda^mW_\chi$ onto the invariants, and it is injective because for $i_1<\dots<i_m$ the classes $\mathrm{Alt}(f_{i_1},\dots,f_{i_m})$ involve disjoint sets of basis vectors $f_{j_1}\times\dots\times f_{j_m}$.

\emph{Step 2: the correspondences on $\Sigma^m$.} Over $\Sym^m\Sigma\times\Sigma$ there are two isomorphisms of local systems. The bijections $q_\ell^{-1}(D)\to q_{\ell-1}^{-1}(D+2p)$, $L_1\mapsto L_1(-p)$, given by $j^{\SL}$, are $\Gamma_2$-equivariant, and pulling back functions along them gives $\pr^*\mathbb L_{\ell,\chi}\cong j_m^*\mathbb L_{\ell-1,\chi}$. The isomorphism $\mathbb L_{\chi,p}\otimes\mathbb L_{\chi,p}\cong\Q$ gives $j_m^*\mathbb L^{(m+2)}_\chi\cong\pr^*\mathbb L^{(m)}_\chi$. Together with the isomorphisms of (i) they form an automorphism of a rank one local system on the connected space $\Sym^m\Sigma\times\Sigma$, which is a nonzero scalar; rescaling the isomorphism for $\ell-1$, we may assume it is $1$. Since the squares \eqref{eq:SL-squares} are cartesian, $X^-_{\SL}$ and $X^+_{\SL}$ are then $\frac12\pr_*j_m^*$ and $\frac12j_{m*}\pr^*$, computed with coefficients in $\mathbb L^{(m)}_\chi$ and $\mathbb L^{(m+2)}_\chi$.

Let $J\colon\Sigma^m\times\Sigma\to\Sigma^{m+2}$, $J(z,p)=(z,p,p)$, and let $\pr\colon\Sigma^m\times\Sigma\to\Sigma^m$ be the projection. In the diagram
\[
\begin{tikzcd}
\Sigma^m\arrow[d,"q_m"'] & \Sigma^m\times\Sigma\arrow[l,"\pr"']\arrow[r,"J"]\arrow[d,"q_m\times\Id_\Sigma"] & \Sigma^{m+2}\arrow[d,"q_{m+2}"]\\
\Sym^m\Sigma & \Sym^m\Sigma\times\Sigma\arrow[l,"\pr_m"]\arrow[r,"j_m"'] & \Sym^{m+2}\Sigma
\end{tikzcd}
\]
both squares commute. The left-hand one is cartesian, being the product of $q_m$ with $\Sigma$; the right-hand one is not, as $q_{m+2}$ has degree $(m+2)!$ and $q_m\times\Id_\Sigma$ has degree $m!$. Base change in the left-hand square and commutativity of the right-hand one give the first identity below. For the second, $(q_m\times\Id_\Sigma)_*(q_m\times\Id_\Sigma)^*=m!\,\Id$ gives $j_{m*}=\frac1{m!}q_{m+2*}J_*(q_m\times\Id_\Sigma)^*$, and we apply $q_{m+2}^*q_{m+2*}=\sum_{\sigma\in S_{m+2}}\sigma^*$:
\begin{equation}\label{eq:X-on-Sigma}
q_m^*X^-_{\SL}(c)=\tfrac12\pr_*J^*q_{m+2}^*c,\qquad q_{m+2}^*X^+_{\SL}(b)=\frac1{2\,m!}\sum_{\sigma\in S_{m+2}}\sigma^*J_*\bigl(q_m^*b\times1\bigr).
\end{equation}

\emph{Step 3: $X^-_{\SL}=\Lambda_{\theta_\chi}$.} Since $J^*\pr_{m+1}^*=J^*\pr_{m+2}^*$, we have $J^*(w_1\times\dots\times w_{m+2})=\omega_\chi(w_{m+1},w_{m+2})\,w_1\times\dots\times w_m\times\pt$, and $\pr_*$ removes the factor $\pt$. Apply this to $\mathrm{Alt}(v_1,\dots,v_{m+2})$ and fix positions $a<b$. The permutations $\sigma$ with $\{\sigma(m+1),\sigma(m+2)\}=\{a,b\}$ list the remaining indices in some order and then $a,b$ or $b,a$. Moving $v_a$ and $v_b$ to the last two places in the order $a,b$ costs the sign $(-1)^{(m+2-b)+(m+1-a)}=(-1)^{a+b-1}$; the order $b,a$ costs one more sign but contributes $\omega_\chi(v_b,v_a)=-\omega_\chi(v_a,v_b)$. So the two orders contribute equally, and
\begin{multline*}
\tfrac12\pr_*J^*\mathrm{Alt}(v_1,\dots,v_{m+2})\\
=\sum_{a<b}(-1)^{a+b-1}\omega_\chi(v_a,v_b)\,\mathrm{Alt}(v_1,\dots,\widehat{v_a},\dots,\widehat{v_b},\dots,v_{m+2}),
\end{multline*}
which by \eqref{eq:contraction} is $\mathrm{Alt}$ of $\Lambda_{\theta_\chi}(v_1\wedge\dots\wedge v_{m+2})$.

\emph{Step 4: $X^+_{\SL}=-L_{\theta_\chi}$.} Let $\Delta\colon\Sigma\to\Sigma\times\Sigma$ be the diagonal. By the K\"unneth formula and \cref{lem:W-chi}, $\Delta_*1\in H^2(\Sigma\times\Sigma;\mathbb L_\chi\boxtimes\mathbb L_\chi)$ is a combination of the classes $f_i\times f_j$, determined by $\int(\Delta_*1)\smile(u\times w)=\int_\Sigma u\smile w=\omega_\chi(u,w)$ for $u,w\in W_\chi$. Moving $f_j$ past $u$ gives $\int(f_i\times f_j)\smile(u\times w)=-\omega_\chi(f_i,u)\,\omega_\chi(f_j,w)$, and pairing the expansion $u=\sum_{i=1}^n\bigl(\omega_\chi(u,f_{i+n})f_i-\omega_\chi(u,f_i)f_{i+n}\bigr)$ with $w$ gives
\[
\omega_\chi(u,w)=\sum_{i=1}^n\bigl(\omega_\chi(f_i,u)\,\omega_\chi(f_{i+n},w)-\omega_\chi(f_{i+n},u)\,\omega_\chi(f_i,w)\bigr).
\]
Hence
\[
\Delta_*1=-\sum_{i=1}^n\bigl(f_i\times f_{i+n}-f_{i+n}\times f_i\bigr).
\]
Now let $b$ correspond to $v_1\wedge\dots\wedge v_m$. As $J=\Id_{\Sigma^m}\times\Delta$, we have $J_*(q_m^*b\times1)=\mathrm{Alt}(v_1,\dots,v_m)\times\Delta_*1$. Applying \eqref{eq:sym-Alt} on $\Sigma^{m+2}$ to each term of $\mathrm{Alt}(v_1,\dots,v_m)$ gives
\[
\textstyle\sum_{\sigma\in S_{m+2}}\sigma^*\bigl(\mathrm{Alt}(v_1,\dots,v_m)\times x\times y\bigr)=m!\,\mathrm{Alt}(v_1,\dots,v_m,x,y),
\]
which is antisymmetric in $x,y$. So by \eqref{eq:X-on-Sigma}
\[
q_{m+2}^*X^+_{\SL}(b)=-\sum_{i=1}^n\mathrm{Alt}(v_1,\dots,v_m,f_i,f_{i+n}),
\]
which is $-\mathrm{Alt}$ of $v_1\wedge\dots\wedge v_m\wedge\theta_\chi=\theta_\chi\wedge v_1\wedge\dots\wedge v_m$.

\emph{Step 5: the relations.} As in \cref{sec:sl2}, $[\Lambda_{\theta_\chi},L_{\theta_\chi}]=(n-m)\Id$ on $\Lambda^mW_\chi$ \cite[pp.~118--122]{GriffithsHarris1994}, since $\dim W_\chi=2n$. The operators $X^-_{\SL}X^+_{\SL}$ and $X^+_{\SL}X^-_{\SL}$ are endomorphisms of $H^*(C^{\SL}_\ell)_\chi$, so they do not see the rescaling in Step 2, and by Steps 3 and 4, $[X^-_{\SL},X^+_{\SL}]=-[\Lambda_{\theta_\chi},L_{\theta_\chi}]=(m-g+1)\Id$. This is (iii); the relations involving $H$ hold because $X^\pm_{\SL}$ change $m$ by $\pm2$.
\end{proof}

Thus, on the nontrivial isotypic parts, the operators of \cref{thm:B} are the Lefschetz operators of the symplectic vector space $W_\chi$. In particular the analogue of the Fock space for a nontrivial character, $\bigoplus_{m\equiv\epsilon\,(2)}\Lambda^mW_\chi$, is a finite-dimensional $\sltwo$-module, with weights $m-g+1$, $0\leq m\leq2g-2$, symmetric about zero; by contrast, the invariant part is infinite-dimensional, with weights bounded below (\cref{rem:weights}). For a fixed $\cL$ only the summands with $m<\deg\cL$ occur; nevertheless, in contrast with the invariant part, the module is in most cases realised in full by the nonminimal critical manifolds (\cref{rem:prym}).

\begin{remark}[The Prym variety]\label{rem:prym}
Let $P_\chi$ be the Prym variety of $\Sigma_\chi\to\Sigma$, so that $H^*(P_\chi)=\Lambda^*W_\chi$ by \cref{lem:W-chi}. The principal polarisation of $\Jac(\Sigma_\chi)$ restricts to twice a principal polarisation $\Xi$ of $P_\chi$ \cite{Mumford1974}, and $\int_{\Sigma_\chi}=2\,\omega_\chi$ on $W_\chi$, so $\theta_\chi$ is the class of $\Xi$. Thus \cref{prop:SL-chi} says that the $\chi$-part of $C^{\SL}_\ell$ is $H^{m(\ell)}(P_\chi)$, and that the flow and the reversed flow act on these pieces as the dual Lefschetz operator and minus the Lefschetz operator of $(P_\chi,\Xi)$.

Two features distinguish these parts from the invariant part. First, on $\chi$-parts cup product with $\alpha$ is given by gradient trajectories alone: its diagonal coefficients vanish, since $H^*(C^{\SL}_\ell)_\chi$ is concentrated in the single degree $m(\ell)$, and its nonadjacent coefficients vanish by the dimension count of \cref{lem:bandwidth}, which applies verbatim because the spaces of trajectories of $\M^{\SL}$ between nonminimal critical manifolds are finite \'etale covers of those of $\M$. Second, there is no truncation. Let $\epsilon\equiv\deg\cL+d\pmod2$. If $\deg\cL>2g-2$, or if $\cL=K_\Sigma$ and $d$ is odd, then every $\Lambda^mW_\chi$ with $0\leq m\leq2g-2$ and $m\equiv\epsilon$ is the $\chi$-part of a nonminimal critical manifold, while $\Lambda^mW_\chi=0$ for $m>2g-2$. Hence, with $X^\pm_{\SL}=0$ into critical manifolds that do not exist, the relations of \cref{thm:B} hold on the whole of $\bigoplus_\ell H^*(C^{\SL}_\ell)_\chi\cong\bigoplus_{m\equiv\epsilon}H^m(P_\chi)$, which is the complete Lefschetz $\sltwo$-module of $(P_\chi,\Xi)$, realised by gradient trajectories. When $\cL=K_\Sigma$ and $d$ is even, exactly the top piece $\Lambda^{2g-2}W_\chi$ is missing.

Finally, let $\cL=K_\Sigma$ and $d$ be odd. Then $\M^{\SL}$ is smooth and $f$ is perfect on it (\cref{thm:frankel}), the Morse filtration is $\Gamma_2$-invariant, and $\Gamma_2$ acts trivially on the cohomology of the minimum \cite{HarderNarasimhan1975}. Since $\lambda_\ell+m(\ell)=6g-6-m(\ell)$, it follows that the $\chi$-part of $H^k(\M^{\SL})$ is $H^{6g-6-k}(P_\chi)$ when $6g-6-k$ is odd, and vanishes otherwise. This recovers the variant Betti numbers of Hitchin \cite[Thm.~7.6]{Hitchin1987}, and shows that on the associated graded of the variant cohomology, cup product with $\alpha$ acts through the Lefschetz $\sltwo$ of $\Xi$.
\end{remark}

\subsection{The \texorpdfstring{$\GL_2$}{GL2} moduli space}
Let $\M_\Sigma(\GL_2,d,\cL)$ be the moduli space in which neither the determinant nor the trace is fixed. There is a finite quotient presentation
\[
\M_\Sigma(\GL_2,d,\cL)\cong\bigl(\Jac(\Sigma)\times H^0(\Sigma,\cL)\times\M_\Sigma(\SL_2,\Lambda,\cL)\bigr)/\Gamma_2,
\]
given by
\[
\bigl(M,\Phi_0,(E,\Phi)\bigr)\mapsto(E\otimes M,\Phi+\Phi_0\Id),
\]
with $\Gamma_2$ acting diagonally. It acts on $\Jac(\Sigma)$ by translations, hence trivially on cohomology, and $H^0(\Sigma,\cL)$ is contractible, so
\begin{equation}\label{eq:GL-coh}
H^*\bigl(\M_\Sigma(\GL_2,d,\cL)\bigr)\cong H^*(\M)\otimes H^*(\Jac\Sigma).
\end{equation}
The $\C^*$-action scales $\Phi_0$ as well as the trace-free part, so fixed points have $\Phi_0=0$, and so do trajectories between critical manifolds, since along an orbit with $\Phi_0\neq0$ the function $f$ is unbounded as $z\to\infty$; and the determinant is constant along the flow. Hence, in \eqref{eq:GL-coh}, the adjacent coefficients of cup product with $\frac12\alpha$ are $X^-\otimes\Id_{H^*(\Jac\Sigma)}$ for the flow and $X^+\otimes\Id_{H^*(\Jac\Sigma)}$ for the reversed flow.

On the $\GL_2$ space one should also take the Jacobian into account. With $\vartheta_1,\dots,\vartheta_{2g}$ a symplectic basis of $H^1(\Jac\Sigma)$ pulled back by the determinant map, consider
\[
\tilde\alpha=\alpha\otimes1+1\otimes\Theta_{\Jac},\qquad\Theta_{\Jac}=\sum_i\vartheta_i\vartheta_{i+g}.
\]
The second term is diagonal with respect to the critical manifolds, so the adjacent coefficients of $\frac12\tilde\alpha$ are again $X^-\otimes\Id$ and $X^+\otimes\Id$.

Thus the flow line calculation contains all the noncentral adjacent information for $\GL_2$, while an $\sltwo$ of relative Lefschetz type for $\GL_2$ must also involve the hard Lefschetz $\sltwo$ of $\Theta_{\Jac}$ on $H^*(\Jac\Sigma)$. This completes the proof of \cref{thm:C}(iii).

\subsection{Relation with Langlands duality}
For $\cL=K_\Sigma$ the groups $\SL_2$ and $\PGL_2$ are Langlands dual and have the same Hitchin base. Over the regular locus, the $\SL_2$ Hitchin fibre is a torsor for the Prym variety $\Prym(\hat\Sigma/\Sigma)$ of the spectral double cover $\hat\pi\colon\hat\Sigma\to\Sigma$, and the $\PGL_2$ fibre is a torsor for its dual $\Prym(\hat\Sigma/\Sigma)/\hat\pi^*\Gamma_2$ \cite[Lem.~2.3]{HauselThaddeus2003Mirror}; this is the rank two case of the duality of \cite{DonagiPantev2012,HauselThaddeus2003Mirror}.

The correspondences of this paper lie in the nilpotent cone rather than over the regular locus, and should not be identified with a Fourier--Mukai transform between generic fibres. Nevertheless \cref{prop:SL} gives a concrete nilpotent-cone shadow of the duality: the quotient of the lifted correspondence is the $\PGL_2$ correspondence, operators included.

The nontrivial $\Gamma_2$-isotypic parts of the $\SL_2$ cohomology are not seen by the ordinary cohomology of the $\PGL_2$ space; in the topological mirror symmetry of Hausel and Thaddeus they are paired with gerbe-twisted sectors of its stringy cohomology \cite{HauselThaddeus2003Mirror}. An operator-level refinement on the whole moduli space was given by Maulik and Shen \cite{MaulikShen2021}: for nontrivial $\bar\gamma\in\Gamma_2$ with associated \'etale double cover $\Sigma'\to\Sigma$, they relate the corresponding isotypic part of $H^*(\M_\Sigma(\SL_2,\Lambda,\cL))$ to the cohomology of a moduli space of rank one Higgs bundles on $\Sigma'$, compatibly with perverse filtrations. Their results require $\bar d=1$. For $\deg\cL>2g-2$ and arbitrary degree, the analogous support theorem and endoscopic decomposition hold for intersection cohomology \cite[Thms.~0.1 and~0.2]{MaulikShen2022}; for $\bar d=0$ our statements concern instead the ordinary cohomology of the nonminimal part (\cref{lem:nonminimal}). The action of $\Gamma_2$ on the moduli spaces, the branes supported on the fixed loci of its elements, and their relation to wobbly Higgs bundles are studied in \cite{FrancoGothenOliveiraPeonNieto2021,FrancoGothenOliveiraPeonNieto2024}; see also \cite[\S4.2]{DaskalopoulosWeitsmanWentworthWilkin2011} for the action of $\Gamma_2$ on the cohomology in rank two.

On the critical loci, \cref{prop:SL-chi,rem:prym} describe the nontrivial isotypic parts through the Prym varieties $P_\chi$, and this matches the twisted sectors of the mirror. Let $\cL=K_\Sigma$ and $d$ be odd. In the topological mirror symmetry of Hausel and Thaddeus, proved in rank two in \cite{HauselThaddeus2003Mirror} and in general by Groechenig, Wyss and Ziegler \cite{GroechenigWyssZiegler2020}, the $\chi$-part of $H^*(\M^{\SL})$ corresponds to the $\bar\gamma$-twisted sector of the stringy cohomology of the $\PGL_2$ space, where $\bar\gamma\in\Gamma_2$ corresponds to $\chi$ under the Weil pairing, so that $\Sigma_{\bar\gamma}=\Sigma_\chi$. The fixed locus of $\bar\gamma$ in $\M^{\SL}$ consists of the push-forwards $\pi_{\chi*}(N_\chi,\Phi_\chi)$ of rank one Higgs bundles on $\Sigma_\chi$. It deformation retracts onto its intersection with the nilpotent cone, the locus $\Phi_\chi=0$, which is a union of $P_\chi$-torsors modulo the deck involution, and the fermionic shift is $F(\bar\gamma)=2g-2$; so a class of degree $k$ on $P_\chi$ contributes in degree $4g-4+k$. The deck involution acts on $P_\chi$ with linear part $-1$, hence on $H^k(P_\chi)$ by $(-1)^k$, so the untwisted cohomology of the quotient sees only even $k$; the B-field local system on the twisted sector selects instead the anti-invariant classes, of odd degree \cite{HauselThaddeus2003Mirror}. On the $\SL_2$ side, the $\chi$-part of $C^{\SL}_\ell$ is $H^{m(\ell)}(P_\chi)\cong H^{2\ell-d}(P_\chi)^\vee$, placed in degree $\lambda_\ell+m(\ell)=4g-4+(2\ell-d)$, and $2\ell-d$ is odd because $d$ is. Thus mirror symmetry exchanges the Morse level of a critical manifold, measured by the Euler number $\tau=2\ell-d$ of \cref{rem:real}, with the cohomological degree on the Prym variety in the twisted sector.

This suggests an operator-level statement, which we do not prove. Poincar\'e duality on $P_\chi$ exchanges the Lefschetz operator of $\Xi$ with its adjoint, so \cref{prop:SL-chi} predicts that under the mirror correspondence the flow coefficient $X^-_{\SL}$ of $\alpha$ corresponds to cup product with $\Xi$ on the twisted sector, and $X^+_{\SL}$ to its adjoint: Hecke operators on one side become multiplication by a tautological class on the other, as in the exchange of 't~Hooft and Wilson operators \cite{KapustinWitten2007}. It is also consistent with Maulik and Shen \cite{MaulikShen2021}, who relate the $\chi$-part to the cohomology of a moduli space of rank one Higgs bundles on $\Sigma_\chi$, whose Hitchin fibres are torsors under $P_\chi$; there the relative hard Lefschetz $\sltwo$ is the Lefschetz $\sltwo$ of $\Xi$. One therefore expects the grading by $m(\ell)$ to be the $\chi$-part of the perverse filtration, and the $\sltwo$ of \cref{prop:SL-chi} to be the $\chi$-part of the relative hard Lefschetz $\sltwo$, as the twisted analogue of \cref{rem:rhl}.

\section{Further directions}\label{sec:outlook}

\subsection*{The minimum and the perverse filtration}
For fixed $\cL$, the coefficients of $\alpha$ not computed here are those between the lowest nonminimal critical manifold and the minimum $\cN$. The trajectories into $\cN$ end at semistable bundles, $\cN$ is singular when $\bar d=0$, and these trajectories are not described by \cref{prop:classification}. Computing the corresponding coefficients, and comparing the Morse filtration with the perverse filtration of the Hitchin map, is what would be needed to relate \cref{thm:B} to the relative hard Lefschetz action of \cite{deCataldoHauselMigliorini2012} (\cref{rem:rhl}).

\subsection*{Higher rank}
On the moduli space of $\cL$-twisted $\PGL_n$-Higgs bundles, the fixed points of type $(1,\dots,1)$, namely $\bigoplus_{i=1}^nL_i$ with nonzero $\phi_i\colon L_i\to L_{i+1}\otimes\cL$, form critical manifolds
\[
C_{(\ell_1,\dots,\ell_n)}\cong\prod_{i=1}^{n-1}\Sym^{m_i}\Sigma,\qquad m_i=\ell_{i+1}-\ell_i+\deg\cL,\qquad\ell_i=\deg L_i.
\]
They are indexed by the dominant weights $\mu=\sum_im_i\varpi_i$ of $\mathfrak{sl}_n$ satisfying the stability inequalities $\sum_{i\geq k}\ell_i<(n-k+1)d/n$ for $2\leq k\leq n$, where $d=\sum_i\ell_i$; for $n=3$ these read $2m_1+m_2<3\deg\cL$ and $m_1+2m_2<3\deg\cL$. The degrees $\ell_i$ need not decrease, and $m_i\geq\deg\cL$ can occur. The topological type and $\deg\cL$ determine the coset of $\mu$ modulo the root lattice, which for $n=2$ is the parity $\epsilon$. Fixed points of other types are chains of higher rank, whose moduli spaces are already needed for $n=3$ \cite{Gothen1994,AlvarezConsulGarciaPradaSchmitt2006,GarciaPradaHeinlothSchmitt2014}, and for $n\geq3$ the Bia\l ynicki-Birula and Shatz stratifications no longer agree \cite{GothenZunigaRojas2017}.

Moving one unit of degree from $L_i$ to $L_j$, $i<j$, shifts $\mu$ by the positive root $\alpha_{ij}$. Embedding the rank two argument on the subquotient $L_i\oplus L_j$ suggests that such moves are realised by trajectories, giving for each positive root a correspondence in which, at a point $p$, the fields $\phi_i$ and $\phi_{j-1}$ acquire a zero (so $\phi_i$ acquires a double zero when $j=i+1$) and $\phi_{i-1}$ and $\phi_j$ lose one.

Three ingredients that were available in rank two are missing in general:
\begin{enumerate}[label=\textup{(\arabic*)}]
\item the classification of trajectories between such critical manifolds, since trajectories may leave through other weight spaces of the deformation complex and limit on fixed points of other types;
\item the Morse--Bott--Smale condition;
\item the analogue of \cref{prop:alpha}, for which the other tautological classes are likely to be needed in order to describe the commutators.
\end{enumerate}
We do not claim an $\mathfrak{sl}_n$-action in any naive sense.

In rank two the two endpoints of an adjacent trajectory differ by a modification of type $\alpha^\vee$, the coroot of $\PGL_2$, which is quasi-minuscule, and \cref{lem:elementary} realises the trajectory as the projective line of minuscule modifications of the intermediate bundle $L_1\oplus L_2(p)$. This suggests formulating the higher rank analogue, and the analogue for other groups, in terms of the affine Grassmannian. For semisimple $G$, González classifies the very stable fixed points of Borel type by the condition that the coefficients of a multiplicity divisor be minuscule \cite{Gonzalez2025}, extending \cite[Thm.~4.16]{HauselHitchin2022}.

\subsection*{Intersection and BPS cohomology}
In rank two and every degree the trajectories between nonminimal critical manifolds lie in the stable locus, where the intersection complex, and for $\cL=K_\Sigma$ the BPS sheaf of Kinjo and Koseki \cite{KinjoKoseki2026}, restrict to the constant sheaf up to shift. One therefore expects the correspondences $\cP^{\ell+1}_\ell$ and \cref{thm:B} to act in the same way on ordinary, intersection and BPS cohomology, except where the minimum is involved.

Hecke operators on BPS cohomology, which modify one-dimensional sheaves on $T^*\Sigma$ along zero-dimensional quotients, were used by Davison, Hennecart, Kinjo, Schiffmann and Vasserot \cite{DavisonEtAl2026} to prove $\chi$-independence relative to the Chow variety and to extend tautological generation to noncoprime degree. These operators change the degree, whereas the fixed points related by $\cP^{\ell+1}_\ell$ differ by two elementary modifications at one point, one lowering and one raising the degree: $(L_1,L_2)\mapsto(L_1(-p),L_2(p))$.

\begin{question}
Are the operators $X^\pm$ Morse-graded pieces of composites of the Hecke operators of \cite{DavisonEtAl2026}?
\end{question}

A positive answer would suggest how to construct the operators beyond rank two. BPS cohomology of $G$-Higgs moduli spaces is defined in \cite{BuDavisonEtAl2025}, where for semisimple $G$ it is used to formulate a topological mirror symmetry conjecture extending \cite{HauselThaddeus2003Mirror}; this provides a natural framework for the $\Gamma_2$-isotypic comparison of \cref{sec:SLGL} outside coprime degree.

\bibliographystyle{amsalpha}
\bibliography{references}

\end{document}